\documentclass[11pt]{article}
\usepackage[a4paper,margin=1in]{geometry}
\usepackage{amsmath,amssymb,amsthm,mathtools}
\usepackage{enumitem}
\usepackage{hyperref}
\hypersetup{
 hidelinks,
 pdftitle={Local mass defects and geometrically distinct multi-bubble solutions for a normalized Paneitz--Choquard equation on the four-sphere},
 pdfauthor={Wenjing Chen, Shengbing Deng, and Xiaomeng Huang},
 pdfkeywords={Normalized Paneitz--Choquard equation; local mass defects; logarithmic capacity; Morse--Bott reduction; two-bubble solutions; energy gaps; Morse index}
}
\usepackage{lmodern}
\usepackage{microtype}
\usepackage{cite}

\numberwithin{equation}{section}

\newtheorem{theorem}{Theorem}[section]
\newtheorem{proposition}[theorem]{Proposition}
\newtheorem{lemma}[theorem]{Lemma}
\newtheorem{corollary}[theorem]{Corollary}

\newtheorem{remark}[theorem]{Remark}

\title{Local mass defects and geometrically distinct\\
multi-bubble solutions for a normalized\\
Paneitz--Choquard equation on the four-sphere}
\author{Wenjing Chen\thanks{\texttt{wjchen@swu.edu.cn}} \ \ and
Shengbing Deng\thanks{Corresponding author. \texttt{shbdeng@swu.edu.cn}}\\
\small School of Mathematics and Statistics, Southwest University\\
\small Chongqing 400715, P.R. China\\[3pt]
Xiaomeng Huang\thanks{\texttt{hhuangxiaomeng@126.com}}\\
\small School of Mathematics and Statistics, Hubei University of Education\\
\small Wuhan 430205, P.R. China}

\date{}

\begin{document}

\maketitle

\begin{abstract}
We study separated $m$-bubble solutions, $m\ge2$, of the normalized
Paneitz--Choquard equation on $\mathbb S^4$
\[
 P_4\phi+\frac{\rho}{|\mathbb S^4|}
 =\rho\,\frac{f\mathcal R_\alpha f}{\int_{\mathbb S^4}f\mathcal R_\alpha f},
 \qquad f=Ke^\phi,\quad\overline\phi=0 ,
\]
where $K>0$ and $\mathcal R_\alpha$ has kernel $|\xi-\eta|^{-\alpha}$,
$0<\alpha\le2$. In a fixed small $H^2$ neighborhood of the bubble sum,
the equation forces comparable scales and $\rho\to8m\pi^2(8-\alpha)$
as the largest scale tends to zero. Capacitary tests relate the
correction and the relative scale errors to the individual mass
defects. Let $t$ be the geometric mean scale. At $\alpha=2$ an
asymmetric pair attains the rates $t^2\sqrt{\log(1/t)}$ and
$t^2\log(1/t)$, respectively, even though the leading defects sum
to zero. We compute the coefficient of $t^4\log(1/t)$ in the mass
expansion and the Morse indices near Morse--Bott configurations.

For $\alpha=2$ put $d=96\pi^2-\rho$. Given a positive integer-valued
function $N$ with $\log N(d)=o(\log(1/d))$, we construct one smooth
positive weight $K$ for all sufficiently small $d>0$. At each such
$d$ we select $N(d)$ nondegenerate two-bubble solutions of index two
and $N(d)$ of index three. They are geometrically distinct and
concentrate at the same antipodal pair. Their energies span an
interval of order $d^2$ with smallest gap of order $d^2/N(d)$.
\end{abstract}



\section{Introduction}

For $\rho>0$, $0<\alpha\le2$ and positive $K\in C^6(\mathbb S^4)$
we consider
\begin{equation}\label{eq:intro-normalized}
 P_4^{\mathbb S^4}\phi+\frac{\rho}{|\mathbb S^4|}
 =\rho\frac{Ke^\phi\mathcal R_\alpha(Ke^\phi)}
 {\mathcal B_\alpha(Ke^\phi,Ke^\phi)},\qquad \overline\phi=0,
\end{equation}
where $P_4^{\mathbb S^4}=(-\Delta_{\mathbb S^4})(-\Delta_{\mathbb S^4}+2)$,
$\overline\phi=|\mathbb S^4|^{-1}\int_{\mathbb S^4}\phi\,d\xi$,
$q_\alpha=8/(8-\alpha)$,
$\mathcal B_\alpha(f,g)=\int_{\mathbb S^4}f\mathcal R_\alpha g\,d\xi$, and
\[
 \mathcal R_\alpha f(\xi)
 =\int_{\mathbb S^4}\frac{f(\eta)}{|\xi-\eta|^\alpha}\,d\eta.
\]
Here $|\xi-\eta|$ is chordal distance and $d\xi$ is round measure.
The source has total mass $\rho$. A single bubble carries mass
$M_\alpha=8\pi^2(8-\alpha)$. At $\rho=M_\alpha$, a constant shift
of $\phi$ gives the equation in \cite{ChenDengHuangAttainment}.
Here we study $m\ge2$ separated bubbles near $\rho=mM_\alpha$.

On $\mathcal H=\{\phi\in H^2(\mathbb S^4):\overline\phi=0\}$ the
energy is
\begin{equation*}
 \mathcal J_{\rho,K}(\phi)
 =\frac12\int_{\mathbb S^4}\phi P_4^{\mathbb S^4}\phi\,d\xi
 -\frac\rho2\log\mathcal B_\alpha(Ke^\phi,Ke^\phi).
\end{equation*}
We write $\operatorname{ind}(\phi)$ for the Morse index on $\mathcal H$.

The denominator in \eqref{eq:intro-normalized} couples the masses at
all centers. A small $H^2$ error may have a large average on each
shrinking core. We control these averages by testing the equation
at each center. Theorem~\ref{thm:converse-classification} starts
from a fixed small $H^2$ neighborhood of the bubble sum, with no
bound on $\rho$ or the scale ratios. As the largest scale vanishes,
the scales are comparable and $\rho\to mM_\alpha$. The leading
scale ratios are evaluated at the modulated centers.

By Theorem~\ref{thm:mass-sharp}, the sum of the squared mass defects
determines the logarithmic term in the correction energy. The
differences between individual defects determine the logarithmic
part of the relative scale errors. At $\alpha=2$ the Riesz interaction and
the second moment have the same order. In
Corollary~\ref{ex:sharp-asymmetric} the leading defects at the two poles
are equal in magnitude and opposite in sign. Changing the quartic
term of $\log K$ at the poles can reverse the side of resonance
without changing either leading defect.

Two solutions are geometrically equivalent if an isometry preserving
$K$ takes one to the other. Fix $\alpha=2$ and put $d=96\pi^2-\rho$.
Given any integer-valued $N(d)\ge1$ with $\log N(d)=o(\log(1/d))$,
Theorem~\ref{thm:prescribed-growth} gives one smooth positive
$K=K_N$ for all small $d>0$. At each such $d$ we select $2n$
nondegenerate solutions concentrating at $\pm e_1$, where $n=N(d)$.
Order their energies as $E_1<\cdots<E_{2n}$. The first $n$ solutions
have index two and the remaining $n$ have index three. By Corollary~\ref{cor:energy-gaps},
\[
 E_{n+1}-E_n\asymp d^2,\qquad
 E_{j+1}-E_j\asymp d^2/n\quad(1\le j<2n,\ j\ne n).
\]
An isometry preserving $K$ preserves the energy, so these $2n$
solutions are geometrically distinct.

At $\alpha=0$ the normalized density reduces formally to $f/\int f$,
where $f=Ke^\phi$. The local fourth-order problem has critical energy
given by the Adams--Beckner inequality \cite{Adams,Beckner}.
For the classification of entire profiles see
\cite{Lin98,WeiXu,Martinazzi09}. Concentration masses and exterior
profiles were obtained in
\cite{AdimurthiRobertStruwe,RobertStruwe,DruetRobert,Martinazzi11,MalchiodiCompactness}.
The center equations follow from sharper estimates
\cite{LinWei,RobertWei,MartinazziPetrache,WeinsteinZhang,NdiayeSharp}.
Gui, Hu and Xie \cite{GuiHuXie} constructed antipodal and regular
configurations on $\mathbb S^4$. For degree and Morse theory at
resonance see \cite{Bahri,ChtiouiRigane,AhmedouNdiaye,NdiayeResonant}.
Ahmedou, Wu and Zhang \cite{AhmedouWuZhang} related the mass defect
to the dilation equation for the singular Paneitz problem.
Ahmedou and Ndiaye \cite[Sections 3 and 4]{AhmedouNdiayePaneitz}
used local mass tests on closed four-manifolds.

For the Choquard term the sharp HLS inequality fixes the conformal
exponent \cite{Lieb83,FrankLieb}. The normal entire profiles are
\[
 U_{\mu,\zeta}(x)=b_\alpha\log
 \frac{C_\alpha\mu}{1+\mu^2|x-\zeta|^2},\quad
 b_\alpha=\frac{8-\alpha}{2},\quad
 C_\alpha^{8-\alpha}=\frac{12(8-\alpha)(6-\alpha)(4-\alpha)}{\pi^2}.
\]
We use $\kappa_\alpha=C_\alpha^{8-\alpha}2^{-(8-\alpha)}$.
For the classification under growth and integrability assumptions see
\cite{HuangNiu,GluckMarasinghe,ChenDengSpectrum}, and for planar
sources see \cite{GluckQuantization}.
Chen and Deng \cite[Theorems 1.2 and 1.5]{ChenDengSpectrum}
computed the complete single-bubble spectrum and the sharp local
stability constant for the Adams--Choquard inequality. We use their
kernel and the gap on higher spherical harmonics. For the Navier problem
they constructed multiple bubbles and proved uniqueness in a modulated
class, nondegeneracy and an index formula
\cite[Theorem 1.3]{ChenDengMultibubble}. The dilation block there
is positive and of logarithmic order.

At equal leading masses the logarithmic term in the spherical
functional contributes the amplitude form
\[
 -2M_\alpha\sum_i c_i^2+\frac{2M_\alpha}{m}\Big(\sum_i c_i\Big)^2
 =-2M_\alpha\sum_i(c_i-\overline c)^2,\qquad
 \overline c=m^{-1}\sum_i c_i .
\]
This form has $m-1$ negative directions. The energy in the common
amplitude direction is of order $1/|\log t|$, where $t$ is the
geometric mean of the scales.

Let $G_P$ be the mean-zero Green function, defined by
\[
 P_4^{\mathbb S^4}G_P(\cdot,\eta)
 =\delta_\eta-|\mathbb S^4|^{-1},\qquad
 \int_{\mathbb S^4}G_P(\xi,\eta)\,d\xi=0.
\]
For $\mathcal C_m=\{\boldsymbol\xi\in(\mathbb S^4)^m:
\xi_i\neq\xi_j\text{ for }i\neq j\}$, set
\[
 \mathcal F_m(\boldsymbol\xi)
 =\sum_{i=1}^m\log K(\xi_i)
 +M_\alpha\sum_{i<j}G_P(\xi_i,\xi_j).
\]
The leading center energy is $-M_\alpha\mathcal F_m$. Define
\begin{equation*}
 A_i=K(\xi_i)\exp\left(M_\alpha\sum_{j\neq i}G_P(\xi_i,\xi_j)\right),
\end{equation*}
\begin{equation*}
 \lambda_i=\frac{A_i^{1/b_\alpha}}
 {(\prod_{\ell=1}^mA_\ell)^{1/(mb_\alpha)}},\qquad
 \prod_{i=1}^m\lambda_i=1.
\end{equation*}
These relative scales equalize the leading self interactions. The direct
Riesz coefficient is
\begin{equation*}
 \mathcal C_{\alpha,m}
 =\frac{2\kappa_\alpha I_\alpha^2}{mM_\alpha}
 \sum_{i<j}\frac{(\lambda_i\lambda_j)^{\alpha/2}}{|\xi_i-\xi_j|^\alpha}>0,
\end{equation*}
where
\begin{equation}\label{eq:intro-Ialpha}
 I_\alpha=16\int_{\mathbb R^4}(1+|y|^2)^{-b_\alpha}\,dy
 =\frac{64\pi^2}{(6-\alpha)(4-\alpha)}.
\end{equation}
At $\alpha=2$, put $M_2=48\pi^2$, $b_2=3$, and, on
$\operatorname{Crit}\mathcal F_m$, define
\begin{equation}\label{eq:intro-endpoint-selector}
 \Theta_m=M_2\left[m\mathcal C_{2,m}
 +2\sum_i\lambda_i^2\Delta_{\xi_i}\mathcal F_m\right].
\end{equation}
On a compact Morse--Bott critical manifold $\mathcal N$ of
$\mathcal F_m$, assume $\Theta_m\ne0$ if $\alpha=2$. Put
\begin{equation}\label{eq:intro-Gm-secondary}
 \mathcal G_m=\sum_i\log K(\xi_i)+2M_\alpha\sum_{i<j}G_P(\xi_i,\xi_j),
\end{equation}
and define on $\mathcal N$
\[
 \mathcal P_{\alpha,m}
 =\frac1m\mathcal G_m+
 \begin{cases}
 \displaystyle\frac{b_\alpha}{\alpha}\log\mathcal C_{\alpha,m},&0<\alpha<2,\\[3pt]
 \displaystyle\frac{b_2}{2}\log|\Theta_m|,&\alpha=2.
 \end{cases}
\]

The spherical bubbles are
\[
 J_a(\xi)=\left(\frac{1-|a|^2}{1-2a\cdot\xi+|a|^2}\right)^4,
 \qquad m_a=\frac{8-\alpha}{8}\log J_a,\qquad a\in B^5.
\]
Write $a(s,\xi)=(1-s)(1+s)^{-1}\xi$, $m_{s,\xi}=m_{a(s,\xi)}$, and
$p_{s,\xi}=m_{s,\xi}-\overline{m_{s,\xi}}$.
For $\boldsymbol\tau\in E_m=\{\boldsymbol\tau\in\mathbb R^m:
\sum_i\tau_i=0\}$, set
\begin{equation}\label{eq:scales-parametrization}
 s_i=t\lambda_i(\boldsymbol\xi)e^{-\tau_i/b_\alpha},\qquad
 W_{t,\boldsymbol\tau,\boldsymbol\xi}=\sum_i p_{s_i,\xi_i}.
\end{equation}
Thus $t=(\prod_i s_i)^{1/m}$ and $\boldsymbol\tau$ measures the relative
scale error. We use $\delta=\rho-mM_\alpha$ and
$\gamma(t)=8\pi^2/|\log t|$. The set
$\mathcal C_m(d_0)=\{\boldsymbol\xi\in\mathcal C_m:
|\xi_i-\xi_j|\geq d_0\text{ for }i\neq j\}$ prescribes a separation $d_0>0$.
All constants are uniform on the stated compact separated sets, with
$m$ and $\alpha$ fixed. The geodesic scale of a core is $2s_i$.

For each bubble define the source measure
\[
 d\sigma_i=\kappa_\alpha e^{m_{s_i,\xi_i}}
 \mathcal R_\alpha(e^{m_{s_i,\xi_i}})\,d\xi.
\]
Let $\mathcal K$ be the span of the derivatives of $W$ in the $m$
individual log scales and the $4m$ center coordinates.
We take $\mathcal K^\perp$ in $\mathcal H$ for the inner product
$(u,v)_P=\int uP_4v$ and write $\|v\|_P^2=(v,v)_P$.
Fix identical smooth radial cutoffs $0\le\chi_i\le1$ equal to one
on $B_{r_c}(\xi_i)$ and zero outside $B_{2r_c}(\xi_i)$, $0<r_c<d_0/8$.

For fixed $K$, local uniqueness in Theorems~\ref{thm:existence},
\ref{thm:endpoint-existence} and~\ref{thm:morse-bott} means that
some $\varepsilon>0$, independent of $\rho$ on the branch near
$mM_\alpha$, satisfies
\begin{equation}\label{eq:scaled-modulation-neighborhood}
 \{\phi\in\mathcal H:\phi\text{ solves \eqref{eq:intro-normalized} at }\rho,\quad
                \|\phi-\phi_\rho\|_{H^2}<\varepsilon\}=\{\phi_\rho\}.
\end{equation}
The radius may depend on the limiting configuration and on $K$
by \eqref{eq:window-separation}. We identify parameters up to permutation.
Branch regularity refers to the punctured interval in $\delta$.
We use oriented charts for the finite-dimensional degree.

\begin{theorem}
\label{thm:existence}
Let $0<\alpha<2$, $m\geq2$, and $K\in C^6(\mathbb S^4)$ be positive.
Suppose that $\boldsymbol\xi_*$ has an isolating neighborhood
$D\Subset\mathcal C_m$ such that
\begin{equation}\label{eq:main-degree-assumption}
 \operatorname{Crit}\mathcal F_m\cap\overline D=\{\boldsymbol\xi_*\},
 \qquad \deg(\nabla\mathcal F_m,D,0)\neq0.
\end{equation}
For every small $\delta>0$, equation \eqref{eq:intro-normalized}, with
$\rho=mM_\alpha+\delta$, has a solution
\begin{equation}\label{eq:solution-decomposition}
 \phi_\rho=W_{t_\rho,\boldsymbol\tau_\rho,\boldsymbol\xi_\rho}
 +\psi_\rho,\qquad \psi_\rho\in\mathcal K^\perp,
\end{equation}
such that $\boldsymbol\xi_\rho\to\boldsymbol\xi_*$ and
\[
 |\boldsymbol\tau_\rho|
 +\sqrt{|\log\delta|}\,\|\psi_\rho\|_{H^2}
 \leq C\delta|\log\delta|.
\]
The geometric mean scale satisfies
\begin{equation}\label{eq:main-scale-law}
 t_\rho^\alpha
 =\frac{2b_\alpha\delta}{mM_\alpha\alpha
 \mathcal C_{\alpha,m}(\boldsymbol\xi_*)}+o(\delta).
\end{equation}
If $D^2\mathcal F_m(\boldsymbol\xi_*)$ is nonsingular, the solutions form
a locally unique $C^1$ branch in
\eqref{eq:scaled-modulation-neighborhood}. They are nondegenerate on the
mean-zero space and
\begin{equation}\label{eq:main-index}
 \operatorname{ind}(\phi_\rho)
 =m+\operatorname{ind}(-D^2\mathcal F_m(\boldsymbol\xi_*)).
\end{equation}
\end{theorem}

\begin{theorem}\label{thm:endpoint-existence}
Let $\alpha=2$, $m\geq2$, and $K\in C^8(\mathbb S^4)$ be positive.
Suppose that \eqref{eq:main-degree-assumption} holds and
$\Theta_m(\boldsymbol\xi_*)\neq0$. For every sufficiently small nonzero
$\delta$ with $\delta\Theta_m(\boldsymbol\xi_*)>0$, equation
\eqref{eq:intro-normalized}, with $\rho=mM_2+\delta$, has a solution
of the form \eqref{eq:solution-decomposition}. Its centers converge to
$\boldsymbol\xi_*$ and
\begin{equation}\label{eq:endpoint-main-scale-law}
 t_\rho^2=\frac{b_2\delta}{\Theta_m(\boldsymbol\xi_*)}+o(|\delta|).
\end{equation}
The correction satisfies
\begin{equation*}
 |\boldsymbol\tau_\rho|\leq C|\delta|\log(1/|\delta|),\qquad
 \|\psi_\rho\|_{H^2}\leq C|\delta|\sqrt{\log(1/|\delta|)}.
\end{equation*}
If $D^2\mathcal F_m(\boldsymbol\xi_*)$ is nonsingular, these solutions
form a locally unique $C^1$ branch in
\eqref{eq:scaled-modulation-neighborhood}. They are nondegenerate and
\begin{equation}\label{eq:endpoint-index}
 \operatorname{ind}(\phi_\rho)=m-1+\mathbf1_{\{\delta>0\}}
 +\operatorname{ind}(-D^2\mathcal F_m(\boldsymbol\xi_*)).
\end{equation}
\end{theorem}

\begin{remark}
Corollary~\ref{cor:nondegenerate-parameter-expansion} gives the
first displacement of a nondegenerate center. If $\Theta_m=0$ at
an isolated critical point of nonzero degree, prescribing $t$ gives
$\delta=o(t^2)$ by Proposition~\ref{prop:prescribed-scale-endpoint}.
At a nondegenerate center Theorem~\ref{thm:fine-balance} determines
the next logarithmic term and the side of bifurcation when its
coefficient is nonzero.
\end{remark}

For $K(\xi)=e^{\Lambda\xi_5^2}$ and $\alpha=2$, the antipodal pair
$(e_5,-e_5)$ has $\Theta_2=48\pi^2(30-32\Lambda)$. The center
eigenvalues are $-2\Lambda$ and $3-2\Lambda$, each of multiplicity four.
Corollaries~\ref{cor:antipodal} and~\ref{cor:antipodal-thresholds}
give the branches in the table for $\delta=\rho-96\pi^2$.
\[
\begin{array}{c|c|c|c}
 \Lambda & \operatorname{sgn}\delta & \text{scale} & \operatorname{ind}(\phi)\\ \hline
 (0,15/16)   &+&t^2\asymp\delta&6\\
 15/16       &+&177M_2t^4\log(1/t)\sim\delta&6\\
 (15/16,3/2) &-&t^2\asymp|\delta|&5\\
 3/2         &-&6M_2t^2\sim|\delta|&5\\
 (3/2,\infty)&-&t^2\asymp|\delta|&1
\end{array}
\]
At $15/16$ the common scale degenerates. At $3/2$ the center Hessian
has four zero modes. For $\Lambda=15/16+h$ and $0<c<512/1593$,
Theorem~\ref{thm:two-pole-scales} gives two solutions of indices five
and six at $\rho=96\pi^2-48\pi^2ch^2/\log(1/h)$ for all small $h>0$.
Corollaries~\ref{thm:coefficient-transition}
and~\ref{cor:nonsymmetric-transition} treat perturbations of $K$.

\begin{theorem}\label{thm:morse-bott}
Let $0<\alpha\leq2$, $m\geq2$, and let $K>0$ be $C^6$ if $\alpha<2$ and $C^8$ if
$\alpha=2$. Let $\mathcal N\Subset\mathcal C_m$ be a compact, connected,
oriented critical submanifold without boundary of $\mathcal F_m$ satisfying
\begin{equation}\label{eq:morse-bott-condition}
 \ker D^2\mathcal F_m(\boldsymbol\xi)=T_{\boldsymbol\xi}\mathcal N
 \qquad(\boldsymbol\xi\in\mathcal N).
\end{equation}
At $\alpha=2$, assume $\Theta_m\neq0$ on $\mathcal N$.
If $\boldsymbol\xi_*$ is an isolated critical point of
$\mathcal P_{\alpha,m}|_{\mathcal N}$ with nonzero local degree, then
\eqref{eq:intro-normalized} has separated $m$-bubble solutions whose
centers converge to $\boldsymbol\xi_*$. They exist for every small
$\delta>0$ when $\alpha<2$, and for every small nonzero $\delta$ with
$\delta\Theta_m(\boldsymbol\xi_*)>0$ when $\alpha=2$.
Their scales satisfy \eqref{eq:main-scale-law} and
\eqref{eq:endpoint-main-scale-law}, respectively.

If $D^2_{\mathcal N}\mathcal P_{\alpha,m}(\boldsymbol\xi_*)$ is
nonsingular, the branch is locally unique in
\eqref{eq:scaled-modulation-neighborhood} and nondegenerate. Its index is
\begin{align}
 \operatorname{ind}(\phi_\rho)
 &=m-1+\mathbf1_{\{\delta>0\}}
 +\operatorname{ind}(-D^2_\nu\mathcal F_m)\notag\\
 &\quad+\operatorname{ind}
 \bigl(-\delta D^2_{\mathcal N}\mathcal P_{\alpha,m}(\boldsymbol\xi_*)\bigr),
 \label{eq:morse-bott-index}
\end{align}
where $D^2_\nu\mathcal F_m$ is the normal Hessian along $\mathcal N$.
\end{theorem}

The permutation quotient need not give geometric classes.
For example, the $2k$ branches in Corollary~\ref{cor:circle-MB-selection}
give only two classes under isometries preserving $K$.
An analytic perturbation separates their energies
(Corollary~\ref{cor:finite-geometric}).

For a general critical manifold we count configurations up to
permutation. Write $\operatorname{cat}(X)$ for the least
number of open subsets, each contractible in $X$, needed to cover $X$.
Thus $\operatorname{cat}(\{\mathrm{point}\})=1$.

\begin{theorem}\label{thm:MB-topological-multiplicity}
Assume the coefficient, Morse--Bott, and endpoint sign hypotheses of
Theorem~\ref{thm:morse-bott}, without an assumption on the critical
points of $\mathcal P_{\alpha,m}|_{\mathcal N}$. Let
\[
 \mathfrak G=\{\sigma\in\mathfrak S_m:\sigma\mathcal N=\mathcal N\}
\]
be the subgroup of permutations preserving $\mathcal N$. For every sufficiently small $\delta$ on the admissible side, there
are at least $\operatorname{cat}(\mathcal N/\mathfrak G)$ distinct
solutions modulo permutations, with centers tending to
$\mathcal N$. Their scales obey \eqref{eq:main-scale-law} or
\eqref{eq:endpoint-main-scale-law}, uniformly with
$\boldsymbol\xi_*$ replaced by the projection of the centers onto
$\mathcal N$. They satisfy \eqref{eq:morse-bott-correction-rate}.
Every limiting center is critical
for $\mathcal P_{\alpha,m}|_{\mathcal N}$.

If the induced potential on $\mathcal N/\mathfrak G$ is Morse, its
critical points give all branches on the stationary graph over
$\mathcal N$. Each branch is locally unique and nondegenerate.
Denote this finite set of solutions at mass $mM_\alpha+\delta$ by
$\mathcal Z_\delta$ and put
\[
 d=\dim\mathcal N,\qquad
 \ell_\delta=m-1+\mathbf1_{\{\delta>0\}}
 +\operatorname{ind}(-D^2_\nu\mathcal F_m),
 \qquad
 b_j=\dim H_j(\mathcal N/\mathfrak G;\mathbb Z_2).
\]
There is a polynomial $R(z)$ with nonnegative integer coefficients such
that
\begin{equation}\label{eq:MB-Morse-polynomial}
 \sum_{\phi\in\mathcal Z_\delta}
 z^{\operatorname{ind}(\phi)-\ell_\delta}
 =\sum_{j=0}^d b_jz^j+(1+z)R(z).
\end{equation}
In particular,
\begin{equation}\label{eq:MB-Betti-Euler-counts}
 \#\mathcal Z_\delta\geq\sum_{j=0}^d b_j,
 \qquad
 \sum_{\phi\in\mathcal Z_\delta}(-1)^{\operatorname{ind}(\phi)}
 =(-1)^{\ell_\delta}\chi(\mathcal N/\mathfrak G).
\end{equation}
\end{theorem}

\begin{remark}
Distinct centers make the permutation action free. We use
$\mathbb Z_2$-homology on the quotient, which may be nonorientable.
Corollary~\ref{cor:fixed-tube-count} identifies all solutions
in a fixed neighborhood of the separated configurations.
In the Morse case the signed sum in \eqref{eq:MB-Betti-Euler-counts}
is the Leray--Schauder degree on a union of small disjoint
neighborhoods of the solutions in $\mathcal Z_\delta$.
The Morse inequalities \cite{CorneaLuptonOpreaTanre,MilnorMorse}
apply to the stationary energy. Its $C^2$ expansion at order $|\delta|$
retains the Schur term from the common scale.
\end{remark}

\begin{theorem}
\label{thm:converse-classification}
Fix $m\ge2$, $0<\alpha\le2$ and $d_0>0$. Let $K>0$ be $C^6$ if
$\alpha<2$ and $C^8$ if $\alpha=2$. There is $\varepsilon_*>0$
with the following property. Suppose that $\phi_n$ solves
\eqref{eq:intro-normalized} for some $\rho_n>0$ and that
\[
 \left\|\phi_n-\sum_{i=1}^m p_{s_{i,n}^0,\xi_{i,n}^0}\right\|_{H^2}
 \le\varepsilon_*,\qquad \max_i s_{i,n}^0\longrightarrow0,\qquad
 \boldsymbol\xi_n^0\in\mathcal C_m(d_0).
\]
Then $\max_{i,j}s_{i,n}^0/s_{j,n}^0\le C$ for large $n$ and
$\delta_n=\rho_n-mM_\alpha\to0$. Write the orthogonal modulation
of Lemma~\ref{lem:modulation} as
\[
 \phi_n=W_{t_n,\boldsymbol\tau_n,\boldsymbol\xi_n}+\psi_n,\qquad
 \psi_n\in\mathcal K_n^\perp,\qquad
 c_{i,n}=M_\alpha^{-1}\int\chi_{i,n}\psi_n\,d\sigma_{i,n}.
\]
Then $t_n\to0$ and, with $\gamma_n=\gamma(t_n)$,
\begin{equation}\label{eq:converse-improved-regime}
 |\delta_n|+\sqrt{\gamma_n}\|\psi_n\|_{H^2}
 +\gamma_n\big(|\boldsymbol\tau_n|+\max_i|c_{i,n}|\big)
 \le C t_n^\alpha .
\end{equation}
Moreover,
\begin{equation}\label{eq:converse-center-relative}
 |\nabla\mathcal F_m(\boldsymbol\xi_n)|\le Ct_n^\alpha,\qquad
 \operatorname{dist}(\boldsymbol\xi_n,\operatorname{Crit}\mathcal F_m)
 \longrightarrow0 .
\end{equation}
If $\boldsymbol\xi_n\to\boldsymbol\xi_*$, the following alternatives hold.
\begin{enumerate}[label=\textup{(\roman*)}]
 \item for $0<\alpha<2$, necessarily $\delta_n>0$ for large $n$ and
 \begin{equation}\label{eq:converse-subendpoint-law}
  \frac{t_n^\alpha}{\delta_n}
  \longrightarrow
  \frac{2b_\alpha}{mM_\alpha\alpha
  \mathcal C_{\alpha,m}(\boldsymbol\xi_*)}.
 \end{equation}
 \item for $\alpha=2$ and $\Theta_m(\boldsymbol\xi_*)\neq0$, necessarily
 $\delta_n\Theta_m(\boldsymbol\xi_*)>0$ for large $n$ and
 \begin{equation}\label{eq:converse-endpoint-law}
  \frac{t_n^2}{\delta_n}
  \longrightarrow\frac{b_2}{\Theta_m(\boldsymbol\xi_*)}.
 \end{equation}
 \item for $\alpha=2$ and $\Theta_m(\boldsymbol\xi_*)=0$, necessarily
 $\delta_n=o(t_n^2)$.
\end{enumerate}
If $\boldsymbol\xi_n\to\boldsymbol\xi_*$,
$D^2\mathcal F_m(\boldsymbol\xi_*)$ is nonsingular, and either
$\alpha<2$ or $\alpha=2$ with $\Theta_m(\boldsymbol\xi_*)\neq0$,
then $\phi_n$ coincides modulo permutations with the corresponding
isolated-center branch of
Theorem~\ref{thm:existence} or Theorem~\ref{thm:endpoint-existence}
for all sufficiently large $n$.
If $\operatorname{dist}(\boldsymbol\xi_n,\mathcal N)\to0$ for a compact
Morse--Bott critical manifold $\mathcal N$ satisfying the hypotheses of
Theorem~\ref{thm:morse-bott}, every limit point on $\mathcal N$ is a
critical point of
$\mathcal P_{\alpha,m}|_{\mathcal N}$. If, in addition, $\boldsymbol\xi_n\to\boldsymbol\xi_*$ and this
critical point is nondegenerate, $\phi_n$ belongs, modulo permutations,
to the locally unique branch associated with $\boldsymbol\xi_*$ in
Theorem~\ref{thm:morse-bott} for all sufficiently large $n$.
\end{theorem}

Small $H^2$ norm alone allows a nonzero core average
(Remark~\ref{rem:raw-core-levels}). To identify the averages of a solution,
let $\nu$ be the measure on the right of \eqref{eq:intro-normalized}.
For any fixed $0<r_m<d_0/8$ put
\[
 \mathfrak d_j=\nu(B_{r_m}(\xi_j))-M_\alpha,\qquad
 \overline{\mathfrak d}=\frac1m\sum_j\mathfrak d_j,\qquad
 D_{ij}=\kappa_\alpha I_\alpha^2
 \frac{(\lambda_i\lambda_j)^{\alpha/2}}{|\xi_i-\xi_j|^\alpha}
 \quad(i\ne j).
\]
Define $L_j=L_j(\boldsymbol\xi)$ by
\begin{equation}\label{eq:defect-coeff}
 b_\alpha L_j=\frac{\alpha}{2}\sum_{i\ne j}D_{ij}
   +\mathbf1_{\{\alpha=2\}}\,2M_\alpha\lambda_j^2
     \Delta_{\xi_j}\mathcal F_m,\qquad
 \overline L=\frac1m\sum_j L_j .
\end{equation}

Write $\boldsymbol L=(L_1,\ldots,L_m)$ and
$\boldsymbol L^\perp=\boldsymbol L-\overline L\mathbf1$,
$\mathbf1=(1,\ldots,1)$.

\begin{theorem}\label{thm:mass-sharp}
Under the hypotheses of Theorem~\ref{thm:converse-classification},
suppress the sequence index. At the modulated centers,
\begin{align}
 \mathfrak d_j&=t^\alpha L_j(\boldsymbol\xi)
     +O(t^{2\alpha}/\gamma+\mathbf1_{\{\alpha<2\}}t^2),
 \label{eq:local-mass-coefficient}\\
 \gamma c_j&=\mathfrak d_j+O(\gamma t^\alpha),\qquad
 \gamma\tau_j=\overline{\mathfrak d}-\mathfrak d_j+O(\gamma t^\alpha),
 \label{eq:trace-mass}\\
 \left\|\psi-\frac1{M_\alpha}\sum_j\mathfrak d_jp_{s_j,\xi_j}\right\|_P
 &\le Ct^\alpha,\qquad
 \|\psi\|_P^2=\gamma^{-1}\sum_j\mathfrak d_j^2+O(t^{2\alpha}).
 \label{eq:defect-profile}
\end{align}
Along the same sequence,
\[
 \begin{aligned}
 \|\psi\|_P=O(t^\alpha)&\quad\Longleftrightarrow\quad
                |\boldsymbol L|=O(\sqrt\gamma),\\
 |\boldsymbol\tau|=O(t^\alpha)&\quad\Longleftrightarrow\quad
                |\boldsymbol L^\perp|=O(\gamma).
 \end{aligned}
\]
If $\boldsymbol\xi\to\boldsymbol\xi_*$, write $L_j^*=L_j(\boldsymbol\xi_*)$.
Then
\[
 \frac{\gamma\|\psi\|_P^2}{t^{2\alpha}}\longrightarrow\sum_j(L_j^*)^2,
 \qquad
 \frac{\gamma}{t^\alpha}\log\frac{s_j}{t\lambda_j(\boldsymbol\xi)}
 \longrightarrow\frac{L_j^*-\overline L^*}{b_\alpha}.
\]
If $D^2\mathcal F_m(\boldsymbol\xi_*)$ is nonsingular, then
\[
 \|\psi\|_P=O(t^\alpha)\ \Longleftrightarrow\ L_j^*=0\ \text{for all }j,
 \qquad
 |\boldsymbol\tau|=O(t^\alpha)\ \Longleftrightarrow\
 L_1^*=\cdots=L_m^* .
\]
\end{theorem}

For $0<\alpha<2$, \eqref{eq:defect-coeff} gives $L_j\ge c>0$
on compact separated sets. Hence $\mathfrak d_j\ge ct^\alpha/2$
for small $t$. If also $m=2$, then $L_1=L_2$ and
$|\boldsymbol\tau|=O(t^\alpha)$. For each $m\ge3$,
Section~\ref{sec:b-profiles} gives examples attaining both logarithmic orders in \eqref{eq:converse-improved-regime}.
At $\alpha=2$, $\Theta_m=b_2\sum_j L_j$ on the critical set.
Thus $\Theta_m=0$ does not force $\boldsymbol L=0$.
The next mass coefficient in \eqref{eq:quartic-coeff} contains
$|\boldsymbol L^\perp|^2/(4\pi^2)$.

Section~\ref{sec:b-prelim} gives the interaction estimates.
Sections~\ref{sec:b-reduction} and~\ref{sec:b-reduced} solve the
normal equations and compute the reduced energy.
Section~\ref{sec:b-parameters} proves the balance laws, uniqueness
and index formulas. Section~\ref{sec:b-profiles} derives the local
defects and the logarithmic terms. Section~\ref{sec:b-examples}
treats the antipodal pair and the critical circle.
The appendices give the differentiated expansion at the poles
and the uniform inverse in moving coordinates.

\section{Variational structure and interaction estimates}\label{sec:b-prelim}\label{sec:b-interactions}

\subsection{The Hessian and the spherical gap}
Let $f=Ke^\phi$, $B=\mathcal B_\alpha(f,f)$ and
$d\nu_{\rho,K,\phi}=\rho f\mathcal R_\alpha f\,d\xi/B$.
On bounded subsets of $H^2$, Adams' inequality \cite{Adams} gives
$\|e^{|v|}\|_p\le C_p$ for $1\le p<\infty$. Indeed,
$p|v-\overline v|\le\varepsilon(v-\overline v)^2+C_{p,\varepsilon}$
where $\varepsilon$ depends only on the radius of the ball.
By $|e^h-1-h|\le h^2 e^{|h|}/2$, H\"older's inequality and
$H^2\subset L^q$ for $q<\infty$, the exponential map
$H^2\to L^p$ has derivatives $e^v h_1\cdots h_j$ of all orders.
HLS and $B>0$ give $\mathcal J_{\rho,K}\in C^\infty(\mathcal H)$.
The mass of $\nu_{\rho,K,\phi}$ is $\rho$. Thus stationarity on
$\mathcal H$ gives \eqref{eq:intro-normalized}, with second variation
\begin{align}\label{eq:normalized-Hessian}
 \mathcal Q_{\rho,K,\phi}(v,w)
 &=\int vP_4w-\rho B^{-1}
 [\mathcal B_\alpha(fvw,f)+\mathcal B_\alpha(fv,fw)]\notag\\
 &\quad+2\rho B^{-2}\mathcal B_\alpha(fv,f)\mathcal B_\alpha(fw,f).
\end{align}
For $v,w\in H^2$ this form has a covariance representation. Set
\[
 d\pi_f(x,y)=\frac{f(x)f(y)}{B|x-y|^\alpha}\,dx\,dy,\qquad
 X_v(x,y)=v(x)+v(y),
\]
where $dx,dy$ denote round volume. The probability measure $\pi_f$
has both marginals equal to $\nu_{\rho,K,\phi}/\rho$. Hence
\begin{equation}\label{eq:pair-covariance}
 \mathcal Q_{\rho,K,\phi}(v,w)
 =(v,w)_P-\frac{\rho}{2}\operatorname{Cov}_{\pi_f}(X_v,X_w).
\end{equation}
In particular $\mathcal Q_{\rho,K,\phi}(1,w)=0$.

For $p>4/(4-\alpha)$, H\"older's inequality gives
$\|\mathcal R_\alpha f\|_\infty\le C_p\|f\|_p$. At a critical point,
\eqref{eq:intro-normalized} then gives $\phi\in W^{4,q}$ for
$1<q<\infty$, hence $\phi\in C^{3,\beta}$ for $0<\beta<1$.
The Riesz operator commutes with rotations. Its integrable kernel
therefore preserves $C^{3,\beta}$ and Schauder estimates give
$\phi\in C^{7,\beta}$. The Hessian is a bounded symmetric
$L^2$ perturbation of $P_4$ after mean-zero projection. It has
domain $H^4\cap\mathcal H$ and compact resolvent.

Let $\mathcal H_k$ be the space of spherical harmonics of degree $k$.
The eigenvalues of $P_4$ and $\mathcal R_\alpha$ on $\mathcal H_k$ are
\[
 \lambda_k^{P}=k(k+1)(k+2)(k+3),\qquad
 \mu_k=\frac{2^{4-\alpha}\pi^2\Gamma(2-\alpha/2)\Gamma(k+\alpha/2)}
 {\Gamma(\alpha/2)\Gamma(k+4-\alpha/2)} .
\]
The first identity follows from $-\Delta|_{\mathcal H_k}=k(k+3)I$.
For $a=\alpha/2$, Funk--Hecke and Rodrigues' formula for $P_k^{(1,1)}$ give
\[
 \begin{aligned}
 \mu_k&=\frac{2^{1-a}\pi^2}{k+1}
 \int_{-1}^1 (1-u)^{-a}(1-u^2)P_k^{(1,1)}(u)\,du\\
 &=\frac{2^{1-a-k}\pi^2\Gamma(k+a)}
 {(k+1)!\,\Gamma(a)}\int_{-1}^1 (1-u)^{1-a}(1+u)^{k+1}\,du .
 \end{aligned}
\]
The boundary terms vanish since $a<2$. Evaluating the beta integral
gives the stated $\mu_k$.

For $v=\sum_k v_k$, $v_k\in\mathcal H_k$, use the norm
$\|v\|_{H^2}^2=\sum_k(1+\lambda_k^P)\|v_k\|_2^2$.
Set $d\mu=d\eta/|\mathbb S^4|$ and $P=\mathcal R_\alpha/\mu_0$.
The positive kernel has unit integral in either variable.
Thus $P$ is self-adjoint on $L^2(d\mu)$ and contractive on every
$L^p(d\mu)$, $1\le p\le\infty$.

\begin{lemma}[{\cite[Theorem 1.2]{ChenDengSpectrum}}]\label{prop:complete-spectrum}
The eigenvalues of $\mathcal L_0=P_4-\kappa_\alpha(\mathcal R_\alpha+\mu_0 I)$
on $\mathcal H_k$ satisfy
\begin{equation}\label{eq:single-spectrum-special}
 \Lambda_k=\lambda_k^{P}-\kappa_\alpha(\mu_k+\mu_0),\qquad
 \Lambda_0=-6(8-\alpha),\quad\Lambda_1=0,\quad
 \Lambda_k\ge\tfrac45\lambda_k^{P}\quad(k\ge2).
\end{equation}
\end{lemma}

\begin{proof}
Since $\kappa_\alpha\mu_0=3(8-\alpha)$ and
$\mu_{k+1}/\mu_k=(k+\alpha/2)/(k+4-\alpha/2)<1$,
$\kappa_\alpha(\mu_k+\mu_0)\le\kappa_\alpha(\mu_1+\mu_0)=24=\lambda_2^{P}/5$
for $k\ge1$.
For $v\perp\mathcal H_1$,
$\|\mathcal L_0v\|_{H^{-2}}^2=\sum_{k\ne1}\Lambda_k^2
\|v_k\|_2^2/(1+\lambda_k^{P})\ge c\|v\|_{H^2}^2$.
Only constants contribute to the negative space of $\mathcal L_0$.
\end{proof}

Take $f$ constant and $\rho=M_\alpha$ in
\eqref{eq:normalized-Hessian}. Since $M_\alpha/|\mathbb S^4|
=\kappa_\alpha\mu_0$, the form on $H^2$ is
\[
 \int v\mathcal L_0 w+2M_\alpha\overline v\,\overline w .
\]
The last term cancels the constant eigenvalue. For $m$ cores it
cancels only the common amplitude (Appendix~\ref{app:b-spectrum}).

On compact separated sets, parameter derivatives refer to
$(\log t,\boldsymbol\tau,\boldsymbol\xi)$ in \eqref{eq:scales-parametrization}.
We use local rotation charts for the centers and write
$L_s=1+|\log s|$ for $0<s<1$.

\subsection{The mean and the first moment}

Let $\theta=(0,0,0,0,1)$. In stereographic coordinates
\begin{equation*}
 S(x)=\left(\frac{2x}{1+|x|^2},
 \frac{1-|x|^2}{1+|x|^2}\right),
 \qquad x\in\mathbb R^4,
\end{equation*}
the volume element and conformal Jacobian are
\begin{equation}\label{eq:sphere-measure-stereo}
 d\xi=\frac{16}{(1+|x|^2)^4}\,dx,\qquad
 J_{a(s,\theta)}(S(x))
 =s^{-4}\frac{(1+|x|^2)^4}{(1+s^{-2}|x|^2)^4}.
\end{equation}
Hence
\begin{equation}\label{eq:m-stereo}
 m_{s,\theta}(S(x))
 =b_\alpha\left[-\log s+
 \log(1+|x|^2)-\log(1+s^{-2}|x|^2)\right].
\end{equation}

\begin{lemma}\label{lem:mean-asymptotic}
For a constant $\beta_\alpha$ independent of $\xi$,
\begin{equation}\label{eq:mean-asymptotic}
 \overline{m_{s,\xi}}
 =b_\alpha\log s+\beta_\alpha-2b_\alpha s^2
 +O(s^4 L_s)
\end{equation}
uniformly in $\xi$, also after up to two $\log s$ derivatives. In particular,
\begin{equation}\label{eq:mean-derivatives}
 \frac{d}{ds}\overline{m_{s,\xi}}
 =\frac{b_\alpha}{s}+O(s),
 \qquad
 \frac{d^2}{ds^2}\overline{m_{s,\xi}}
 =-\frac{b_\alpha}{s^2}+O(1).
\end{equation}
\end{lemma}

\begin{proof}
By rotation invariance and \eqref{eq:m-stereo},
\[
 \overline{m_{s,\xi}}-b_\alpha\log s
 =\frac{16b_\alpha}{|\mathbb S^4|}\int_{\mathbb R^4}
 \frac{\log(1+|x|^2)-\log(s^2+|x|^2)}{(1+|x|^2)^4}\,dx.
\]
The value at $s=0$ defines $\beta_\alpha$.
The average of $|x|^{-2}$ under \eqref{eq:sphere-measure-stereo}
equals $2$. For $u=s^2/|x|^2$ and $0\le j\le2$,
\[
 |(s\partial_s)^j(\log(1+u)-u)|\le C\operatorname*{min}(u,u^2).
\]
Integrating on $|x|<s$, $s\le |x|<1$ and $|x|\ge1$ gives
$O(s^4)$, $O(s^4|\log s|)$ and $O(s^4)$, respectively.
This also gives \eqref{eq:mean-derivatives} since
$s^2\partial_s^2=(s\partial_s)^2-s\partial_s$.
\end{proof}

\begin{lemma}\label{lem:L1-bubble}
For $0<\alpha<2$,
\begin{equation}\label{eq:L1-bubble}
 \int_{\mathbb S^4}e^{m_{s,\xi}}\,d\eta
 =I_\alpha s^{\alpha/2}+O(s^{\alpha/2+2}).
\end{equation}
At $\alpha=2$,
\begin{equation}\label{eq:L1-bubble-endpoint}
 \int_{\mathbb S^4}e^{m_{s,\xi}}\,d\eta
 =I_2s\left(1-4s^2|\log s|+O(s^2)\right).
\end{equation}
Both error bounds hold through two $\log s$ derivatives.
\end{lemma}

\begin{proof}
By rotation and the substitution $x=sy$ in \eqref{eq:m-stereo},
\[
 s^{-\alpha/2}\int_{\mathbb S^4}e^{m_{s,\xi}}\,d\eta
 =16\int_{\mathbb R^4}
 (1+s^2|y|^2)^{-\alpha/2}(1+|y|^2)^{-b_\alpha}\,dy .
\]
At $s=0$ this equals $16\pi^2\Gamma(b_\alpha-2)/\Gamma(b_\alpha)
=I_\alpha$ by \eqref{eq:intro-Ialpha}. For $\alpha<2$ the second
moment is finite. The change in the first factor and its first two
logarithmic derivatives are $O(s^2|y|^2)$, proving \eqref{eq:L1-bubble}.
At $\alpha=2$ the difference from $I_2=8\pi^2$ equals
\[
 -32\pi^2s^2\int_0^\infty
 \frac{r^5\,dr}{(1+r^2)^3(1+s^2r^2)} .
\]
The integral on $(0,1)$ is bounded. On $(1,\infty)$ replace
$r^5/(1+r^2)^3$ by $1/r$ with an integrable $O(r^{-3})$ error.
The resulting integral is $|\log s|+\tfrac12\log(1+s^2)$.
The error stays bounded through two $\log s$ derivatives, giving
\eqref{eq:L1-bubble-endpoint}.
\end{proof}

\subsection{The Paneitz Green limit}

Let $R_\xi$ be a local rotation taking $\theta$ to $\xi$.
Write $m=m_{s,\xi}$ and denote the single-bubble source by
$d\sigma_{s,\xi}=\kappa_\alpha e^m\mathcal R_\alpha(e^m)\,d\eta$.
The conformal map $T(R_\xi S(sz))=S(z)$ satisfies
\[
 J_T=e^{q_\alpha m},\qquad
 |Tx-Ty|=|x-y|(J_T(x)J_T(y))^{1/8}.
\]
Since $q_\alpha^{-1}+\alpha/8=1$, for bounded $v,w$,
\begin{equation}\label{eq:conformal-pair}
 \mathcal B_\alpha(e^m v,e^m w)
 =\mathcal B_\alpha(v\circ T^{-1},w\circ T^{-1}).
\end{equation}
In particular $d\sigma_{s,\xi}=\kappa_\alpha\mu_0 J_T\,d\eta$ and
$T_*\sigma_{s,\xi}=M_\alpha\mu$. We identify measures with their
densities relative to round volume when writing the equation.

For $\Omega(x)=2/(1+|x|^2)$,
\[
 (P_4 v)\circ S=\Omega^{-4}\Delta_{\mathbb R^4}^2(v\circ S),
 \qquad \Delta_{\mathbb R^4}^2\log\Omega=6\Omega^4.
\]
The first identity follows by substituting the metric
$\Omega^2\sum_j dx_j^2$ into $(-\Delta)(-\Delta+2)$.
Now $m_{s,\theta}\circ S=b_\alpha\log(\Omega(x/s)/(s\Omega(x)))$
and $6b_\alpha=\kappa_\alpha\mu_0=M_\alpha/|\mathbb S^4|$.
Rotating gives
\begin{equation}\label{eq:bubble-P-equation}
 P_4^{\mathbb S^4}p_{s,\xi}
 =\sigma_{s,\xi}-\frac{M_\alpha}{|\mathbb S^4|}.
\end{equation}
The same chart formula and a change of scale in $\mathbb R^4$ give
\[
 (v\circ T,w\circ T)_P=(v,w)_P .
\]
This identity extends by density to $H^2$ modulo constants.

\begin{lemma}\label{lem:Green-limit}
For $f$ in a bounded subset of $C^6(\mathbb S^4)$,
\begin{equation}\label{eq:source-second-order}
 \int f\,d\sigma_{s,\xi}
 =M_\alpha(f(\xi)+s^2\Delta f(\xi))+O(s^4L_s).
\end{equation}
Locally uniformly off the diagonal,
\begin{equation}\label{eq:Green-limit-second-order}
 p_{s,\xi}(x)=M_\alpha(G_P(x,\xi)+s^2\Delta_\xi G_P(x,\xi))
          +O(s^4L_s).
\end{equation}
The remainders admit two derivatives in $(\log s,\xi)$ with the
same bounds, and the second estimate holds in every local $C^k$ norm in $x$.
\end{lemma}

\begin{proof}
In the coordinates $x=R_\xi S(sz)$ the source is $M_\alpha\,d\mu$, where
\[
 d\mu(z)=\frac{6\,dz}{\pi^2(1+|z|^2)^4},\qquad
 \int z_a\,d\mu=0,\qquad
 \int z_a z_b\,d\mu=\tfrac12\delta_{ab}.
\]
We also need the Taylor estimate for a self interaction. Let $Z=z$
with law $\omega=\mu$, or $Z=(z,w)$ with a joint law $\omega$
invariant under $Z\mapsto-Z$ and both marginals equal to $\mu$.
In either case $R=|Z|$ satisfies $\omega(R>A)\le C A^{-4}$ for $A\ge1$.
Let $F$ have bounded derivatives through order four on $R\le1$,
and bounded derivatives of orders zero to two under radial dilations
elsewhere. Then
\begin{equation}\label{eq:paired-taylor}
 \int F(sZ)\,d\omega
 = F(0)+\tfrac{s^2}{2}\int D^2F(0)[Z,Z]\,d\omega+O(s^4L_s).
\end{equation}
The linear and cubic terms integrate to zero.
On $sR\le1$ the cubic Taylor remainder is bounded by $Cs^4R^4$,
also after up to two $s\partial_s$ derivatives. On $sR>1$ it is
bounded by $C(1+s^3R^3)$ with the same derivatives. Integrate using
\[
 \int_{R\le1/s}R^4\,d\omega\le CL_s,\qquad
 \int_{R>1/s}(1+s^3R^3)\,d\omega\le Cs^4.
\]
If the same assumptions hold for the parameter derivatives, apply
this argument to them before splitting the domain.

Take $F=f\circ R_\xi\circ S$. In tangent coordinates $dS(0)=2I$
and the Christoffel symbols vanish at zero. Hence
$\operatorname{tr}D^2F(0)=4\Delta f(\xi)$. This proves
\eqref{eq:source-second-order}, including both center derivatives.

With $d=|x-\xi|$ the explicit logarithm is
\[
 m_{s,\xi}=b_\alpha\log(4s)-b_\alpha\log(d^2+s^2(4-d^2)).
\]
After mean subtraction the logarithms converge in $L^1$.
Lemma~\ref{lem:mean-asymptotic} and \eqref{eq:bubble-P-equation}
identify the limit as
$M_\alpha G_P(x,\xi)=b_\alpha\log4-\beta_\alpha-b_\alpha\log d^2$.
Expanding at $d>0$ gives the coefficient
$b_\alpha(3-4/d^2)=M_\alpha\Delta_\xi G_P(x,\xi)$.
This proves \eqref{eq:Green-limit-second-order}.
\end{proof}

\subsection{Self and cross interactions}

Let $f_i=\chi_i Ke^W$, $f_0=Ke^W-\sum_{i=1}^m f_i$ and
$B_{ij}=\mathcal B_\alpha(f_i,f_j)$. Set
$B_\alpha^0=M_\alpha/\kappa_\alpha$. Integrating the conformal
equation gives
$\mathcal B_\alpha(e^{m_{s,\xi}},e^{m_{s,\xi}})=B_\alpha^0$.
On the exterior $f_0$ and its first two parameter derivatives are bounded
in $C^2$. By Lemma~\ref{lem:L1-bubble},
$\|f_i\|_1=O(t^{\alpha-4})$. Hence
\[
 \mathcal B_\alpha(Ke^W,Ke^W)
 =\sum_{i=1}^m B_{ii}+2\sum_{1\le i<j\le m}B_{ij}+O(t^{\alpha-4}).
\]
The error is $O(t^4)$ relative to $t^{-2b_\alpha}$, also through two
parameter derivatives. Indeed, rotation derivatives commute with
$\mathcal R_\alpha$ on the exterior factor. Rescaling the core factor
at its own center preserves its $L^1$ estimate.

\begin{proposition}\label{prop:B-multibubble}
Let the centers range over a compact separated set and
$|\boldsymbol\tau|\le\tau_0$. Put
\begin{equation*}
 \mathcal D_\alpha=B_\alpha^0 e^{-2\beta_\alpha}
      \left(\prod_iA_i\right)^{2/m},\qquad
 S(\boldsymbol\tau)=\sum_i e^{2\tau_i}.
\end{equation*}
Define
\begin{equation}\label{eq:raw-cross-weight}
 H_\alpha(\boldsymbol\tau,\boldsymbol\xi)=
 \frac{2\kappa_\alpha I_\alpha^2}{M_\alpha}
 \sum_{i<j}\frac{(\lambda_i\lambda_j)^{\alpha/2}}{|\xi_i-\xi_j|^\alpha}
 e^{(1-\alpha/(2b_\alpha))(\tau_i+\tau_j)} .
\end{equation}
For $0<\alpha<2$,
\begin{equation}\label{eq:B-multibubble}
 \frac{\mathcal B_\alpha(Ke^W,Ke^W)}{\mathcal D_\alpha t^{-2b_\alpha}}
 =S(\boldsymbol\tau)+t^\alpha H_\alpha(\boldsymbol\tau,\boldsymbol\xi)
       +o(t^\alpha).
\end{equation}
For $0<\alpha\le2$,
\begin{equation}\label{eq:all-alpha-denominator}
 \frac{\mathcal B_\alpha(Ke^W,Ke^W)}{\mathcal D_\alpha t^{-2b_\alpha}}
 =S(\boldsymbol\tau)+O(t^\alpha+t^2),\qquad
 \mathcal B_\alpha(Ke^W,Ke^W)\asymp t^{-2b_\alpha}.
\end{equation}
Both remainders are uniform through two parameter derivatives,
including mixed derivatives.
\end{proposition}

\begin{proof}
On core $i$ write $x=R_{\xi_i}S(s_i z)$ and
$h_i=\log K+\sum_{j\ne i}p_{s_j,\xi_j}$. By
\eqref{eq:Green-limit-second-order},
\[
 \chi_i(x)e^{h_i(x)}/A_i
 =1+2s_i\nabla_i\mathcal F_m\cdot z+O(t^2(1+|z|^2)).
\]
Extend the product by zero. The same estimate holds through two
parameter derivatives with $z$ fixed. On the cutoff annulus $s_i|z|$
is bounded away from zero. The actual multiplier and its derivatives
are bounded, and its difference from one is $O(t|z|+t^2)$.

For a self pair apply \eqref{eq:conformal-pair}. The joint
law on the two rescaled spheres before multiplication by the
background factors is $d\mu(\eta)P(\eta,d\zeta)$,
where $P(\eta,d\zeta)=|\eta-\zeta|^{-\alpha}d\zeta/\mu_0$.
Both marginals equal $\mu$ and the measure is invariant under
$(z,w)\mapsto(-z,-w)$. The linear term integrates to zero. The
quadratic error is controlled by $Ct^2(1+|z|^2+|w|^2)$, including
the differentiated products. Consequently
\[
 B_{ii}=B_\alpha^0 e^{-2\beta_\alpha}A_i^2s_i^{-2b_\alpha}(1+O(t^2)),
 \qquad
 A_i^2s_i^{-2b_\alpha}
 =(\textstyle\prod_j A_j)^{2/m}t^{-2b_\alpha}e^{2\tau_i}.
\]
For distinct caps, let $\overline m_i=\overline{m_{s_i,\xi_i}}$,
$x=R_{\xi_i}S(s_i z)$, $y=R_{\xi_j}S(s_j w)$
and $d\theta_\alpha(z)=16(1+|z|^2)^{-b_\alpha}dz$. Then
\[
 \begin{aligned}
 B_{ij}&=e^{-\overline m_i-\overline m_j}(s_i s_j)^{\alpha/2}
       \iint F_{ij}(s_i z,s_j w)\,d\theta_\alpha(z)d\theta_\alpha(w),\\
 F_{ij}(s_i z,s_j w)
 &=\frac{\chi_i(x)e^{h_i(x)}\chi_j(y)e^{h_j(y)}}{|x-y|^\alpha}
   (1+s_i^2|z|^2)^{-\alpha/2}(1+s_j^2|w|^2)^{-\alpha/2}.
 \end{aligned}
\]
Separation gives bounded spatial derivatives of $F_{ij}$ on its
support, also after two parameter derivatives. The even part under
$(z,w)\mapsto(-z,-w)$ differs from $F_{ij}(0,0)$ by
$O(\operatorname*{min}(1,t^2(|z|^2+|w|^2)))$. This holds after two parameter
derivatives since $D^a s_i=O(t)$ for $|a|\le2$ and the cutoffs have
fixed support in the unscaled coordinates. Now
\[
 \int\operatorname*{min}(1,t^2|z|^2)\,d\theta_\alpha(z)\le C
 \begin{cases}
 t^2,&\alpha<2,\\
 t^2L_t,&\alpha=2.
 \end{cases}
\]
Indeed the tail density in polar coordinates is $O(r^{\alpha-5})$.
Use $\theta_\alpha(\mathbb R^4)=I_\alpha$,
$F_{ij}(0,0)=A_iA_j|\xi_i-\xi_j|^{-\alpha}+O(t^2)$ and
\eqref{eq:mean-asymptotic} to get
\[
 B_{ij}=\frac{I_\alpha^2 e^{-2\beta_\alpha}A_iA_j}
 {|\xi_i-\xi_j|^\alpha}(s_i s_j)^{\alpha/2-b_\alpha}
 \big(1+O(t^2L_t)\big).
\]
Insert \eqref{eq:scales-parametrization} and sum. This proves
\eqref{eq:B-multibubble} and \eqref{eq:all-alpha-denominator}. At
$\alpha=2$, through two derivatives in $(\log t,\boldsymbol\tau,\boldsymbol\xi)$,
\begin{equation}\label{eq:endpoint-raw-cross-derivatives}
 \frac{2\sum_{i<j}B_{ij}}{\mathcal D_2t^{-6}S(\boldsymbol\tau)}
 =t^2\frac{H_2(\boldsymbol\tau,\boldsymbol\xi)}{S(\boldsymbol\tau)}
  +O(t^4L_t).
\end{equation}

At $\boldsymbol\tau=0$, $S=m$ and $H_\alpha=m\mathcal C_{\alpha,m}$.
Since $S>0$ and all factors are smooth on separated sets, for
$x=(\log t,\boldsymbol\xi)$ and $j+k\le2$ we have
\[
 \left|D_x^jD_{\boldsymbol\tau}^k
 \left[t^\alpha\left(\frac{H_\alpha}{S}-\mathcal C_{\alpha,m}\right)\right]\right|
 \le Ct^\alpha
 \begin{cases}|\boldsymbol\tau|,&k=0,\\1,&k=1,2.\end{cases}
\]
For $v\in E_m$, $DS(0)[v]=0$, whereas
\[
 D_{\boldsymbol\tau}(H_\alpha/S)(0)[v]
 =\frac{2\kappa_\alpha I_\alpha^2}{mM_\alpha}
  \left(1-\frac{\alpha}{2b_\alpha}\right)
 \sum_{i<j}\frac{(\lambda_i\lambda_j)^{\alpha/2}(v_i+v_j)}
 {|\xi_i-\xi_j|^\alpha}.
\]
This derivative vanishes for $m=2$ and can be nonzero for $m\ge3$.
\end{proof}

\begin{proposition}\label{prop:Paneitz-energy}
In the same parameter range, with $p_i=p_{s_i,\xi_i}$,
$G_{ij}=G_P(\xi_i,\xi_j)$ and $M=M_\alpha$,
\begin{align}
 (p_i,p_j)_P&=M^2(G_{ij}+s_i^2\Delta_iG_{ij}
                   +s_j^2\Delta_jG_{ij})+O(t^4L_t),\quad i\ne j,
 \label{eq:pair-paneitz}\\
 \tfrac12\|W\|_P^2
 &=C-mM b_\alpha\log t+M^2\sum_{i<j}G_{ij}+O(t^2).
 \label{eq:Paneitz-energy-expansion}
\end{align}
The estimates include all derivatives of total order at most two in
$(\log t,\boldsymbol\tau,\boldsymbol\xi)$.
\end{proposition}

\begin{proof}
Under the conformal change of variables,
$m_{s,\xi}\circ T^{-1}=-q_\alpha^{-1}\log J_{T^{-1}}$.
Reflection interchanges the poles, so $q_\alpha^{-1}\log J_{T^{-1}}$
has mean $\overline m_{s,\xi}$. Hence
$\int m_i\,d\sigma_i=-M\overline m_i$ and
$\|p_i\|_P^2=-2M\overline m_i$.

For $i\ne j$ split $\int p_i\,d\sigma_j$ with $\chi_j$. For
$|a|+|a'|\le2$ the explicit formulas give
\[
 \|D^a p_i\|_1\le C,\qquad
 \left\|D^{a'}\left((1-\chi_j)\frac{d\sigma_j}{d\xi}\right)\right\|_\infty
 \le Ct^4 .
\]
Indeed two center derivatives of the logarithm cost at most
$C(s_i+d(x,\xi_i))^{-2}$, which is integrable uniformly.
The exterior integral is therefore $O(t^4)$. On the cap, separation
bounds the spatial derivatives of $\chi_jp_i$ and its first two
parameter derivatives. Applying \eqref{eq:source-second-order}
to these tests and using \eqref{eq:Green-limit-second-order} gives
\eqref{eq:pair-paneitz}. Sum over the pairs and use
$\sum_i\log s_i=m\log t$ in Lemma~\ref{lem:mean-asymptotic}.
\end{proof}

\begin{proposition}\label{prop:endpoint-ansatz-energy}
Let $\alpha=2$ and $K\in C^8(\mathbb S^4)$ be positive. Set
\[
 \Theta_m^{(0)}
 =M_2\left[m\mathcal C_{2,m}
 +2\sum_i\lambda_i^2\Delta_{\xi_i}\mathcal F_m
 +\frac52\sum_i\lambda_i^2|\nabla_{\xi_i}\mathcal F_m|^2\right].
\]
On compact separated sets,
\begin{equation}\label{eq:sharp-uncorrected-endpoint}
 \mathcal J_{mM_2,K}(W_{t,0,\boldsymbol\xi})
 =C-M_2\mathcal F_m(\boldsymbol\xi)
 -\tfrac12\Theta_m^{(0)}(\boldsymbol\xi)t^2+O(t^4L_t).
\end{equation}
The bound holds through two derivatives in $(\log t,\boldsymbol\xi)$,
including mixed derivatives. On a critical submanifold one may replace
$\Theta_m^{(0)}$ by $\Theta_m$ before taking tangential derivatives.
\end{proposition}

\begin{proof}
Write $M=M_2$, $b=b_2$ and $f(y)=(1+|y|^2)^{-3}$.
By \eqref{eq:conformal-pair}, a self pair has stereographic law
\[
 d\nu=\frac{64}{B_2^0}\frac{f(y)f(w)}{|y-w|^2}\,dy\,dw,\qquad
 B_2^0=\frac{M}{\kappa_2}=\frac{16\pi^4}{3}.
\]
Both marginals are $\mu$. Since $\int f=\pi^2/2$, we have
$\int|y-w|^2\,d\nu=3$ and $\int |y|^2\,d\nu=2$.
Rotation invariance and $2y\cdot w=|y|^2+|w|^2-|y-w|^2$ give
\[
 \int y_a y_b\,d\nu=\tfrac12\delta_{ab},\qquad
 \int y_a w_b\,d\nu=\tfrac18\delta_{ab}.
\]

On cap $i$, let $h_i=\log K+\sum_{j\ne i}p_{s_j,\xi_j}$ and set
$g_i(v)=(\chi_i e^{h_i})(R_{\xi_i}S(v))e^{-h_i(\xi_i)}$,
extended by zero. Then
\[
 \frac{B_{ii}}{B_2^0 e^{2h_i(\xi_i)-2\overline m_i}}
 =\int g_i(s_i y)g_i(s_i w)\,d\nu .
\]
The first two parameter derivatives of $g_i$ have bounded $C^4$ norms
by separation and \eqref{eq:Green-limit-second-order}. At $v=0$,
$g_i=1$, $Dg_i=2\nabla h_i(\xi_i)$ in the rotated frame and
$\operatorname{tr}D^2g_i=4(\Delta h_i+|\nabla h_i|^2)(\xi_i)$.
By \eqref{eq:paired-taylor}, the coefficient of $s_i^2$ is
$\tfrac12\operatorname{tr}D^2g_i(0)+\tfrac18|Dg_i(0)|^2$. Hence
\[
 \log\frac{B_{ii}}{B_2^0 e^{2h_i(\xi_i)-2\overline m_i}}
 =s_i^2\left(2\Delta h_i+\tfrac52|\nabla h_i|^2\right)(\xi_i)
 +O(t^4L_t).
\]
The same estimate holds through two derivatives since
$D^a s_i=O(s_i)$ for $|a|\le2$.

By \eqref{eq:Green-limit-second-order},
\[
 \begin{aligned}
 h_i(\xi_i)
 &=\log A_i+M\sum_{j\ne i}s_j^2\Delta_j G_{ij}+O(t^4L_t),\\
 \nabla h_i(\xi_i)&=\nabla_{\xi_i}\mathcal F_m+O(t^2),\qquad
 \Delta h_i(\xi_i)=\Delta_{\xi_i}\mathcal F_m+O(t^2).
 \end{aligned}
\]
Put $U_2=\sum_i s_i^2(2b+M\sum_{j\ne i}\Delta_i G_{ij})$.
Here $\boldsymbol\tau=0$, so all leading self weights agree.
Use \eqref{eq:mean-asymptotic}, \eqref{eq:endpoint-raw-cross-derivatives}
and \eqref{eq:pair-paneitz}. Since $\sum_i\log A_i=\mathcal G_m$,
\[
 \begin{aligned}
 \log\mathcal B_2(Ke^W,Ke^W)
 &=C-2b\log t+\frac2m\mathcal G_m+\frac2m U_2
   +\frac{\Theta_m^{(0)}}{mM}t^2+O(t^4L_t),\\
 \tfrac12\|W\|_P^2
 &=C-mMb\log t+M^2\sum_{i<j}G_{ij}+M U_2+O(t^4L_t).
 \end{aligned}
\]
The $U_2$ terms cancel in the energy, and
$M^2\sum_{i<j}G_{ij}-M\mathcal G_m=-M\mathcal F_m$.
Restricting to a critical submanifold removes the gradient term
and all its tangential derivatives.
\end{proof}

\section{Lyapunov--Schmidt reduction}\label{sec:b-reduction}

\subsection{Approximate solution and residual}\label{sec:b-residual}

For $\rho=mM_\alpha+\delta$, set
\[
 \mathcal S_{\rho,K}(\phi)
 =P_4^{\mathbb S^4}\phi+\frac\rho{|\mathbb S^4|}
 -\rho\frac{Ke^\phi\mathcal R_\alpha(Ke^\phi)}
 {\mathcal B_\alpha(Ke^\phi,Ke^\phi)},\qquad
 R=\mathcal S_{\rho,K}(W).
\]
This map takes $\mathcal H$ into $H^{-2}(\mathbb S^4)\cap\{1\}^\perp$.
By \eqref{eq:bubble-P-equation},
\begin{equation}\label{eq:P-W}
 P_4^{\mathbb S^4}W+\frac{mM_\alpha}{|\mathbb S^4|}
 =\sum_{i=1}^m\sigma_i.
\end{equation}

Choose smooth orthonormal tangent frames $e_{i,1},\ldots,e_{i,4}$ near
the centers. Set
\[
 Z_{i,0}=s_i\partial_{s_i}p_{s_i,\xi_i},\qquad
 Z_{i,k}=s_i\nabla_{e_{i,k}}p_{s_i,\xi_i}\quad(1\leq k\leq4),
 \qquad
 \Theta_{i,k}=Z_{i,k}-\frac1{M_\alpha}
 \int_{\mathbb S^4}Z_{i,k}\,d\sigma_i.
\]
Let $\mathcal K_{t,\boldsymbol\tau,\boldsymbol\xi}
=\operatorname{span}\{Z_{i,k}:1\le i\le m,\ 0\le k\le4\}\subset\mathcal H$.
Take $R_{\xi_i}$ to send the first four coordinate vectors to the
chosen frame. Set $T_i(R_{\xi_i}S(s_i z))=\eta=S(z)$. Then
\begin{equation}\label{eq:tangent-harmonics}
 \Theta_{i,0}\circ T_i^{-1}=-b_\alpha\eta_5,\qquad
 \Theta_{i,k}\circ T_i^{-1}
 =\tfrac12 b_\alpha(1-s_i^2)\eta_k\quad(1\le k\le4).
\end{equation}
Indeed, differentiating $m_{s_i,\xi_i}$ at a fixed spatial point and
then pulling back gives $b_\alpha(|z|^2-1)/(1+|z|^2)$ for the log scale
and $b_\alpha(1-s_i^2)z_k/(1+|z|^2)$ for a scaled center derivative.
Both have zero $\mu$-mean. Passing from $m_{s_i,\xi_i}$ to $p_{s_i,\xi_i}$
changes only the constant removed in $\Theta_{i,k}$.
By \eqref{eq:bubble-P-equation} and the Jacobian formula,
$P_4 Z_{i,k}=q_\alpha\sigma_i\Theta_{i,k}$. Thus
\begin{equation}\label{eq:normal-space}
 \mathcal K_{t,\boldsymbol\tau,\boldsymbol\xi}^{\perp}
 =\left\{v\in\mathcal H:
 \int_{\mathbb S^4}v\Theta_{i,k}\,d\sigma_i=0
 \text{ for all }i,k\right\}.
\end{equation}
Set
\begin{equation}\label{eq:kernel-Gram}
 G_{(i,k),(j,\ell)}
 =\int_{\mathbb S^4}\Theta_{i,k}Z_{j,\ell}\,d\sigma_i
 =q_\alpha^{-1}\int_{\mathbb S^4}Z_{i,k}P_4Z_{j,\ell}.
\end{equation}
This matrix is symmetric. By \eqref{eq:tangent-harmonics} and
$\int\eta_k\eta_\ell\,d\mu=\delta_{k\ell}/5$, its diagonal blocks are
\[
 G_{ii}=\frac{M_\alpha b_\alpha^2}{5}
 \begin{pmatrix}1&0\\0&\tfrac14(1-s_i^2)^2 I_4\end{pmatrix}.
\]
The off-diagonal blocks tend to zero by separation, as quantified
in Lemma~\ref{lem:modulation}. For
$h\in H^{-2}\cap\{1\}^{\perp}$ define
\begin{equation}\label{eq:dual-normal-projection}
 \Pi^\perp h=h-\sum_{i=1}^m\sum_{k=0}^4d_{i,k}\sigma_i\Theta_{i,k},
 \qquad
 \langle\Pi^\perp h,Z_{j,\ell}\rangle=0.
\end{equation}
Each subtracted source has zero mass. The coefficients follow by
inverting $G$. In the moving frames the diagonal blocks are explicit.
For an off-diagonal entry, split the integral between the two caps and
their complement. On either cap, pull back at its own center before
differentiating. The other factor is smooth there by separation.
Thus $G$ and $G^{-1}$ have two uniformly bounded parameter derivatives.

On $B_{2r_c}(\xi_i)$ keep the notation
$h_i=\log K+\sum_{j\ne i}p_{s_j,\xi_j}$. By
\eqref{eq:Green-limit-second-order},
$\nabla h_i(\xi_i)=\nabla_i\mathcal F_m(\boldsymbol\xi)+O(t^2)$
through two parameter derivatives.

Unless stated otherwise a hat denotes composition with $T_i^{-1}$
on the current core. In particular
\begin{equation}\label{eq:localized-pullback-bound}
 c_i(v)=M_\alpha^{-1}\int\chi_i v\,d\sigma_i,\qquad
 \|(\chi_i v)\circ T_i^{-1}-c_i(v)\|_{H^2}\le C\|v\|_P
 \quad(v\in\mathcal H).
\end{equation}
Indeed $c_i(v)$ is the mean of the pullback. Apply Poincar\'e's
inequality and use $\|\chi_i v\|_P\le C\|v\|_P$.
For comparable scales, $|c_i(v)|\le C\sqrt{L_t}\|v\|_P$.
Indeed $M_\alpha^{-1}\int v\,d\sigma_i=(p_i,v)_P/M_\alpha$,
$\|p_i\|_P^2=-2M_\alpha\overline m_i$, and the omitted tail costs
$O(t^4)\|v\|_P$.

\begin{lemma}\label{lem:endpoint-residual-profile}
Let $\mathcal X_+=H^2\cap(\mathcal H_0\oplus\mathcal H_1)^\perp$,
with orthogonality in $L^2$, and let $\Pi_+$ delete the zero and first
harmonics. Put
\[
 \ell_i=s_i/t,\qquad h_i^1(S(z))=2\ell_i\nabla_i\mathcal F_m\cdot z,
 \qquad r_i=-\kappa_\alpha\mu_0\Pi_+(I+P)h_i^1 .
\]
For $\alpha=2$, $\delta=0$ and $\boldsymbol\tau=0$, define
$f_{i,t}\,d\eta=t^{-1}(T_i^{-1})^*(\chi_i R\,d\xi)$.
For $1<p<2$ and $x=(\log t,\boldsymbol\xi)$,
\begin{equation}\label{eq:endpoint-residual-profile-convergence}
 \sum_{j=0}^2\|D_x^j(\Pi_+ f_{i,t}-r_i)\|_{L^p(d\eta)}=o(1).
\end{equation}
For every fixed $0<\alpha\le2$ and small $|\boldsymbol\tau|+|\delta|$,
\begin{equation}\label{eq:residual-estimate}
 \|\Pi^\perp R\|_{H^{-2}}\le C\left[t|\nabla\mathcal F_m|
  +\sqrt{1+|\log t|}(|\delta|+|\boldsymbol\tau|+t^\alpha+t^2)\right].
\end{equation}
\end{lemma}

\begin{proof}
Write $f_W=Ke^W$, $B_W=\mathcal B_\alpha(f_W,f_W)$.
The self multiplier and its expansion are
\begin{equation}\label{eq:raw-multiplier}
 H_{i,s}=\widehat\chi_i
 \exp(\widehat h_i-\log A_i+b_\alpha\log s_i+\beta_\alpha-\overline m_i)
 =1+t h_i^1+O_{L^p(d\mu)}(t^2).
\end{equation}
Extend the product by zero outside the cap. The proof of
Proposition~\ref{prop:B-multibubble} bounds the pointwise remainder
by $Ct^2(1+|z|^2)$ and $|H_{i,s}-1|$ by $Ct(1+|z|)$, also through two
derivatives at fixed $z$. Since $2p<4$, we have
$\|H_{i,s}-1\|_{2p}\le Ct$. Contractivity of $P$ gives
\[
 H_{i,s}P H_{i,s}=1+t(I+P)h_i^1+O_{L^p}(t^2).
\]
The pullback of the self part of $\rho f_W\mathcal R_\alpha f_W/B_W$
on this cap equals the last expression times
$\rho\mathcal D_\alpha t^{-2b_\alpha}e^{2\tau_i}d\mu/B_W$.
By \eqref{eq:all-alpha-denominator} this scalar coefficient is
$M_\alpha+O(|\delta|+|\boldsymbol\tau|+t^\alpha+t^2)$.

For a distinct pair the pullback density relative to $\mu$ is bounded
by $Ct^\alpha(1+|z|^2)^{\alpha/2}$, since the two supports are separated
and the foreign $L^1$ mass is $O(t^{\alpha-4})$. The term with the
exterior potential has the same bound with $t^4$ in place of $t^\alpha$.
Outside the inner caps,
\begin{equation}\label{eq:outer-normalized-density-order}
 f_W\mathcal R_\alpha f_W=O(t^{\alpha-4}),\qquad
 B_W^{-1}=O(t^{8-\alpha}),\qquad
 f_W\mathcal R_\alpha f_W/B_W=O(t^4).
\end{equation}
All three estimates hold with two transported derivatives by the
density bounds of Proposition~\ref{prop:B-multibubble}.
The missing cap of the self source has measure $O(t^4)$ in $\mu$.
On the $i$th cap the other Paneitz sources pull back to densities
bounded by $Ct^8(1+|z|^2)^4$ on $|z|\le C/t$, hence of $L^p$ size
$O(t^{4/p})$. Differentiation at fixed $z$ preserves these bounds.
When $\alpha=2$, $\delta=0$ and $\boldsymbol\tau=0$, the coefficient
of the self term is $M_\alpha+O(t^2)$. Thus
$M_\alpha\,d\mu=\kappa_\alpha\mu_0\,d\eta$ cancels the leading
Paneitz source. Division by $t$ and application of $\Pi_+$
give \eqref{eq:endpoint-residual-profile-convergence}.

For the dual estimate use \eqref{eq:P-W} and pair with a unit
mean-zero test. The constant $\delta/|\mathbb S^4|$ integrates to zero.
For the linear term subtract the full source average of the test,
since $(I+P)h_i^1$ is odd. The remaining pullback is bounded in
every finite $L^q$ by conformal invariance. The other terms cost at
most the stated logarithmic factor by the trace bound above.
The projection \eqref{eq:dual-normal-projection} is uniformly
bounded since $\sigma_i\Theta_{i,k}=q_\alpha^{-1}P_4Z_{i,k}$.
This proves \eqref{eq:residual-estimate}.
\end{proof}

\subsection{The projected linear equation}\label{sec:b-linear}

The linearization $L=D\mathcal S_{\rho,K}(W)$ has bilinear form
$\mathcal Q_t=\mathcal Q_{\rho,K,W}$ given by \eqref{eq:normalized-Hessian}.

\begin{lemma}\label{lem:core-compactness}
Let $\max_i s_i\to0$ with separated centers, and take
$\omega\in\mathcal K^\perp$. Put
$v_i=\omega\circ T_i^{-1}-\int\omega\circ T_i^{-1}\,d\mu$.
Then $\|v_i\|_{H^2}\le C\|\omega\|_P$ and, uniformly in the ratios,
\begin{equation}\label{eq:pullback-gap}
 M_\alpha\sum_i\int v_i(I+P)v_i\,d\mu
 \le(\tfrac15+o(1))\|\omega\|_P^2 .
\end{equation}
\end{lemma}

\begin{proof}
Take any sequence with $\|\omega\|_P=1$. Conformal invariance gives
$\|v_i\|_P=1$. Moreover $v_i\perp\mathcal H_0\oplus\mathcal H_1$,
since the pullbacks of $\Theta_{i,k}$ span $\mathcal H_1$ and
$T_{i\,*}\sigma_i=M_\alpha\mu$. Along a subsequence,
$v_i\rightharpoonup u_i$ in $H^2$ and $v_i\to u_i$ in $L^2$.
For smooth mean-zero $z_i$,
\[
 \int\omega P_4(z_i\circ T_i)=\int v_iP_4z_i\longrightarrow\int u_iP_4z_i .
\]
For $j\ne i$, the maps $T_jT_i^{-1}$ converge almost everywhere
to the opposite pole in the $j$th frame. Hence
\[
 \int(z_j\circ T_j)P_4(z_i\circ T_i)
 =\int(z_j\circ T_jT_i^{-1})P_4z_i\longrightarrow0 .
\]
Expand $\|\omega-\sum_i z_i\circ T_i\|_P^2\ge0$ and approximate
$u_i$ by $z_i$ in $H^2$. This gives $\sum_i\|u_i\|_P^2\le1$.
By Lemma~\ref{prop:complete-spectrum} and
$M_\alpha\,d\mu=\kappa_\alpha\mu_0\,d\eta$,
\[
 M_\alpha\sum_i\int u_i(I+P)u_i\,d\mu
 \le\tfrac15\sum_i\|u_i\|_P^2 .
\]
Strong $L^2$ convergence proves \eqref{eq:pullback-gap} along a
subsequence of every normalized sequence, uniformly in the scale ratios.
\end{proof}

For $\boldsymbol c\in\mathbb R^m$, denote by
$V_t(\boldsymbol c)=\sum_i c_i\eta_{i,t}$ the minimum-energy element of
$\mathcal K^\perp$ with cutoff averages $\boldsymbol c$.
Appendix~\ref{app:b-spectrum} constructs these functions. In particular,
\begin{equation}\label{eq:amplitude-lift-norm}
 (\eta_{i,t},\eta_{j,t})_P=\gamma(t)\delta_{ij}+O(\gamma(t)^2),
 \qquad \|V_t(\boldsymbol c)\|_{H^2}\le C\sqrt{\gamma(t)}|\boldsymbol c|.
\end{equation}
Every lift is energy-orthogonal to the normal functions with all
cutoff averages zero.

In \eqref{eq:pair-covariance} write $\pi_W=\pi_{f_W}$ and let
$\zeta_W$ be its common marginal.
If $v=V_t(\boldsymbol c)+v^+$ with $c_i(v^+)=0$, put
$\overline c=m^{-1}\sum_i c_i$,
$\boldsymbol c^{\rm rel}=\boldsymbol c-\overline c\,\mathbf1$,
where $\mathbf1=(1,\ldots,1)$. For $1\le p<\infty$,
\begin{equation}\label{eq:centered-pair-test}
 \|v-\overline c\|_{L^p(\zeta_W)}
 \le C_p\left(|\boldsymbol c^{\rm rel}|+\gamma|\overline c|
                          +\|v^+\|_P\right).
\end{equation}
Indeed on $B_{r_c}(\xi_i)$ the rescaled marginal density relative to
$\mu$ is bounded in $L^q$ for $1<q<4/\alpha$.
For the self part use \eqref{eq:raw-multiplier} and $P1=1$.
The other parts have the weight $(1+|z|^2)^{\alpha/2}$ estimated
in Lemma~\ref{lem:endpoint-residual-profile}. In these coordinates
\[
 (v-\overline c)\circ T_i^{-1}
 =c_i-\overline c+
 \sum_j c_j(\eta_{j,t}\circ T_i^{-1}-\delta_{ij})+
 v^+\circ T_i^{-1}.
\]
The parentheses have norm $O(\gamma)$ in every finite $L^s$
on this core by Proposition~\ref{prop:appendix-spectral-gluing}.
The last term is bounded by $C_s\|v^+\|_P$ by
\eqref{eq:localized-pullback-bound}. Apply H\"older with $s=pq/(q-1)$.
The exterior contributes at most $C_p t^{4/p}(\|v\|_P+|\overline c|)$
by \eqref{eq:outer-normalized-density-order}. This proves
\eqref{eq:centered-pair-test}, since $t^{4/p}=o(\gamma)$.
In particular $H_t=V_t(\mathbf1)$ satisfies
$\|H_t-1\|_{L^p(\zeta_W)}\le C_p\gamma$.

\begin{proposition}\label{prop:linear-inverse}
There are $t_0,\tau_0,C>0$ such that
\begin{equation}\label{eq:linear-estimate}
 \|v\|_{H^2}
 \leq C\sup_{0\neq w\in\mathcal K^\perp}
 \frac{|\langle Lv,w\rangle|}{\|w\|_{H^2}}
 \leq C\|Lv\|_{H^{-2}}
\end{equation}
for every $v\in\mathcal K^\perp$ and
\begin{equation}\label{eq:linear-parameter-range}
 0<t<t_0,\qquad
 \boldsymbol\xi\in\mathcal C_m(d_0),\qquad
 \frac{|\delta|+|\boldsymbol\tau|}{\gamma(t)}<\tau_0.
\end{equation}
The constants are uniform on compact separated configuration sets.
\end{proposition}
\begin{proof}
Apply \eqref{eq:appendix-uniform-glued-inverse} of
Proposition~\ref{prop:appendix-spectral-gluing}, then use duality.
\end{proof}

\begin{remark}\label{rem:indefinite-normal}
Write $v=V_t(\boldsymbol c^{\rm rel}+c_0\mathbf1)+\omega$,
$c_i(\omega)=0$, $v\in\mathcal K^\perp$. Denote the restriction
to the $\omega$ space by $\mathcal L_{+,t}$. In the Euclidean norms
of the amplitudes and the energy norm of $\omega$, the diagonal blocks
at $W$ and the subsequent relative-scale block are
\[
 \begin{array}{c c c}
 \text{variable}&\text{Hessian block}&\text{inverse norm}\\
 \boldsymbol c^{\rm rel}&-2M_\alpha I+o(1)&O(1)\\
 c_0&m\gamma(t)+o(\gamma(t))&O(\gamma(t)^{-1})\\
 \omega&\mathcal L_{+,t}\geq cI&O(1)\\
 \boldsymbol\tau&\geq c\gamma(t)I&O(\gamma(t)^{-1}).
 \end{array}
\]
The first three rows follow from Proposition~\ref{prop:appendix-spectral-gluing}.
The last holds after normal stationarity, in the range of
Lemma~\ref{lem:relative-mixed-estimate}. Thus the $m-1$ negative
amplitudes and the $m-1$ positive relative scales are distinct variables.
We divide the common equation by $m\gamma$ in
Lemma~\ref{lem:transported-positive-inverse}.
\end{remark}

\begin{corollary}\label{cor:projected-solver}
Assume \eqref{eq:linear-parameter-range}. For every
$h\in H^{-2}\cap\{1\}^\perp$, there are unique $v\in\mathcal K^\perp$
and coefficients $c_{i,k}$ such that
\begin{equation}\label{eq:projected-linear-equation}
 Lv=h+\sum_{i=1}^m\sum_{k=0}^4c_{i,k}\sigma_i\Theta_{i,k}.
\end{equation}
Moreover,
\begin{equation*}
 \|v\|_{H^2}+\sum_{i,k}|c_{i,k}|
 \leq C\|h\|_{H^{-2}}.
\end{equation*}
\end{corollary}

\begin{proof}
By \eqref{eq:linear-estimate} the restricted operator is injective
with closed range. Symmetry makes the range dense. Hence there is
a unique $v\in\mathcal K^\perp$ such that
$\mathcal Q_t(v,w)=\langle h,w\rangle$ for all $w\in\mathcal K^\perp$.
By \eqref{eq:normal-space}, the sources $\sigma_i\Theta_{i,k}$ span the
annihilator of $\mathcal K^\perp$ in $\mathcal H^*$. This gives
\eqref{eq:projected-linear-equation}.

Write $v=V_t(\boldsymbol c)+v^+$. If $\boldsymbol c^{\rm rel}\ne0$,
test with $V_t(\boldsymbol c^{\rm rel}/|\boldsymbol c^{\rm rel}|)$.
By \eqref{eq:amplitude-lift-norm}, \eqref{eq:appendix-amplitude-form}
and \eqref{eq:normal-mixed-blocks},
\begin{equation*}
 |\boldsymbol c^{\rm rel}|
 \leq C\left(\sqrt{\gamma(t)}\|h\|_{H^{-2}}
 +\gamma(t)\|v^+\|_{H^2}
 +\gamma(t)|\overline c|\right).
\end{equation*}
By \eqref{eq:appendix-decomposition-norm} and \eqref{eq:linear-estimate},
$\sqrt\gamma|\overline c|+\|v^+\|_P\le C\|h\|_{H^{-2}}$.
Hence $|\boldsymbol c^{\rm rel}|\le C\sqrt\gamma\,\|h\|_{H^{-2}}$.
For $Z=Z_{j,\ell}$, $(v,Z)_P=0$ and $\|Z\|_\infty+\|Z\|_P\le C$.
Use \eqref{eq:pair-covariance} and \eqref{eq:centered-pair-test} to get
\[
 |\langle Lv,Z\rangle|
 \le C\|X_v-2\overline c\|_{L^2(\pi_W)}
 \le C\|h\|_{H^{-2}} .
\]
Pair \eqref{eq:projected-linear-equation} with all $Z_{j,\ell}$ and
invert \eqref{eq:kernel-Gram}. This proves the coefficient bound and uniqueness.
\end{proof}

\subsection{Modulation}\label{sec:b-modulation}

\begin{lemma}\label{lem:modulation}
Fix a separation $d_0>0$. Let $W^0=\sum_i p_{s_i^0,\xi_i^0}$ with
$\boldsymbol\xi^0\in\mathcal C_m(d_0)$ and $\max_i s_i^0$ small.
For $\phi\in\mathcal H$ with $\|\phi-W^0\|_{H^2}<r_0$, there is
a unique local representation, up to permutation,
\[
 \phi=\sum_i p_{s_i,\xi_i}+\psi,\qquad \psi\in\mathcal K^\perp .
\]
The parameters and $\psi$ are $C^2$ functions of $\phi$. Uniformly
in the scale ratios,
\begin{equation}\label{eq:modulation-uniform-inverse}
 \|\psi\|_{H^2}
 +\sum_i\left(\left|\log(s_i/s_i^0)\right|
          +d(\xi_i,\xi_i^0)/s_i^0\right)
 \le C\|\phi-W^0\|_{H^2}.
\end{equation}
The radius $r_0$ and the uniqueness ball in these coordinates are uniform.
For two sequences of separated sums $W_n,W_n'$ with
$\max_i(s_{i,n}+s'_{i,n})\to0$ and $\|W_n-W_n'\|_{H^2}\to0$,
the parameter distances in \eqref{eq:modulation-uniform-inverse}
tend to zero after relabeling.
\end{lemma}

\begin{proof}
Use coordinates $\log(s_i/s_i^0)$ and
$(s_i^0)^{-1}\exp_{\xi_i^0}^{-1}\xi_i$ separately at each center.
Write $D$ for their derivatives. On a fixed small coordinate ball,
$s_i\asymp s_i^0$. The explicit logarithm of
Lemma~\ref{lem:Green-limit} gives for $1\le k\le3$ and $j=1,2$
\[
 |\nabla_x^jD^k p_{s_i,\xi_i}(x)|
 \le C s_i(s_i+d(x,\xi_i))^{-1-j}.
\]
Indeed each center derivative carries $s_i^0$, and a logarithmic
derivative of the denominator carries $s_i^2$. Spatial derivatives
remove the constant term. Integrating the squares against $Cr^3\,dr$
gives uniform energy bounds. At $\phi=W^0$ the derivative of
$((\phi-W,Z_{i,k})_P)_{i,k}$ is the negative tangent Gram matrix.
The diagonal blocks have a uniform positive lower bound before
the sign change. Off the $i$th core $\sigma_i=O((s_i^0)^4)$.
On that core $Z_{j,k}=O(s_j^0)$ for $j\ne i$, and all modes are
bounded globally. The off-diagonal blocks tend to zero independently
of the ratios. The quantitative implicit function theorem gives
\eqref{eq:modulation-uniform-inverse}.

For two single bubbles, conformal invariance gives
\[
 \|p_{s,\xi}-p_{s',\xi'}\|_P^2=\|m_c\|_P^2,
 \qquad
 |c|^2=1-
 \frac{(1-|a|^2)(1-|a'|^2)}
 {1-2a\cdot a'+|a|^2|a'|^2},
\]
where $a=a(s,\xi)$ and $a'=a(s',\xi')$.
Equality in the Adams--Beckner inequality yields
$\|m_c\|_P^2=-2M_\alpha\overline{m_c}$.
The explicit logarithm gives
$\overline{m_c}=b_\alpha\log(1-|c|^2)+O(1)$ as $|c|\to1$.
The energy is zero only at $c=0$. Hence, for every $0<\eta<1$,
\begin{equation}\label{eq:single-bubble-separation}
 e_\eta:=\operatorname*{inf}_{\eta\leq|c|<1}\|m_c\|_P^2>0.
\end{equation}

Pass to a subsequence along which the two center tuples converge
to $\boldsymbol\xi^*$ and $(\boldsymbol\xi')^*$. Since all scales
vanish, \eqref{eq:P-W} gives
\[
 0=\lim_n P_4(W_n-W_n')
   =M_\alpha\sum_i(\delta_{\xi_i^*}-\delta_{(\xi_i')^*})
 \quad\text{in distributions}.
\]
By separation, the limits agree after a permutation. Set
$v_{i,n}=p_{s_{i,n},\xi_{i,n}}-p_{s_{i,n}',\xi_{i,n}'}$.
For $i\neq j$, the separated Green representation gives
$\int v_{i,n}P_4v_{j,n}=o(1)$. Indeed the two sources of $v_{j,n}$ have the
same mass and limit, and $v_{i,n}\to0$ smoothly near that limit.
The exterior source tails are $O(s_{j,n}^4+(s_{j,n}')^4)$. The logarithmic
profiles are uniformly integrable there. Thus
\[
 \|W_n-W_n'\|_P^2
 =\sum_i\|v_{i,n}\|_P^2+o(1)
 =\sum_i\|m_{c_{i,n}}\|_P^2+o(1).
\]
By \eqref{eq:single-bubble-separation}, $c_{i,n}\to0$ for every $i$.
Substitution of $a(s,\xi)$ gives
\[
 \frac{|c|^2}{1-|c|^2}
 =\frac{(s-s')^2}{4ss'}
  +\frac{(1-s^2)(1-(s')^2)}{16ss'}|\xi-\xi'|^2 .
\]
Hence $s'_{i,n}/s_{i,n}\to1$ and $d(\xi_{i,n},\xi'_{i,n})/s_{i,n}\to0$.
The argument applies to every subsequence. Minimizing over permutations
therefore gives the asserted convergence for the full sequence.
In particular $t_n'/t_n\to1$, and both representations eventually
lie in the same local chart.
\end{proof}

\begin{remark}\label{rem:raw-core-levels}
The capacitary lifts in Appendix~\ref{app:b-spectrum} satisfy
\[
 \|\eta_{i,t}\|_{H^2}=O(\sqrt{\gamma(t)})\longrightarrow0,
 \qquad
 c_i(\eta_{i,t})=
 \frac1{M_\alpha}\int\chi_i\eta_{i,t}\,d\sigma_i=1.
\]
Thus a small $H^2$ remainder can carry an order-one core level.
Lemma~\ref{lem:fixed-neighborhood-bootstrap} bounds these levels for solutions.
\end{remark}

\subsection{The normal correction}\label{sec:b-nonlinear}

We seek $\psi\in\mathcal K^\perp$ satisfying
\begin{equation}\label{eq:projected-nonlinear}
 \Pi^\perp\mathcal S_{\rho,K}(W+\psi)=0,
\end{equation}
with $\Pi^\perp$ as in \eqref{eq:dual-normal-projection}.

Write
$\mathcal N(\psi) =\mathcal S_{\rho,K}(W+\psi) -\mathcal S_{\rho,K}(W)-L\psi$.

\begin{lemma}\label{lem:nonlinear-estimate}
Assume \eqref{eq:linear-parameter-range}.
Let $\omega_j\in\mathcal K^\perp$ have zero core averages and write
$u_j=V_t(\boldsymbol c_j)+\omega_j$, $j=1,2$. For
$h\in H^{-2}\cap\{1\}^\perp$, set
\begin{align*}
 \|h\|_*={}&
 \sup_{\boldsymbol e\in E_m,\ |\boldsymbol e|=1}
 |\langle h,V_t(\boldsymbol e)\rangle|
 +\gamma(t)^{-1}|\langle h,V_t(1,\ldots,1)\rangle|\\
 &+\sup_{\omega}|\langle h,\omega\rangle|.
\end{align*}
The last supremum is over $\omega\in\mathcal K^\perp$ with
$\|\omega\|_{H^2}=1$ and zero core averages.
This is a seminorm on the source space. Its kernel is
$\operatorname{span}\{\sigma_i\Theta_{i,k}\}$ by
\eqref{eq:appendix-exact-decomposition} and \eqref{eq:normal-space}.
It is a norm on $(\mathcal K^\perp)^*$ and
$\|\Pi^\perp h\|_*=\|h\|_*$. There exist uniform $r,C>0$ such that
$|\boldsymbol c_1|+|\boldsymbol c_2|
+\|\omega_1\|_{H^2}+\|\omega_2\|_{H^2}\leq r$ implies
\begin{align}
 &\|\mathcal N(u_1)-\mathcal N(u_2)\|_*\nonumber\\
 &\quad\leq C\bigl(|\boldsymbol c_1|+|\boldsymbol c_2|
 +\|\omega_1\|_{H^2}+\|\omega_2\|_{H^2}\bigr)
 \bigl(|\boldsymbol c_1-\boldsymbol c_2|
 +\|\omega_1-\omega_2\|_{H^2}\bigr).
 \label{eq:nonlinear-Lipschitz}
\end{align}
\end{lemma}

\begin{proof}
Set $\Omega_t=\mathbb S^4\setminus\bigcup_i B_{r_c}(\xi_i)$ and
$\widehat B_i=T_i(B_{r_c}(\xi_i))$. The localized pullbacks of $u_j$ are bounded
in $H^2$ by \eqref{eq:localized-pullback-bound} and
\eqref{eq:amplitude-lift-norm}. Set
\[
 \|v\|_{p,t}=\max_i\|v\circ T_i^{-1}\|_{L^p(\widehat B_i,d\eta)}
                   +\|v\|_{L^p(\Omega_t,d\xi)}.
\]
Adams' inequality and H\"older's inequality give, for $1\le p<\infty$,
\begin{equation}\label{eq:split-exponential-bound}
 \|e^{|u_j|}\|_{p,t}\le C_p,\qquad
 \|e^{u_1}-e^{u_2}\|_{p,t}
 \le C_p\left(|\boldsymbol c_1-\boldsymbol c_2|+
                   \|\omega_1-\omega_2\|_{H^2}\right).
\end{equation}
For $u=V_t(\boldsymbol c)+\omega$ let
\[
 |u|_X=|\boldsymbol c|+\|\omega\|_{H^2},\qquad
 D_u=\frac{e^{X_u}}{\int e^{X_u}\,d\pi_W}.
\]
The marginal bounds in \eqref{eq:centered-pair-test} and
\eqref{eq:split-exponential-bound} imply
$\|X_u\|_{L^4(\pi_W)}\le C|u|_X$ and
$\|e^{|X_u|}\|_{L^4(\pi_W)}\le C$ for $|u|_X\le r$.
Thus $\int e^{X_u}\,d\pi_W=1+O(|u|_X)$ and
\[
 \|D_u-1\|_{L^2(\pi_W)}
 \le C\|X_u\|_{L^4(\pi_W)}\|e^{|X_u|}\|_{L^4(\pi_W)}
 \le C|u|_X.
\]
Since $\pi_{f_W e^u}=D_u\pi_W$, \eqref{eq:pair-covariance} gives
\[
 \langle D\mathcal N(u)v,w\rangle
 =-\frac\rho2\left(\operatorname{Cov}_{D_u\pi_W}(X_v,X_w)
                  -\operatorname{Cov}_{\pi_W}(X_v,X_w)\right).
\]
For $|v|_X\le1$ and each test $w$ in the seminorm, including
$H_t/\gamma$, \eqref{eq:centered-pair-test} gives
\[
 \|X_v\|_{L^4(\pi_W)}+
 \|X_w-2\overline c(w)\|_{L^4(\pi_W)}\le C .
\]
Subtract the constant $2\overline c(w)$ in both covariances.
Cauchy--Schwarz bounds the change of the product moment and each
first moment by $C|u|_X$. Integrating
$\|D\mathcal N(u)v\|_*\le C|u|_X|v|_X$ along the segment gives
\eqref{eq:nonlinear-Lipschitz}.
\end{proof}

\begin{lemma}\label{lem:preliminary-correction}
There are $t_0,\tau_0,\delta_0,r_0>0$ such that, for
\begin{equation}\label{eq:correction-range}
 \begin{gathered}
 0<t<t_0,\qquad |\boldsymbol\tau|<\tau_0,\qquad |\delta|<\delta_0,
 \qquad \boldsymbol\xi\in\mathcal C_m(d_0),\\
 \frac{|\delta|+t^\alpha+|\boldsymbol\tau|}{\gamma(t)}
 +t|\log t|<\delta_0,
 \end{gathered}
\end{equation}
equation~\eqref{eq:projected-nonlinear} has a unique solution
\[
 \psi=V_t(-\boldsymbol\tau+\boldsymbol q+c_0(1,\ldots,1))+\omega,
 \qquad \boldsymbol q\in E_m,
\]
in the split ball
\begin{equation}\label{eq:split-normal-ball}
 |\boldsymbol q|+|c_0|+\|\omega\|_{H^2}<r_0.
\end{equation}
Here $\omega\in\mathcal K^\perp$ has zero core averages. The solution
is $C^2$ in the parameters for $t>0$. The constants are uniform on
compact separated center sets.
\end{lemma}

\begin{proof}
Use the unshifted coordinates
\[
 y=(\boldsymbol d,c_0,\omega),\qquad
 v(y)=V_t(\boldsymbol d+c_0\mathbf1)+\omega,\qquad
 |y|_X=|\boldsymbol d|+|c_0|+\|\omega\|_{H^2}.
\]
Here $\boldsymbol d\in E_m$. Test the equation against
$V_t(E_m)$, $H_t/(m\gamma)$ and functions with zero core averages.
The resulting dual norm is equivalent to $\|\cdot\|_*$ of
Lemma~\ref{lem:nonlinear-estimate}. Denote the linearized map
at $y=0$ by $A$. By Lemma~\ref{lem:transported-positive-inverse},
$\|A^{-1}\|\le C_1$. Choose $\delta_0$ small enough that
\eqref{eq:correction-range} implies \eqref{eq:linear-parameter-range}.

Let $F_0$ be the residual in these three components.
By \eqref{eq:amplitude-lift-norm} and \eqref{eq:residual-estimate},
\[
 \|F_0\|\le C\gamma^{-1/2}\|\Pi^\perp R\|_{H^{-2}}
 \le C\left(\frac{t}{\sqrt{\gamma}}+
         \frac{|\delta|+|\boldsymbol\tau|+t^\alpha}{\gamma}\right).
\]
Write the system as $F_0+Ay+N(y)=0$. On $|y|_X\le 2r_0$,
\eqref{eq:nonlinear-Lipschitz} gives
$\|N(y)-N(y')\|\le Cr_0|y-y'|_X$, $N(0)=0$.
Choose $r_0$ so that $C_1Cr_0<1/2$. Next take $\delta_0,t_0$
small in \eqref{eq:correction-range} so that
$C_1\|F_0\|<r_0/4$ and $|\boldsymbol\tau|<r_0/4$.
The map $y\mapsto-A^{-1}(F_0+N(y))$ contracts the closed ball of
radius $2r_0$ into itself. Its fixed point $y_*=(\boldsymbol d,c_0,\omega)$
satisfies $|y_*|_X\le2C_1\|F_0\|<r_0/2$.
Setting $\boldsymbol q=\boldsymbol d+\boldsymbol\tau$ gives
\eqref{eq:split-normal-ball}. Conversely every solution in
\eqref{eq:split-normal-ball} lies in the contraction ball. Since
$\|A^{-1}DN(y_*)\|\le C_1Cr_0<1/2$, the inverse of $A+DN(y_*)$
has norm at most $2C_1$.

For $C^2$ dependence in the original $H^2$ space, fix a parameter $p_*$
with $t_*>0$. Let $Z_A(p)$ denote the primal tangent functions and put
\[
 \mathbb G_{AB}(p)=\int_{\mathbb S^4}Z_A(p)P_4Z_B(p),\qquad
 \Pi_pv=v-\sum_{A,B}Z_A(p)(\mathbb G(p)^{-1})_{AB}
 \int_{\mathbb S^4}vP_4Z_B(p).
\]
Smoothness of $Z_A(p)$ and invertibility of $\mathbb G(p)$ give
$\Pi_p\in C^2(\mathcal L(H^2))$. For $p$ near $p_*$,
$\Pi_p:\mathcal K_{p_*}^\perp\to\mathcal K_p^\perp$ is an isomorphism.
Apply $\Pi_p$ to the unknown and the tests. At $p_*$ the resulting
derivative is $A+DN(y_*)$ up to isomorphisms. The implicit function
theorem gives $C^2$ dependence in $H^2$ without differentiating the
transport of an arbitrary $H^2$ test. We keep $\delta$ fixed in the
uniform estimates since
\[
 \partial_\delta\,\frac{\langle R,H_t\rangle}{m\gamma}
 =-\frac{\mathcal B_\alpha(f_WH_t,f_W)}
              {m\gamma\mathcal B_\alpha(f_W,f_W)}
 =-\frac1{m\gamma}+O(1).
\]
Here $\|H_t-1\|_{L^1(\zeta_W)}=O(\gamma)$ by
\eqref{eq:centered-pair-test}.
\end{proof}

\subsection{The first spatial correction}

Put $r=\log t$, $x=(r,\boldsymbol\xi)$ and
$p=(x,\boldsymbol\tau)$. Throughout this subsection,
\[
 M=M_\alpha,\quad b=b_\alpha,\quad
 a=|\delta|+t^\alpha,\quad u=|\boldsymbol\tau|,\quad
 E=a+\gamma u,\qquad B=a+\gamma^2u .
\]
Assume \eqref{eq:correction-range} and fix $\delta$ when differentiating
in $p$. The estimates are uniform for each fixed $0<\alpha\le2$.
With $h_i^1$ as in Lemma~\ref{lem:endpoint-residual-profile}, set
\begin{equation}\label{eq:odd-profile}
 r_i=-\kappa_\alpha\mu_0\Pi_+(I+P)h_i^1,\qquad
 w_i=-(\mathcal L_0|_{\mathcal X_+})^{-1}r_i .
\end{equation}
We pair $r_i$ against round volume $d\eta$. Thus
\[
 P_4 w_i=\kappa_\alpha\mu_0
 \big[(I+P)(w_i+h_i^1)-\Pi_1(I+P)h_i^1\big],
\]
where $\Pi_1$ projects onto $\mathcal H_1$.
Since $h_i^1$ is odd under $z\mapsto-z$ and the operators commute with
this reflection, $r_i$ and $w_i$ are odd as well.

Use the space $\mathcal Z_p$ and the transport $\mathcal T_p$ of
Lemma~\ref{lem:transported-positive-inverse}. Let $\mathcal P_p$ be the
projection onto $\mathcal Z_p$ obtained by imposing the tangent
constraints and then subtracting the lifts of the core averages. Put
\[
 U_i=\chi_i(w_i\circ T_i),\qquad
 U=t\mathcal P_p\sum_iU_i,\qquad
 W^{(1)}=W-V_t(\boldsymbol\tau)+U .
\]
For $Y=(\boldsymbol q,\omega)\in E_m\times\mathcal Z_*$ use the affine
coordinates
\begin{equation}\label{eq:affine-profile-chart}
 I(p,c,Y)=\mathcal J_{\rho,K}
 \big(W^{(1)}+cH_t+V_t(\boldsymbol q)+\mathcal T_p\omega\big).
\end{equation}
All dual norms in this chart use the Euclidean norm of the amplitudes
and the energy norm of the last variable.

\begin{lemma}\label{lem:profile-transport}
For $j\le2$ the transported $H^2$ norms of $D_p^j U$ are $O(t)$,
and $\|U\|_{H^2}\le Ct|\nabla\mathcal F_m|$. At $c=0$, $Y=0$,
write $F=I_Y$, $b_0=I_c$. Then
\begin{equation}\label{eq:profile-source-estimates}
 \begin{aligned}
 \sum_{j\le2}\|D_x^j F\|&\le CE,&
 \sum_{j\le2}|D_x^j(b_0+\delta)|&\le C\gamma E,\\
 \sum_{1\le k,\,j+k\le2}\|D_x^jD_{\boldsymbol\tau}^k F\|
 &\le C\gamma,&
 \sum_{1\le k,\,j+k\le2}\|D_x^jD_{\boldsymbol\tau}^k b_0\|
 &\le C\gamma^2 .
 \end{aligned}
\end{equation}
\end{lemma}

\begin{proof}
\emph{Cutoff and projection.}
The coefficients of $h_i^1$ have two bounded parameter derivatives.
Since $z\in L^3(d\mu)$, the spectral gap, the $L^3$ bound for $P$ and
elliptic regularity give
\[
 \sum_{j\le2}\big(\|D_p^jr_i\|_3+
                  \|D_p^jw_i\|_{W^{4,3}}\big)\le C .
\]
In the chart $y=z/|z|^2$ at the opposite pole, each such profile $w$
satisfies $|w(y)|\le C|y|$ and $|Dw|+|D^2w|\le C$.
On a fixed transition annulus $A$, after the change of variables
of Appendix~\ref{app:b-spectrum}, the pole coordinate has the form
$y_t=s_i v/|v|^2$ with $|v|\asymp1$. Its spatial and parameter
derivatives of orders at most two each are $O(t)$, and the spatial
Jacobian is comparable to $t^4$. For $j=3,4$,
\[
 \|t^j(D^jw)\circ y_t\|_{L^2(A)}
 \le Ct^{j-2}|y_t(A)|^{1/6}\|D^jw\|_{L^3(y_t(A))}
 \le Ct^{j-4/3}.
\]
Lower derivatives contribute $O(t)$ by the pole bounds. Thus
\begin{equation}\label{eq:annular-profile-bound}
 \sum_{j\le2}\|D_p^j(w_i\circ y_t)\|_{H^2(A)}\le Ct .
\end{equation}
In the inner chart the argument $z$ stays fixed. Conformal invariance
and \eqref{eq:annular-profile-bound} give the asserted energy bounds
before projection.

Oddness, radial cutoffs and separation give
$\overline{U_i}=c_j(U_i)=0$ for all $j$ and
$\int U_i\Theta_{i,0}\,d\sigma_i=0$. For a translation at the
same center the uncut integral vanishes since $w_i\perp\mathcal H_1$.
On the discarded cap $|w_i|\le Ct$ and its measure is $O(t^4)$.
For $j\ne i$, use $\sigma_j=O(t^4)$ on the support of $U_i$ and
$\|U_i\|_1\le Ct$, the latter by integrating $\operatorname{min}(1,Cs_i/d(x,\xi_i))$.
Thus
\[
 \left|D_p^a\int U_i\Theta_{j,k}\,d\sigma_j\right|\le Ct^5,
 \qquad |a|\le2 .
\]
For the same center, derivatives of the cutoff stay on the cap.
For different centers, rotate the integration variable with $\xi_i$.
Logarithmic derivatives of $w_i$ in the pole chart obey the same
$L^1$ bound, by the preceding estimates for its first two derivatives.
The inverse Gram matrix is bounded. Each $c_j(Z_{i,k})$ and its
first two transported derivatives are bounded. The two projection
steps therefore cost $O(t^5)$ in transported energy before
multiplication by $t$.

\emph{The self marginal.}
On the normalized sphere of core $i$ set
\[
 d_{ij}=\widehat\chi_i(\eta_{j,t}\circ T_i^{-1}-\delta_{ij}),\qquad
 d_i=-\sum_j\tau_jd_{ij},\qquad h_i^0=\sum_jd_{ij}.
\]
The same cutoff occurs in the exact constraint, so
\[
 \int d_{ij}\,d\mu=\delta_{ij}\left(1-\int\widehat\chi_i\,d\mu\right).
\]
The last parenthesis is $O(t^4)$ with two derivatives.
From the Green representation in Proposition~\ref{prop:appendix-spectral-gluing},
for $|a|\le2$ and every finite $p_1$,
\begin{equation}\label{eq:odd-lift-rates}
 \begin{aligned}
 \|D_p^a d_{ij}\|_{p_1}&\le C_{p_1}\gamma,\quad
 \left|D_p^a\int d_{ij}\,d\mu\right|\le Ct^4,\\
 \|(D_p^a d_{ij})_{\rm odd}\|_2&\le C\gamma t .
 \end{aligned}
\end{equation}
The diagonal Green and dilation terms are radial. On core $i$
an off-diagonal Green term varies by $O(t|z|)$. In the Gram system
for the projection of the Riesz representatives the diagonal
translation averages vanish. The other translation averages are
$O(t)$ by separation and the $O(t^4)$ exterior source bound.
The same bounds hold for off-diagonal Gram entries involving a
translation, by symmetry of \eqref{eq:kernel-Gram}. They persist
through two derivatives in rotating coordinates. The translation
block has a bounded inverse, and its coupling to dilations is $O(t)$.
Solving that block yields translation coefficients of order $t$,
also after differentiation. Multiplication by $C(t)^{-1}=O(\gamma)$
proves the odd bound in \eqref{eq:odd-lift-rates}.

Divide the pair integrals by $\mathcal D_\alpha t^{-2b}$.
On core $i$ the shift $-V_t(\boldsymbol\tau)$ pulls back to
$-\tau_i+\widetilde d_i$, where
$\widetilde d_i=-\sum_j\tau_j(\eta_{j,t}\circ T_i^{-1}-\delta_{ij})$
and $d_i=\widehat\chi_i\widetilde d_i$. The constant $-\tau_i$
cancels $e^{2\tau_i}$ in the self integral. The remaining factor is
\[
 g_i=H_{i,s}\exp(U\circ T_i^{-1}+\widetilde d_i)
    =1+t(h_i^1+w_i)+d_i+e_i .
\]

\emph{Annular errors.}
In the self integrals one may replace
$H_t\circ T_i^{-1}-1$ by $h_i^0$ and $e^{\theta\widetilde d_i}$
by $e^{\theta d_i}$, $0\le\theta\le1$, with the following errors.
Since $H_{i,s}$ contains $\widehat\chi_i$, the differences are
supported on $T_i(B_{2r_c}\setminus B_{r_c})$, of $\mu$-measure
$O(t^4)$. The lifts, the multipliers and
their first two derivatives at fixed $z$ are bounded there.
For $\chi_i w_i\circ T_i$ this follows from the pole bounds above.
For $|a|\le2$, the differentiated differences, including $H_{i,s}$,
have $L^p$ norms at most $C_p t^{4/p}$.
For the exponential difference and pure $x$ derivatives the bound
is $C_p u t^{4/p}$. Pairing with a bounded second factor through $P$
costs $O(t^4)$, or $O(ut^4)$ in the latter case, by symmetry and
$L^\infty$ contraction. A unit test on either factor costs
$O(t^{4/p})$ by H\"older and $L^p$ contraction, $1<p<2$.
Lemma~\ref{lem:transported-positive-inverse} uses exact core transport
on the whole cutoff support, so these bounds include derivatives
of the forms at fixed test vectors.

For $1<p_1<2$ and $j\le2$,
\[
 \|D_x^je_i\|_{p_1}\le C(t^2+t\gamma u+\gamma^2u^2),\qquad
 \|D_x^j(g_i-1)\|_{2p_1}\le C(t+\gamma u).
\]
Indeed the background has quadratic remainder $Ct^2(1+|z|^2)$.
The other errors are bounded by products of the first differences,
using \eqref{eq:odd-lift-rates}, $|z|\in L^{2p_1}$ and the
bounded exponential of the actual background. The missing cap has
$L^{p_1}$ size $O(t^{4/p_1})$ for bounded factors, and
$t\|z\|_{L^{p_1}(|z|>c/t)}=O(t^{4/p_1})$.
For derivatives of order at most two involving $\boldsymbol\tau$,
replace $\gamma u$ by $\gamma$ in both bounds.
Contractivity of $P$ yields
\begin{equation}\label{eq:profile-marginal}
 g_i P g_i=1+(I+P)\{t(h_i^1+w_i)+d_i\}
       +O_{L^{p_1}}(t^2+t\gamma u+\gamma^2u^2).
\end{equation}
The first spatial term has zero mean. On separated caps the normalized
cross marginal is bounded by $Ct^\alpha(1+|z|^2)^{\alpha/2}$.
Thus the cross integrals are $O(t^\alpha)$ through two derivatives,
even against one unit test. The exterior terms are $O(t^4)$ by
\eqref{eq:outer-normalized-density-order}. The normalized denominator is
$m+O(t^\alpha+t^2+t\gamma u+\gamma^2u^2)$.

\emph{Cancellation on the positive space.}
For $v=\mathcal T_p v_*$, $\|v_*\|_{H^2}\le1$, the pullback
$v_i=v\circ T_i^{-1}$ has bounded finite $L^q$ norms, mean $O(t^4)$
and zero first harmonics. Set $\widehat\chi_i=\chi_i\circ T_i^{-1}$.
By conformal invariance and \eqref{eq:annular-profile-bound}, for $|a|\le2$,
\[
 \left|D_p^a\left(\int U P_4v-
 t\sum_i\int \widehat\chi_i(P_4w_i)v_i\,d\eta\right)\right|\le Ct^2 .
\]
Indeed the projection of $U$ leaves the pairing with $v$ unchanged.
In the Paneitz form, moving $\chi_i$ from $w_i\circ T_i$ to $v$
introduces only annular terms with at most two spatial derivatives
on either factor. Their cost before multiplication by $t$ is $O(t)$,
also after differentiating in the transported chart.

On the support of $\widehat\chi_i$, $v_i$ is fixed up to the mean
and the finite-rank corrections of Lemma~\ref{lem:transported-positive-inverse}.
In the self marginal insert the same $\widehat\chi_i$ at cost
$O(t^4)$ by the exterior density estimate. We have
$\int\widehat\chi_i v_i\,d\mu=0$ and
$\int\widehat\chi_i v_i\eta_k\,d\mu=O(t^4)$ for $1\le k\le5$,
also through two derivatives. For the latter subtract the exterior
integral from the exact harmonic constraint. The coefficient of
each marginal is $M+O(E)$, with $x$ derivatives of its error $O(E)$
and relative derivatives $O(\gamma)$. Since $M\,d\mu=\kappa_\alpha\mu_0\,d\eta$,
the order $t$ terms cancel by the equation for $w_i$ up to the first
harmonic projection. The remaining $(I+P)d_i$ costs $O(\gamma u)$
or $O(\gamma)$ with a relative derivative. This proves the estimates
for the positive component of $F$.

\emph{Amplitude tests.}
The Paneitz pairings of $U$ and $W$ with each $\eta_{i,t}$ are
zero and $M+O(t^4)$, respectively. The shift costs $O(\gamma u)$ on
relative tests and $O(\gamma^2u)$ on $H_t$ since $\sum_i\tau_i=0$.
The spatial term in \eqref{eq:profile-marginal} is odd. Thus
\[
 \left|\int (I+P)(h_i^1+w_i)d_{ij}\,d\mu\right|\le C\gamma t .
\]
This estimate includes two derivatives by \eqref{eq:odd-lift-rates}.
The means of $d_i$ are $O(t^4u)$. On a self pair one may
test with $\delta_{ij}+d_{ij}$ at the annular cost above.
Hence the relative component of $F$ is $O(E)$ through two $x$
derivatives and $O(\gamma)$ with a relative derivative.

For the common test subtract one from $H_t$ in the nonlinear
average and retain $-\delta$ separately. Replace the difference
by $h_i^0$ under the self integral at cost $O(t^4)$. By
\eqref{eq:odd-lift-rates},
\[
 \left|\int h_i^0\,d\mu\right|\le Ct^4,\qquad
 \left|\int h_i^0(I+P)d_i\,d\mu\right|\le C\gamma^2u .
\]
The spatial term costs $O(\gamma t^2)$ by oddness. For the remainder
in \eqref{eq:profile-marginal}, use
$\|h_i^0\|_{p_1/(p_1-1)}\le C\gamma$. On a cross pair replace
$H_t\circ T_i^{-1}-1$ by $h_i^0$ with an exterior error $O(t^4)$.
Then
\[
 t^\alpha\int (1+|z|^2)^{\alpha/2}|h_i^0|\,d\mu
 \le Ct^\alpha\|h_i^0\|_3\le C\gamma t^\alpha .
\]
By \eqref{eq:odd-lift-rates} and the differentiated marginal estimates
these bounds hold through two $x$ derivatives. Dividing by the
normalized denominator, which tends to $m$, gives
\[
 \sum_{j\le2}|D_x^j(b_0+\delta)|
 \le C\{t^4+\gamma^2u+\gamma(t^\alpha+t^2+t\gamma u+\gamma^2u^2)\}
 \le C\gamma E .
\]
For a derivative involving $\boldsymbol\tau$, replace $u$ by one
on the right. The derivative of the shift against $H_t$ is still
$O(\gamma^2)$ by \eqref{eq:appendix-capacity-matrix}. Since
$t^\alpha=o(\gamma)$, the resulting bound is $O(\gamma^2)$.
\end{proof}

\begin{lemma}\label{lem:partial-common-source}
In \eqref{eq:affine-profile-chart} solve $I_Y=0$ first, with
$c$ fixed, and put
\[
 J^*(p,c)=I(p,c,Y(p,c)),\quad S(p)=J^*_c(p,0),\quad
 R_Y=J^*(p,0)-I(p,0,0).
\]
For $|c|\le c_1$ with $c_1$ small, the partial solution is unique
in a fixed small ball. We have
\begin{equation}\label{eq:partial-rates}
 \begin{aligned}
 \sum_{j\le2}\|D_x^jY(p,0)\|&\le CE,&
 \sum_{j\le2}|D_x^j S|&\le CB,\\
 \sum_{1\le k,\,j+k\le2}\|D_x^jD_{\boldsymbol\tau}^kY(p,0)\|&\le C\gamma,&
 \sum_{1\le k,\,j+k\le2}\|D_x^jD_{\boldsymbol\tau}^k S\|&\le C\gamma^2 .
 \end{aligned}
\end{equation}
The equation $J^*_c(p,c)=0$ has a unique small solution $c_*$.
With $B_0=|\delta|+\gamma E\le 2 B$,
\[
 \sum_{j\le2}|D_x^j(S+\delta)|\le C\gamma E,\qquad
 c_*=\frac{\delta}{m\gamma}+O(E),\qquad |c_*|\le CB_0/\gamma.
\]
Set $R_c=J^*(p,c_*)-J^*(p,0)$. Then
\begin{equation}\label{eq:two-increments}
 \begin{array}{c|ccc}
 &\displaystyle\sum_{j\le2}|D_x^jR|
 &\|R_{\boldsymbol\tau}\|+\|R_{x\boldsymbol\tau}\|
 &\|R_{\boldsymbol\tau\boldsymbol\tau}\|\\ \hline
 R_Y & O(E^2)& O(\gamma E)&O(\gamma^2)\\
 R_c & O(B_0^2/\gamma)&O(\gamma B+B^2/\gamma)&O(\gamma^3+B).
 \end{array}
\end{equation}
\end{lemma}

\begin{proof}
At fixed $c$ the relative amplitude and positive blocks have a uniformly
bounded joint inverse by Proposition~\ref{prop:appendix-spectral-gluing}
and Lemma~\ref{lem:transported-positive-inverse}.
The estimates persist for \eqref{eq:affine-profile-chart} since $U$ is
$O(t)$ in the positive norm. For bounded small $Y,c$, the nonlinear
Hessian annihilates constants in either slot. Replacing $H_t$ by
$H_t-1$ in each common slot gives
\begin{equation}\label{eq:frozen-blocks}
 I_{cY}=O(\gamma),\qquad
 I_{cc}=m\gamma+O(\gamma^2),\qquad
 \|(I_{YY})^{-1}\|\le C .
\end{equation}
For $I_{cc}$ the first term is the capacity. The other terms
have two factors $H_t-1$ and hence cost $O(\gamma^2)$.
The bounds for the errors hold through two $p$ derivatives and two
further derivatives in $c,Y$. Indeed the extra factors in the
differentiated integrals are unit tests in the split norm. Use
\eqref{eq:split-exponential-bound}, \eqref{eq:odd-lift-rates} and
the kernel estimate of Lemma~\ref{lem:transported-positive-inverse}.
These estimates concern the forms after the change of variables.
They cover mixed directions and bound all derivatives of $I_{YY}$
used below.

In particular $\|I_Y(p,c,0)\|\le C(E+\gamma|c|)$.
For $A_0=I_{YY}(p,c,0)$, the map $Y\mapsto Y-A_0^{-1}I_Y(p,c,Y)$
has derivative of norm at most $C\|Y\|$. On a sufficiently small
fixed ball it is a contraction into itself for small $t$. Hence
$\|Y(p,c)\|\le C(E+\gamma|c|)$.
For $F=I_Y$ and $A=F_Y$ at the partial solution, one has
\[
 AY_i=-F_i,\qquad
 AY_{ij}=-F_{ij}-F_{iY}Y_j-F_{jY}Y_i-F_{YY}[Y_i,Y_j].
\]
At $c=0$ the change in each partial derivative of $F$ from $Y=0$ to
$Y=Y(p,0)$ is $O(E)$. Since $E=O(\gamma)$, the identities and
\eqref{eq:profile-source-estimates} give \eqref{eq:partial-rates}
for $Y(p,0)$. For $|c|\le c_1$, the same identities with
\eqref{eq:frozen-blocks} bound all derivatives through order two,
including $c$ derivatives.
Now $S=I_c(p,0,Y(p,0))$. Its difference from $I_c(p,0,0)$ costs
$C\gamma E$ through two $x$ derivatives, and $C\gamma^2$ if one of
the derivatives is relative. For example,
\[
 S_{ij}=I_{cij}+I_{ciY}Y_j+I_{cjY}Y_i+
               I_{cYY}[Y_i,Y_j]+I_{cY}Y_{ij}.
\]
By \eqref{eq:profile-source-estimates}, $S+\delta$ is
$O(\gamma E)$ through two $x$ derivatives. Since $\gamma E\le B$,
this also proves the bound for $S$ in \eqref{eq:partial-rates}.
Finally,
\[
 d=J^*_{cc}=I_{cc}-I_{cY}(I_{YY})^{-1}I_{Yc}
 =m\gamma+O(\gamma^2),\qquad
 \sum_{j\le2}|D^j_{p,c}d|\le C\gamma .
\]
For the derivative bounds use $D A^{-1}=-A^{-1}(D A)A^{-1}$ and
\eqref{eq:frozen-blocks}.
Since $B_0/\gamma$ is small in \eqref{eq:correction-range},
$J^*_c$ is strictly increasing with opposite signs at $\pm c_1$.
Its zero satisfies
\[
 c_*=-\frac{S}{\int_0^1 d(p,sc_*)\,ds}
 =\frac{\delta+O(\gamma E)}{m\gamma+O(\gamma^2)}
 =\frac{\delta}{m\gamma}+O(E).
\]

For the energy estimates, let $G(p,z)$ be the energy at either step
and $z_*(p)$ its stationary variable. Write
$R=G(p,z_*)-G(p,0)$. The identities
\begin{equation}\label{eq:reduced-Schur-formula}
 \begin{aligned}
 R_i&=\int_0^1 G_{iz}(p,sz_*)[z_*]\,ds,\\
 R_{ij}&=\int_0^1 G_{ijz}(p,sz_*)[z_*]\,ds
       -G_{iz}(p,z_*)G_{zz}(p,z_*)^{-1}G_{zj}(p,z_*)
 \end{aligned}
\end{equation}
follow by stationarity. For $z=Y$ the integrands before application
to $z_*$ are $O(E)$ for pure $x$ derivatives and $O(\gamma)$
for relative or mixed derivatives. Taylor's formula gives $R_Y=O(E^2)$.
This proves the first row.

For $z=c$, Taylor's formula gives $|R_c|\le CB_0^2/\gamma$.
Integrating the derivatives of $d$ from $0$ to $s$, for $|s|\le |c_*|$, gives
\[
 \begin{aligned}
 |J^*_{xc}(s)|+|J^*_{xxc}(s)|&\le C(B_0+\gamma|s|),\\
 |J^*_{\boldsymbol\tau c}(s)|+|J^*_{x\boldsymbol\tau c}(s)|
 +|J^*_{\boldsymbol\tau\boldsymbol\tau c}(s)|
 &\le C(\gamma^2+\gamma|s|).
 \end{aligned}
\]
For the pure $x$ derivatives \eqref{eq:reduced-Schur-formula} gives
$C(B_0|c_*|+B_0^2/\gamma)\le CB_0^2/\gamma$. The mixed derivative is
\[
 (R_c)_{x\boldsymbol\tau}
 =\int_0^{c_*} J^*_{x\boldsymbol\tau c}(s)\,ds
  -J^*_{xc}(c_*)d(c_*)^{-1}J^*_{c\boldsymbol\tau}(c_*).
\]
Its norm is at most $CB(\gamma^2+B)/\gamma$.
By \eqref{eq:reduced-Schur-formula}, the pure relative Hessian is bounded by
$C[B(\gamma^2+B)+(\gamma^2+B)^2]/\gamma$.
Since $B=O(\gamma)$, this proves the second row.
\end{proof}

\begin{proposition}\label{prop:correction}
The correction in Lemma~\ref{lem:preliminary-correction} satisfies
\begin{equation}\label{eq:psi-refined-estimate}
 \|\psi\|_{H^2}
 \le C\left(t|\nabla\mathcal F_m|+\sqrt{\gamma}\,|\boldsymbol\tau|
                +\frac{|\delta|+t^\alpha}{\sqrt{\gamma}}\right).
\end{equation}
In the notation of \eqref{eq:affine-profile-chart} one has
$|\boldsymbol q|+\|\omega\|_{H^2}\le CE$ and $|c_*|\le CB/\gamma$.
\end{proposition}

\begin{proof}
By Lemma~\ref{lem:partial-common-source}, differentiating $I_Y=0$
in $c$ gives $Y_c=O(\gamma)$. Use \eqref{eq:partial-rates} at $c=0$.
Thus $\|Y(p,c_*)\|\le C(E+\gamma|c_*|)\le CE$.
The two stationarity equations and uniqueness in
\eqref{eq:split-normal-ball} give
\[
 \psi=U+V_t(-\boldsymbol\tau+\boldsymbol q+c_*{\mathbf 1})
               +\mathcal T_p\omega .
\]
Apply \eqref{eq:amplitude-lift-norm} and
$\|U\|_{H^2}\le Ct|\nabla\mathcal F_m|$ to obtain
\eqref{eq:psi-refined-estimate}.
\end{proof}

The projected equation leaves the residual
\begin{equation}\label{eq:kernel-residual}
 \mathcal S_{\rho,K}(W+\psi)
 =\sum_{i=1}^m\sum_{k=0}^4c_{i,k}
 \sigma_i\Theta_{i,k}.
\end{equation}

\section{The reduced functional}\label{sec:b-reduced}

In the coordinates of Section~\ref{sec:b-reduction}, write
$p=(x,\boldsymbol\tau)$, $x=(\log t,\boldsymbol\xi)$.
All derivatives in $x$ keep $\delta$ and $\boldsymbol\tau$ fixed.
On compact sets of separated centers define
\begin{equation*}
 \widetilde{\mathcal J}_\rho
 (t,\boldsymbol\tau,\boldsymbol\xi)
 =\mathcal J_{\rho,K}
 \left(W_{t,\boldsymbol\tau,\boldsymbol\xi}
 +\psi(t,\boldsymbol\tau,\boldsymbol\xi,\delta)\right).
\end{equation*}

\begin{lemma}\label{lem:critical-equivalence}
The corrected function $W+\psi$ solves \eqref{eq:intro-normalized} if and only if
\begin{equation*}
 \partial_t\widetilde{\mathcal J}_\rho=0,
 \qquad
 \nabla_{\boldsymbol\tau}
 \widetilde{\mathcal J}_\rho=0,
 \qquad
 \nabla_{\boldsymbol\xi}
 \widetilde{\mathcal J}_\rho=0.
\end{equation*}
\end{lemma}

\begin{proof}
Since $\prod_i\lambda_i=1$,
\[
 d\log s_i=d\log t+d\log\lambda_i-b_\alpha^{-1}d\tau_i,\qquad
 d\log t=m^{-1}\sum_i d\log s_i .
\]
Thus we may vary the $s_i$ and $\xi_i$ independently. Set
\[
 \partial_{i,0}=s_i\partial_{s_i},\qquad
 \partial_{i,k}=s_i\nabla_{\xi_i,e_{i,k}}
      \big|_{\boldsymbol s\ {\rm fixed}}\qquad(1\le k\le4).
\]
These directions span the parameter tangent space and
$\partial_a W=Z_a$ for $a=(j,\ell)$. By \eqref{eq:kernel-residual},
\begin{equation}\label{eq:reduced-gradient-matrix}
 \partial_a\widetilde{\mathcal J}_\rho
 =\sum_{i,k}c_{i,k}\int\Theta_{i,k}(Z_a+\partial_a\psi)\,d\sigma_i .
\end{equation}
By \eqref{eq:normal-space},
\[
 \int\Theta_{i,k}\partial_a\psi\,d\sigma_i
 =-\int\psi\,\partial_a(\Theta_{i,k}\,d\sigma_i).
\]
Here $\Theta_{i,k}=\partial_{i,k}m_{s_i,\xi_i}$. The denominator
$4s_i^2+(1-s_i^2)|x-\xi_i|^2$ is comparable to $s_i^2+|x-\xi_i|^2$.
Its first two scaled derivatives are $O(s_i^2+|x-\xi_i|^2)$.
Thus the corresponding derivatives of $m_{s_i,\xi_i}$ are bounded.
Since
$d\sigma_i=M_\alpha e^{q_\alpha m_{s_i,\xi_i}}d\xi/|\mathbb S^4|$,
\[
 |\partial_a(\Theta_{i,k}\,d\sigma_i)|\le C\,d\sigma_i,\qquad
 \partial_a\int\Theta_{i,k}\,d\sigma_i=0 .
\]
Subtracting $\langle\psi\rangle_i=M_\alpha^{-1}\int\psi\,d\sigma_i$ gives
\[
 \left|\int\psi\,\partial_a(\Theta_{i,k}\,d\sigma_i)\right|
 \le C\|\psi-\langle\psi\rangle_i\|_{L^2(d\sigma_i)}
 \le C\|\psi\|_P\le C(r_0+|\boldsymbol\tau|).
\]
The last two inequalities follow from conformal invariance,
Poincar\'e's inequality and \eqref{eq:split-normal-ball}.
The matrix in \eqref{eq:reduced-gradient-matrix} is therefore an
$O(r_0+|\boldsymbol\tau|)$ perturbation of \eqref{eq:kernel-Gram}.
It is invertible for small $r_0$ and $|\boldsymbol\tau|$, so stationarity
is equivalent to $c_{i,k}=0$ for all $i,k$.
\end{proof}

\subsection{Expansion at fixed relative scales}

In the affine chart \eqref{eq:affine-profile-chart} retain the
notation $a,u,E,B$ and assume
\begin{equation}\label{eq:full-range}
 0<t<t_0,\qquad u\le\eta_0\gamma,\qquad
 a\le\varepsilon_0\gamma^2 .
\end{equation}
Choose $\eta_0>0$ small enough for \eqref{eq:correction-range} to
hold for small $t$, then fix $\varepsilon_0>0$ sufficiently small.
Write $|R|_{2,x}=\sum_{j=0}^2|D_x^jR|$. By \eqref{eq:affine-profile-chart}
and the definitions of $R_Y$ and $R_c$,
\[
 \widetilde{\mathcal J}_\rho=I(p,0,0)+R_Y+R_c .
\]

\begin{lemma}\label{lem:base-energy}
Let $I_0(p)=I(p,0,0)$ and $W_0=W_{t,0,\boldsymbol\xi}$.
For $\boldsymbol\tau=0$ let $r_i^0$ be the source in
\eqref{eq:odd-profile}. Put
\[
 Q_\alpha(\boldsymbol\xi)
   =\sum_i\left\langle r_i^0,
       (\mathcal L_0|_{\mathcal X_+})^{-1}r_i^0\right\rangle .
\]
In the range \eqref{eq:full-range},
\[
 I_0(p)=\mathcal J_{\rho,K}(W_0)
       -\tfrac12 t^2 Q_\alpha(\boldsymbol\xi)
       +\tfrac12\gamma u^2+R_0 .
\]
The remainder satisfies
\[
 \begin{aligned}
 |R_0|_{2,x}&\le o(t^\alpha)+C(|\delta|t^2+t^\alpha u+\gamma^2u^2),\\
 |D_{\boldsymbol\tau}R_0|+\|D_xD_{\boldsymbol\tau}R_0\|
    &\le C(t^\alpha+\gamma^2u),\\
 \|D^2_{\boldsymbol\tau\boldsymbol\tau}R_0\|&\le C(t^\alpha+\gamma^2).
 \end{aligned}
\]
\end{lemma}

\begin{proof}
The Paneitz part of $I_0$ equals
\[
 \tfrac12\|W\|_P^2+
 \tfrac12\boldsymbol\tau^TC(t)^{-1}\boldsymbol\tau
 +\tfrac12\|U\|_P^2+O(t^4).
\]
Indeed $(U,V_t(\boldsymbol\tau))_P=0$. In the cross term with $W$,
replacing full averages by cutoff averages costs $O(t^4)$. The
remaining sum vanishes since $\sum_i\tau_i=0$ and $c_i(U)=0$.
The same estimates hold through two derivatives in moving coordinates. By \eqref{eq:appendix-capacity-matrix} the second
term is $\gamma u^2/2+O(\gamma^2u^2)$, with one factor $u$ lost per
relative derivative. By \eqref{eq:pair-paneitz} and the mean expansion,
the variation in $\|W\|_P^2$ from $\boldsymbol\tau=0$ is
$O(t^2u)+o(t^2)$ in $C_x^2$. The coefficients of
$s_i^2=t^2\lambda_i^2 e^{-2\tau_i/b}$ are smooth. Derivatives of total
order at most two involving a relative direction cost $O(t^2)$.
By \eqref{eq:annular-profile-bound} and the projection estimates,
\[
 \|U\|_P^2=t^2\sum_i\|w_i\|_P^2+O(t^4).
\]
On the cap the discarded part of each normalized profile has energy
$O(t^2)$ by the product rule, since
$w_i=O(|y|)$ and $|Dw_i|+|D^2w_i|\le C$ at the pole.

For the logarithm divide the denominator by
$\mathcal D_\alpha t^{-2b}$. On a self pair the constant part of
$-V_t(\boldsymbol\tau)$ removes the factor $e^{2\tau_i}$ exactly.
The remaining exponent on cap $i$ is
$\widetilde d_i=-\sum_j\tau_j(\eta_{j,t}\circ T_i^{-1}-\delta_{ij})$.
Omitting $\widetilde d_i$ and the $O(t^6)$ projection terms in $U$
gives the self mass
\[
 1+t^2 B_i(\boldsymbol\xi,\boldsymbol\tau)+o_{C^2}(t^2).
\]
The linear term of $H_{i,s}\exp(t w_i)$ in the inner chart is odd.
For the quadratic term, $w_i/\ell_i$ is independent of the scales.
Expand the background as in Proposition~\ref{prop:B-multibubble}. The integrable
majorant $C(1+|z|^2+|w|^2)$ gives the differentiated remainder by
truncation. The cap removed by the cutoff has mass $O(t^4)$.
The moments in $B_i$ have smooth scale factors. Comparing these
factors at $\boldsymbol\tau$ and zero gives a difference of
$O(t^2u)+o(t^2)$ in $C_x^2$ for the self mass.

Set $d_i=\widehat\chi_i\widetilde d_i$.
Replacing $e^{\theta\widetilde d_i}$ by $e^{\theta d_i}$,
$0\le\theta\le1$, costs $O_{C_x^2}(t^4u)$ by the annular estimates
in Lemma~\ref{lem:profile-transport}. With a relative derivative the
cost is $O(t^4)$ up to total order two. Differentiating at $\theta=0$
pairs $d_i$ with the constant marginal, the odd first moment and the
quadratic error. The three bounds are
\[
 Ct^4u,\qquad C\gamma t^2u,\qquad C\gamma t^2u.
\]
The second bound follows from \eqref{eq:odd-lift-rates} and the fact that
$P$ preserves parity. The third follows by H\"older with
$1<p_1<2$. The second variation inserts two copies of $d_i$ and
costs $C\gamma^2u^2$. These bounds persist for pure $x$ derivatives
through order two. For one relative derivative use
$\|D_{\boldsymbol\tau}d_i\|_{p_1'}\le C\gamma$ and
$\|(D_{\boldsymbol\tau}d_i)_{\rm odd}\|_2\le C\gamma t$.
The same bounds hold after a further $x$ or relative derivative.
The mixed cost is $O(t^2+\gamma^2u)$, and the relative Hessian costs
$O(t^2+\gamma^2)$.

On two distinct cores the leading weight after the shift is
\[
 \frac{2\kappa_\alpha I_\alpha^2}{M}
 t^\alpha\frac{(\lambda_i\lambda_j)^{\alpha/2}}{|\xi_i-\xi_j|^\alpha}
 \exp\left(-\frac{\alpha}{2b}(\tau_i+\tau_j)\right).
\]
Thus a relative derivative of the shifted pair has multiplier
$-\alpha(v_i+v_j)/(2b)$ in direction $v\in E_m$. The unshifted
multiplier in \eqref{eq:raw-cross-weight} has an additional
$v_i+v_j$. At the endpoint the unshifted error is given in
\eqref{eq:endpoint-raw-cross-derivatives}. For the shifted pair use the cross marginal estimate
in Lemma~\ref{lem:profile-transport}. The first moment is finite, so
the smooth factors and $tw_i$ contribute $O(t^{\alpha+1})$.
The lift errors contribute $O(t^\alpha\gamma u)$.
Both estimates hold through two $x$ derivatives. Thus the change from
$\boldsymbol\tau=0$ is $O(t^\alpha u)+o(t^\alpha)$ in $C_x^2$.
Derivatives of order at most two involving $\boldsymbol\tau$ are
$O(t^\alpha)$. The exterior errors are $O_{C^2}(t^4)$.
The normalized denominator stays bounded away from zero, so its
logarithm satisfies the same error bounds.

At $\boldsymbol\tau=0$ and $\alpha<2$, $U$ contributes
$O(t^2)+O(t^{\alpha+1})=o(t^\alpha)$ from self and cross interactions,
respectively. For $\alpha=2$, $U/t$ has zero
core means and no first harmonics up to the cutoff errors above.
Lemma~\ref{lem:endpoint-residual-profile} and
\eqref{eq:profile-marginal} give at $\boldsymbol\tau=0$
\[
 \begin{aligned}
 \mathcal J'_{mM,K}(W_0)[U]
   &=t^2\sum_i\langle r_i^0,w_i\rangle+o(t^2),\\
 \mathcal Q_{mM,K,W_0}(U,U)
   &=t^2\sum_i\langle\mathcal L_0w_i,w_i\rangle+o(t^2).
 \end{aligned}
\]
The rank-one term is $o(t^2)$ since the leading means vanish.
The third variation on three copies of $U$ is $O(t^3)$ by the
bounded normalized profiles. Changing the mass costs $O(|\delta|t^2)$
in this difference. All four bounds hold through two $x$ derivatives
by the core and annular estimates just proved. Substituting
$\mathcal L_0w_i=-r_i^0$ gives $-t^2 Q_2/2$.
\end{proof}

At $\alpha=2$ define
\begin{equation*}
 \widehat\Theta_m=\Theta_m^{(0)}+Q_2 .
\end{equation*}
Here $\Theta_m^{(0)}$ is given by
Proposition~\ref{prop:endpoint-ansatz-energy}.

\begin{proposition}\label{prop:full-reduced-expansion}
Under \eqref{eq:full-range},
\begin{align}
 \widetilde{\mathcal J}_\rho
 &=C_\rho-M\mathcal F_m-\frac{\delta}{m}\mathcal G_m
   +b\delta\log t+\tfrac12\gamma|\boldsymbol\tau|^2
   -\mathcal A_\rho t^\alpha+\mathcal E_\rho ,
 \label{eq:endpoint-full-reduced-expansion}\\
 \mathcal A_\rho&=
 \begin{cases}
 \rho\mathcal C_{\alpha,m}/2,&0<\alpha<2,\\
 \widehat\Theta_m/2,&\alpha=2 .
 \end{cases}\notag
\end{align}
Here $C_\rho$ is independent of $p$ and
\begin{align}
 |\mathcal E_\rho|_{2,x}
 &\le o(t^\alpha)+C(a^2/\gamma+a u+\gamma^2u^2),
 \label{eq:reduced-error}\\
 |D_{\boldsymbol\tau}\mathcal E_\rho|
 +\|D_xD_{\boldsymbol\tau}\mathcal E_\rho\|
 &\le C(a+\gamma^2u),\label{eq:endpoint-reduced-error}\\
 \|D_{\boldsymbol\tau\boldsymbol\tau}^2\mathcal E_\rho\|
 &\le C(\gamma^2+a).\label{eq:reduced-error-tau-second}
\end{align}
\end{proposition}

\begin{proof}
For $0<\alpha<2$, use \eqref{eq:B-multibubble} and
\eqref{eq:Paneitz-energy-expansion} at $\boldsymbol\tau=0$.
Since $S(0)=m$ and $H_\alpha(0,\boldsymbol\xi)=m\mathcal C_{\alpha,m}$,
\[
 \log\mathcal B_\alpha(Ke^{W_0},Ke^{W_0})
 =C-2b\log t+\frac2m\mathcal G_m+
      \mathcal C_{\alpha,m}t^\alpha+o(t^\alpha).
\]
By \eqref{eq:intro-Gm-secondary} the center term is
$M^2\sum_{i<j}G_P-(\rho/m)\mathcal G_m
=-M\mathcal F_m-(\delta/m)\mathcal G_m$.
At $\alpha=2$, Proposition~\ref{prop:endpoint-ansatz-energy}
gives the energy at $mM$. The logarithm in the term linear in $\delta$
equals $C-2b\log t+2\mathcal G_m/m+O(t^2)$.
These estimates include two $x$ derivatives by Proposition~\ref{prop:B-multibubble}.
Apply Lemma~\ref{lem:base-energy} and add \eqref{eq:two-increments}.
In \eqref{eq:full-range},
\[
 E^2+B^2/\gamma\le C(a^2/\gamma+\gamma^2u^2),\quad
 \gamma E+\gamma B+B^2/\gamma\le C(a+\gamma^2u).
\]
These inequalities and $B\le C(\gamma^2+a)$ give the three bounds.
\end{proof}

\begin{remark}\label{rem:endpoint-intrinsic}
On the separated configuration space put
\[
 T_m=M_2\left(m\mathcal C_{2,m}
             +2\sum_i\lambda_i^2\Delta_{\xi_i}\mathcal F_m\right).
\]
Let $\Pi_k$ denote spherical harmonic projection of degree $k$.
With $z_1=\eta_1/(1+\eta_5)$ and the $L^2(d\eta)$ norm, define
\[
 c_2=\frac{4\kappa_2^2}{M_2}
 \sum_{k\ge2}\frac{(\mu_0(2)+\mu_k(2))^2}
                    {\Lambda_k(2)}\|\Pi_k z_1\|_2^2 .
\]
By \eqref{eq:single-spectrum-special}, $0<c_2<\infty$.
Indeed $z_1\in L^2$ and has nonzero higher modes. Rotation invariance
in the tangent frame and \eqref{eq:odd-profile} give
\[
 \widehat\Theta_m=T_m+
 \left(\tfrac52+c_2\right)M_2\sum_i\lambda_i^2
                         |\nabla_i\mathcal F_m|^2 .
\]
On $\operatorname{Crit}\mathcal F_m$ we have
$\widehat\Theta_m=T_m=\Theta_m$ and $D\widehat\Theta_m=DT_m$.
On a critical manifold the intrinsic Hessians coincide, although the
ambient Hessians can differ.
\end{remark}

\subsection{The relative scale equation}

Before correction the order-one part of the relative energy is
\[
 \mathcal A_{\rho,m}(\boldsymbol\tau)
 =-\frac{\rho}{2}\log\left(m^{-1}\sum_i e^{2\tau_i}\right).
\]
Its Hessian at zero on $E_m$ is $-2\rho I/m$ since $\sum_i\tau_i=0$.
The joint leading Hessian on a relative scale and its raw amplitude
at $\rho=mM$ has diagonal entries $-2M,-2M+\gamma$ and off-diagonal
entry $-2M$. Its amplitude Schur complement is
\begin{equation}\label{eq:relative-Schur-computation}
 -2M-\frac{4M^2}{-2M+\gamma}
 =\frac{2M\gamma}{2M-\gamma}=\gamma+O(\gamma^2).
\end{equation}
The shift in \eqref{eq:affine-profile-chart} cancels the order-one term
in \eqref{eq:relative-Schur-computation} before differentiation.

\begin{lemma}\label{lem:relative-mixed-estimate}
In \eqref{eq:full-range} the relative Hessian lies between
$\gamma I/2$ and $3\gamma I/2$ on $E_m$ for $t$ small.
If also $u\le C_0a/\gamma$, then
\begin{equation}\label{eq:relative-Schur-size}
 \begin{aligned}
 \|\widetilde{\mathcal J}_{x\boldsymbol\tau}\|&\le Ca,\\
 \|\widetilde{\mathcal J}_{x\boldsymbol\tau}
 (\widetilde{\mathcal J}_{\boldsymbol\tau\boldsymbol\tau})^{-1}
 \widetilde{\mathcal J}_{\boldsymbol\tau x}\|&\le Ca^2/\gamma .
 \end{aligned}
\end{equation}
\end{lemma}

\begin{proof}
Equation \eqref{eq:reduced-error-tau-second} gives
$\widetilde{\mathcal J}_{\boldsymbol\tau\boldsymbol\tau}
=\gamma I+O(\gamma^2+a)$. Since $|D_x\gamma|=O(\gamma^2)$, \eqref{eq:endpoint-reduced-error}
bounds the mixed block by $C(a+\gamma^2u)$. For $u\le C_0a/\gamma$
this is $O(a)$. The inverse Hessian has norm at most $2/\gamma$.
\end{proof}

\begin{proposition}\label{prop:solve-relative-scales}
Fix $\eta_0$ as in \eqref{eq:full-range}. For $t$ small and
$a\le\varepsilon_0\gamma^2$, with $\varepsilon_0$ sufficiently small,
the relative equation has exactly one solution
$\boldsymbol\tau=\boldsymbol\tau(t,\boldsymbol\xi,\delta)$ in
$|\boldsymbol\tau|<\eta_0\gamma$. It is $C^1$ and satisfies
\begin{equation}\label{eq:endpoint-tau-estimate}
 |\boldsymbol\tau|+\|D_x\boldsymbol\tau\|\le Ca/\gamma .
\end{equation}
After substitution write $\widehat{\mathcal J}_\rho$ for the energy
and $\widehat{\mathcal J}_{2,\rho}$ for its endpoint case.
With errors in $C^2(x)$,
\begin{align}
 \widehat{\mathcal J}_\rho
 &=C_\rho-M\mathcal F_m-\frac{\delta}{m}\mathcal G_m
  +b\delta\log t-\frac{\rho}{2}\mathcal C_{\alpha,m}t^\alpha
    \notag\\
 &\quad+o(t^\alpha)+O(a^2/\gamma),\qquad 0<\alpha<2,
 \label{eq:reduced-after-tau}\\
 \widehat{\mathcal J}_{2,\rho}
 &=C_\rho-M_2\mathcal F_m-\frac{\delta}{m}\mathcal G_m
  +b_2\delta\log t-\tfrac12\widehat\Theta_mt^2
    \notag\\
 &\quad+o(t^2)+O(a^2/\gamma).
 \label{eq:endpoint-reduced-after-tau}
\end{align}
\end{proposition}

\begin{proof}
At $\boldsymbol\tau=0$,
$|\nabla_{\boldsymbol\tau}\widetilde{\mathcal J}_\rho|\le Ca$.
Lemma~\ref{lem:relative-mixed-estimate} gives on the boundary
\[
 \boldsymbol\tau\cdot\nabla_{\boldsymbol\tau}\widetilde{\mathcal J}_\rho
 \ge u(\gamma u/2-Ca)>0
\]
if $C\varepsilon_0<\eta_0/4$. The minimum on the closed ball is
interior. Strict convexity gives uniqueness and $u\le2Ca/\gamma$.
The implicit function theorem and \eqref{eq:relative-Schur-size}
give \eqref{eq:endpoint-tau-estimate}.
At the stationary point,
$D_x\widehat{\mathcal J}_\rho=D_x\widetilde{\mathcal J}_\rho$ and
\[
 D_x^2\widehat{\mathcal J}_\rho=
 \widetilde{\mathcal J}_{xx}
 -\widetilde{\mathcal J}_{x\boldsymbol\tau}
  (\widetilde{\mathcal J}_{\boldsymbol\tau\boldsymbol\tau})^{-1}
  \widetilde{\mathcal J}_{\boldsymbol\tau x}.
\]
The Schur term is $O(a^2/\gamma)$ by \eqref{eq:relative-Schur-size}.
Now apply \eqref{eq:reduced-error} and $\gamma u^2+a u\le Ca^2/\gamma$.
\end{proof}

\begin{remark}\label{rem:selected-scale-errors}
When $t^\alpha\asymp|\delta|$,
$a/\gamma^2=O(|\delta|\log^2|\delta|)=o(1)$ and
$a^2/\gamma=o(|\delta|)$. Over a compact Morse--Bott manifold
write $\boldsymbol\xi=\exp_y^\perp z$. The successive eliminations give
\[
 \begin{array}{c c c c}
 \text{variable}&\text{inverse norm}&\text{mixed block}&\text{Schur term}\\
 \boldsymbol\tau&O(\gamma^{-1})&O(a)&O(a^2/\gamma)\\
 z\in\nu_y\mathcal N&O(1)&O(a)&O(a^2)\\
 r&O(|\delta|^{-1})&O(|\delta|)&O(|\delta|).
 \end{array}
\]
Only the common scale $r=\log t$ contributes a Schur term of order
$|\delta|$ to the tangent Hessian in \eqref{eq:MB-tangent-Schur}.
\end{remark}

\section{Solutions and Morse indices}\label{sec:b-parameters}\label{sec:b-index}
Set $r=\log t$, $a=|\delta|+t^\alpha$, $M=M_\alpha$ and $b=b_\alpha$.
Write $\widehat{\mathcal J}$ for $\widehat{\mathcal J}_\rho$ when
$\alpha<2$ and for $\widehat{\mathcal J}_{2,\rho}$ when $\alpha=2$.
For $\mathcal A_\rho$ in \eqref{eq:endpoint-full-reduced-expansion},
Proposition~\ref{prop:solve-relative-scales} gives, at fixed $\rho$,
\begin{equation}\label{eq:scale-center-together}
 \begin{aligned}
 \partial_r\widehat{\mathcal J}
 &=b\delta-\alpha\mathcal A_\rho t^\alpha+R_1,\\
 \nabla_{\boldsymbol\xi}\widehat{\mathcal J}
 &=-M\nabla\mathcal F_m-\tfrac{\delta}{m}\nabla\mathcal G_m
              -t^\alpha\nabla\mathcal A_\rho+R_2,
 \end{aligned}
\end{equation}
where $\|R_j\|_{C^1(r,\boldsymbol\xi)}=o(t^\alpha)+O(a^2/\gamma)$.

\subsection{Isolated critical configurations}

\begin{proof}[Existence in Theorems~\ref{thm:existence}
and \ref{thm:endpoint-existence}]
Let $\varepsilon=\operatorname{sgn}(\delta)$. By excision we may
choose the isolating chart $D$ so that
$\varepsilon\mathcal A_{mM}>0$ on $\overline D$.
Put $q=t^\alpha/|\delta|$. Take $0<q_0<q_1$ such that
\[
 q_0<q_*(\boldsymbol\xi)
 =\frac{b}{\varepsilon\alpha\mathcal A_{mM}(\boldsymbol\xi)}
 <q_1\qquad(\boldsymbol\xi\in\overline D).
\]
On $\overline D\times[q_0,q_1]$, $a^2/\gamma=o(|\delta|)$
and $\partial_q=(\alpha q)^{-1}\partial_r$. Thus
\begin{equation}\label{eq:limiting-product-field}
 \left(-M^{-1}\nabla_{\boldsymbol\xi}\widehat{\mathcal J},
       \delta^{-1}\partial_r\widehat{\mathcal J}\right)
 \longrightarrow
 \left(\nabla\mathcal F_m,\ b-\varepsilon\alpha\mathcal A_{mM}q\right)
 \quad\text{in } C^1 .
\end{equation}
On the two faces $q=q_0,q_1$ the limiting last component is positive
and negative, respectively. On the lateral boundary
$\nabla\mathcal F_m\ne0$. The straight homotopy of the last component
to $(q_0+q_1)/2-q$ therefore preserves the degree. For small admissible
$\delta$ the degree of the perturbed field is
$-\deg(\nabla\mathcal F_m,D,0)\ne0$. By isolation all zeros converge
to $(\boldsymbol\xi_*,q_*(\boldsymbol\xi_*))$.
Lemma~\ref{lem:critical-equivalence} gives a solution with scale
\eqref{eq:main-scale-law} or \eqref{eq:endpoint-main-scale-law}.

The center equation gives $|\nabla\mathcal F_m|\le C|\delta|$.
Equations \eqref{eq:endpoint-tau-estimate} and \eqref{eq:psi-refined-estimate}
yield
\[
 |\boldsymbol\tau|\le C|\delta|/\gamma,\qquad
 \|\psi\|_{H^2}\le C|\delta|/\sqrt{\gamma}.
\]
If $D^2\mathcal F_m(\boldsymbol\xi_*)$ is nonsingular, the limiting
Jacobian at the zero in \eqref{eq:limiting-product-field} is block
triangular with invertible diagonal blocks. Denote it by $A$ and
the perturbed field by $F_\delta$. On a small fixed coordinate ball,
$\|I-A^{-1}DF_\delta\|\le1/2$ for small $|\delta|$. Integration along
segments gives injectivity. The implicit function theorem gives a
$C^1$ branch for $\delta\ne0$.
\end{proof}

\begin{proposition}\label{prop:prescribed-scale-endpoint}
Let $\alpha=2$, $K>0$ be $C^8$, and let $\boldsymbol\xi_*$ satisfy
\eqref{eq:main-degree-assumption} with $\Theta_m(\boldsymbol\xi_*)=0$.
For each sufficiently small $t>0$ there is a separated $m$-bubble
solution of mass $\rho_t=mM_2+\delta_t$ with geometric mean scale
$t$. Its parameters satisfy
\[
 \boldsymbol\xi_t\longrightarrow\boldsymbol\xi_*,\qquad
 \delta_t=o(t^2),\qquad |\boldsymbol\tau_t|=O(t^2|\log t|),\qquad
 \|\psi_t\|_{H^2}=O(t^2\sqrt{|\log t|}).
\]
If $D^2\mathcal F_m(\boldsymbol\xi_*)$ is nonsingular, then
\[
 \exp_{\boldsymbol\xi_*}^{-1}\boldsymbol\xi_t
 =-\frac{t^2}{2M_2}[D^2\mathcal F_m(\boldsymbol\xi_*)]^{-1}
                    \nabla T_m(\boldsymbol\xi_*)+o(t^2).
\]
\end{proposition}

\begin{proof}
Fix $t$ and put $\delta=t^2z$. In a relatively compact isolating
chart $D$ of nonzero degree about $\boldsymbol\xi_*$, take $A>0$
with $b_2 A>\sup_{\overline D}|\widehat\Theta_m|+1$.
Proposition~\ref{prop:solve-relative-scales} applies uniformly for
$|z|\le A$. Differentiate at fixed mass, then set $\rho=mM_2+t^2z$.
By \eqref{eq:scale-center-together}, the resulting field satisfies
\[
 \left(-M_2^{-1}\nabla_{\boldsymbol\xi}\widehat{\mathcal J}_{2,\rho},
         t^{-2}\partial_{\log t}\widehat{\mathcal J}_{2,\rho}\right)
 =
 \left(\nabla\mathcal F_m,\ b_2z-\widehat\Theta_m(\boldsymbol\xi)\right)+o(1)
\]
uniformly on $\overline D\times[-A,A]$ and is continuous there.
In the limit the center component does not vanish on $\partial D$
and the scale component has opposite signs at $\pm A$. Deforming
$\widehat\Theta_m$ to zero gives degree $\deg(\nabla\mathcal F_m,D,0)$.
Thus the field has a zero for every small $t$, and
Lemma~\ref{lem:critical-equivalence} gives a solution.
Every limit of these zeros satisfies
$\nabla\mathcal F_m=0$ and $b_2z=\widehat\Theta_m$.
By isolation and Remark~\ref{rem:endpoint-intrinsic} it is
$(\boldsymbol\xi_*,0)$, so $\delta_t=o(t^2)$.
The center equation now gives
\[
 M_2\nabla\mathcal F_m(\boldsymbol\xi_t)
 =-\tfrac12 t^2\nabla T_m(\boldsymbol\xi_*)+o(t^2)
\]
in normal coordinates. Inverting the Hessian when nonsingular gives
the displacement formula. Apply \eqref{eq:endpoint-tau-estimate}
and then \eqref{eq:psi-refined-estimate} with
$|\nabla\mathcal F_m(\boldsymbol\xi_t)|=O(t^2)$ to bound
$\boldsymbol\tau_t$ and $\psi_t$.
\end{proof}

\subsection{Morse--Bott configurations}

\begin{proof}[Proof of Theorem \ref{thm:morse-bott}]
Set $t^\alpha=q|\delta|$ with $q\in[q_0,q_1]\subset(0,\infty)$.
We choose the interval below. In a tube about $\mathcal N$ write
\begin{equation}\label{eq:morse-bott-tubular-coordinate}
 \boldsymbol\xi=\exp_y^\perp z,\qquad y\in\mathcal N,\quad
 z\in\nu_y\mathcal N.
\end{equation}
The normal Hessian $D^2_\nu\mathcal F_m$ has a uniformly bounded
inverse by \eqref{eq:morse-bott-condition} and compactness. In bundle
coordinates,
\[
 \mathcal F_m(y,z)=\mathcal F_m(y,0)
 +\tfrac12 D_\nu^2\mathcal F_m(y)[z,z]+O(|z|^3).
\]
Connectedness makes $\mathcal F_m(y,0)$ constant.
In a fixed splitting the implicit function theorem for the normal
gradient gives $C^5$ charts on $\mathcal N$. Taylor's formula then
applies also to the first two $y$ derivatives.
Thus $D_yD_z\mathcal F_m=O(|z|)$ and $D_y^2\mathcal F_m=O(|z|^2)$.
By \eqref{eq:scale-center-together} and
Remark~\ref{rem:selected-scale-errors}, the equation
$D_z\widehat{\mathcal J}=0$ has a unique small solution
\begin{equation}\label{eq:morse-bott-normal-solution}
 z=z(t,\delta,y),\qquad
 |z|+|D_yz|+|\partial_r z|=O(a).
\end{equation}
Indeed $D_z\widehat{\mathcal J}(y,0)=O(a)$ and the $zz$ block
there tends to $-M D_\nu^2\mathcal F_m$. At the solution the mixed
blocks are $O(a)$. This gives the derivative bounds by implicit
differentiation and a Schur correction of order $O(a^2)$.
Uniqueness identifies the solutions on overlapping charts.

Let $H(r,y)=\widehat{\mathcal J}(\exp r,\exp_y^\perp z)$ at this
solution. In $C^2(r,y)$ we obtain
\[
 H=C_\rho-\frac\delta m\mathcal G_m(y)
 +b\delta r-\mathcal A(y)e^{\alpha r}+o(|\delta|),
 \qquad \mathcal A=\mathcal A_\rho|_{\mathcal N}.
\]
Here $C_\rho$ absorbs $-M\mathcal F_m|_{\mathcal N}$.
At $\alpha=2$, Remark~\ref{rem:endpoint-intrinsic} gives
$\mathcal A=\Theta_m/2$ on $\mathcal N$.
Write $\mathcal A_0=\mathcal A_{mM}|_{\mathcal N}$.
On the admissible side,
\[
 \frac{H_r}{|\delta|}
  = b\operatorname{sgn}(\delta)-\alpha\mathcal A_0(y)q+o_{C^1(q,y)}(1).
\]
Choose $q_0,q_1$ so that all limiting roots lie in $(q_0,q_1)$.
Since $|\mathcal A_0|$ is bounded away from zero, the derivative
in $q$ has constant sign and is bounded away from zero. The unique
root $q_\delta(y)$ satisfies
\[
 q_\delta=\frac{b\operatorname{sgn}(\delta)}{\alpha\mathcal A_0}
              +o_{C^1(\mathcal N)}(1).
\]
Put $r_\delta=\alpha^{-1}\log(q_\delta|\delta|)$ and
$H_\delta(y)=H(r_\delta(y),y)$.
Since $\alpha\mathcal A t^\alpha=b\delta+o(|\delta|)$,
$H_\delta=C_\delta-\delta\mathcal P_{\alpha,m}+o(|\delta|)$.
Taking partial derivatives before substitution yields
\begin{align*}
 H_{rr}&=-\alpha b_\alpha\delta+o(|\delta|),\\
 H_{ry}&=-b_\alpha\delta\,D_y\log|\mathcal A|+o(|\delta|),\\
 H_{yy}&=-\frac\delta mD_y^2\mathcal G_m
 -\frac{b_\alpha\delta}{\alpha\mathcal A}D_y^2\mathcal A
 +o(|\delta|).
\end{align*}
The Schur complement in $r$ gives
\begin{align}
 D_y^2H_\delta
 &=H_{yy}-H_{yr}H_{rr}^{-1}H_{ry}\notag\\
 &=-\delta D_y^2\left(
 \frac{\mathcal G_m}{m}+\frac{b_\alpha}{\alpha}\log|\mathcal A|\right)
 +o(|\delta|)\notag\\
 &=-\delta D_y^2\mathcal P_{\alpha,m}+o(|\delta|).
 \label{eq:MB-tangent-Schur}
\end{align}
As $D_yH_\delta=H_y(r_\delta,y)$, we have
\[
 -\delta^{-1}\nabla_{\mathcal N}H_\delta
 =\nabla_{\mathcal N}\mathcal P_{\alpha,m}+o_{C^1(\mathcal N)}(1).
\]
Let $V$ be an isolating chart about $\boldsymbol\xi_*$ and
$d=\dim\mathcal N$. Homotopy invariance gives
\[
 \deg(\nabla_{\mathcal N}H_\delta,V,0)
 =(-\operatorname{sgn}\delta)^d
   \deg(\nabla_{\mathcal N}\mathcal P_{\alpha,m},V,0)\ne0.
\]
Thus $H_\delta$ has a critical point in $V$. Every such point
tends to $\boldsymbol\xi_*$ as $\delta\to0$.
Stationarity in the other variables and
Lemma~\ref{lem:critical-equivalence} give solutions with
\eqref{eq:main-scale-law} or \eqref{eq:endpoint-main-scale-law}.

Uniformly in $y$, \eqref{eq:morse-bott-normal-solution} yields
$|\nabla\mathcal F_m|=O(|\delta|)$. By
\eqref{eq:endpoint-tau-estimate} and \eqref{eq:psi-refined-estimate},
\begin{equation}\label{eq:morse-bott-correction-rate}
 |\boldsymbol\tau_\rho|
 \leq C|\delta|\log(1/|\delta|),
 \qquad
 \|\psi_\rho\|_{H^2}
 \leq C|\delta|\sqrt{\log(1/|\delta|)}.
\end{equation}

If $D^2_{\mathcal N}\mathcal P_{\alpha,m}(\boldsymbol\xi_*)$
is nonsingular, the segment argument following
\eqref{eq:limiting-product-field} applies to the divided gradient on
a small convex chart in $V$. This gives a unique local branch by
the implicit function theorem. Theorem~\ref{thm:converse-classification}
will yield \eqref{eq:scaled-modulation-neighborhood}.
Successively eliminating the relative scales, normal center
coordinates and common scale gives the leading diagonal blocks
\begin{equation*}
 \gamma(t)I_{E_m},
 \qquad -M_\alpha D^2_\nu\mathcal F_m,
 \qquad -\alpha b_\alpha\delta,
\end{equation*}
respectively. The last Schur complement is
\eqref{eq:MB-tangent-Schur}. At the critical point it equals
$-\delta D^2_{\mathcal N}\mathcal P_{\alpha,m}(\boldsymbol\xi_*)
+o(|\delta|)$ in local coordinates.
Lemma~\ref{lem:exact-Hessian-splitting} and
Proposition~\ref{prop:normal-index} add $m-1$ negative directions.
Thus the full Hessian is nonsingular and satisfies
\eqref{eq:morse-bott-index}.
\end{proof}

\subsection{Multiplicity on the unordered critical manifold}

\begin{proof}[Proof of Theorem~\ref{thm:MB-topological-multiplicity}]
Use a common interval $[q_0,q_1]$ on a finite atlas of $\mathcal N$.
The relative scales, normal displacement and common scale agree on
overlaps by uniqueness. They define a stationary graph $\Phi_\delta(y)$. By
\eqref{eq:MB-tangent-Schur},
\begin{equation}\label{eq:MB-global-stationary-energy}
 H_\delta(y):=\mathcal J_{mM_\alpha+\delta,K}(\Phi_\delta(y))
 =C_\delta-\delta\mathcal P_{\alpha,m}(y)+o(|\delta|)
 \quad\text{in }C^2(\mathcal N).
\end{equation}
Stationarity and Lemma~\ref{lem:critical-equivalence} give
$\mathcal J'_{mM_\alpha+\delta,K}(\Phi_\delta(y))=0$
if and only if $D_yH_\delta=0$. Identical radial cutoffs and uniqueness
make $H_\delta$ invariant under $\mathfrak G$. The action is free
since the centers are distinct. Thus $H_\delta$ descends to the
compact manifold $\mathcal N/\mathfrak G$.

By \eqref{eq:morse-bott-condition} and compactness, $\mathcal N$ is
an isolated component of $\operatorname{Crit}\mathcal F_m$.
Take disjoint tubes around distinct permutation images. Suppose two
different orbits give the same solution along $\delta_n\to0$.
Both remainders vanish in the limit by \eqref{eq:morse-bott-correction-rate}.
Lemma~\ref{lem:modulation} identifies their parameters up to a
permutation, necessarily in $\mathfrak G$ by disjointness. Tubular
projection then identifies the two orbits, a contradiction.
The Lusternik--Schnirelmann critical-point theorem on a compact manifold
\cite{CorneaLuptonOpreaTanre} gives at least
$\operatorname{cat}(\mathcal N/\mathfrak G)$ critical points. Formula
\eqref{eq:MB-global-stationary-energy} shows that all limiting centers
belong to $\operatorname{Crit}(\mathcal P_{\alpha,m}|_{\mathcal N})$.
The scales and bounds in \eqref{eq:morse-bott-correction-rate}
are uniform on the graph.

Suppose the descended potential is Morse. Put
$P_*=-\operatorname{sgn}(\delta)\mathcal P_{\alpha,m}$ on the quotient.
By \eqref{eq:MB-global-stationary-energy},
$(H_\delta-C_\delta)/|\delta|\to P_*$ in $C^2$.
Choose disjoint isolating neighborhoods of the finitely many critical
points of $P_*$. The degree in each neighborhood is $\pm1$.
Local injectivity gives one critical point of $H_\delta$ there.
The gradient of $P_*$ stays bounded away from zero on the complement,
which excludes further critical points on the graph.
By Theorem~\ref{thm:morse-bott} the corresponding branches are
nondegenerate. Their indices equal the Morse indices of $P_*$ plus
$\ell_\delta$. The normal index is constant since $\mathcal N$ is
connected and the normal Hessian is nonsingular.

The strong Morse inequalities for $P_*$ over $\mathbb Z_2$
\cite{MilnorMorse} give \eqref{eq:MB-Morse-polynomial} after the
index shift by $\ell_\delta$. Setting $z=1,-1$ gives
\eqref{eq:MB-Betti-Euler-counts}.
\end{proof}

\subsection{Mass and scale balance in a fixed neighborhood}

\begin{lemma}\label{lem:fixed-neighborhood-bootstrap}
Assume the hypotheses of Theorem~\ref{thm:converse-classification}.
Let $s_i,\xi_i,\psi$ be given by Lemma~\ref{lem:modulation} and set
$T=\max_i s_i$. For $\varepsilon_*$ sufficiently small,
$s_i\asymp T$ for every $i$. With $\beta=\operatorname*{min}(1,\alpha)$,
the parameters in \eqref{eq:scales-parametrization} satisfy
\begin{equation}\label{eq:entry-estimate}
 |\delta|+\sqrt{\gamma}\|\psi\|_P+
 \gamma(|\boldsymbol c|+|\boldsymbol\tau|)\le C_\beta t^\beta,
 \qquad c_i=M_\alpha^{-1}\int\chi_i\psi\,d\sigma_i .
\end{equation}
\end{lemma}

\begin{proof}
Suppress the sequence index. Put $p_i=p_{s_i,\xi_i}$,
$\ell_i=\log(1/s_i)$ and $\ell=\operatorname*{min}_i\ell_i=\log(1/T)$.
Fix $8r_c<d_1<d_0$. By \eqref{eq:modulation-uniform-inverse},
$T\to0$, $\|\psi\|_{H^2}\le C\varepsilon_*$ and, for $i\ne j$,
\[
 |\xi_i-\xi_j|\ge d_0-C\varepsilon_*\max_k s_k^0\ge d_1
\]
for all large $n$. We first estimate the fractions of the total
mass carried by the individual cores. All bounds on
$\mathcal C_m(d_1)$ are independent of $\rho$ and of the scale ratios.

\emph{Full averages.}
Set $\widehat v_i=v\circ T_i^{-1}$,
$\langle v\rangle_i=M^{-1}\int v\,d\sigma_i=\int\widehat v_i\,d\mu$.
Let $\Pi$ be the energy projection onto $\mathcal K^\perp$. Put
\[
 R_j=M^{-1}\Pi p_j,\qquad
 \Gamma_{ij}=(R_i,R_j)_P=\langle R_j\rangle_i .
\]
Indeed $(R_j,v)_P=\langle v\rangle_j$ for $v\in\mathcal K^\perp$.
Since $|(p_j,Z_{i,k})_P|\le M\|Z_{i,k}\|_\infty\le C$,
the Gram estimate in Lemma~\ref{lem:modulation} bounds the projection
coefficients. Hence
\begin{equation}\label{eq:individual-capacities}
 \Gamma_{ij}=\frac{\ell_i}{8\pi^2}\delta_{ij}+O(1),\qquad
 \|\Gamma^{-1}\|\le C/\ell,\qquad
 \|R_j\circ T_i^{-1}-\Gamma_{ij}\|_p\le C_p
\end{equation}
for every fixed finite $p>1$. For the diagonal use
$\|p_i\|_P^2=-2M\overline m_i$ and $2b/M=1/(8\pi^2)$.
After subtraction of its average the pullback of $p_i$ is bounded
by $C(1+\log(1+|z|^2))$. For $j\ne i$, $p_j$ is bounded near
$\xi_i$. Outside this ball $d\sigma_i/d\xi=O(s_i^4)$ and
$\|p_j\|_{L^p(d\xi)}\le C_p$ by the explicit logarithm.

Write
\[
 n_i=\langle\psi\rangle_i,\qquad e=\Gamma^{-1}n,\qquad
 \psi=\sum_j e_jR_j+\omega,\qquad
 V_j=\sum_k R_k(\Gamma^{-1})_{kj}.
\]
Then $\langle\omega\rangle_i=0$, $\langle V_j\rangle_i=\delta_{ij}$,
$(\psi,V_j)_P=e_j$ and
$\|\psi\|_P^2=e^T\Gamma e+\|\omega\|_P^2$. Set
$d=|e|+\|\omega\|_P$, $w_i=\widehat\psi_i-n_i$, $v_i=\widehat\omega_i$.
By \eqref{eq:individual-capacities}, the energy identity and conformal invariance,
\[
 \begin{aligned}
 d&\le C\varepsilon_*,& |n_i|&\le C\varepsilon_*\sqrt{\ell_i},&
 \|V_j\circ T_i^{-1}-\delta_{ij}\|_p&\le C_p/\ell,\\
 \|w_i-v_i\|_p&\le C_p|e|,&
 \|w_i\|_p&\le C_p d,&
 \|w_i\|_{H^2}&\le C\varepsilon_* .
 \end{aligned}
\]
By \eqref{eq:normal-space}, $w_i,v_i\perp\mathcal H_0\oplus\mathcal H_1$.
Adams' inequality and H\"older's inequality give
\[
 \|e^{w_i}-1-w_i\|_p\le C\|w_i\|_{4p}^2\|e^{|w_i|}\|_{2p}\le C_p d^2 .
\]

\emph{Mass fractions.}
Let $f=Ke^{W+\psi}$, $f_i=\chi_i f$, $f_0=f-\sum_i f_i$ and
$B=\mathcal B_\alpha(f,f)$. Write
\[
 a_i=A_i s_i^{-b}e^{n_i},\quad
 \pi_i=\mathcal B_\alpha(f_i,f_i)/B,\quad
 g_i^{\rm sol}=H_{i,s}e^{w_i}.
\]
Use the exact expression for $H_{i,s}$ in \eqref{eq:raw-multiplier}
at the independent scales. For $g=g_i^{\rm sol}$, conformal covariance
on core $i$ gives
\begin{equation}\label{eq:actual-masses}
 \begin{aligned}
 B\pi_i&=B_\alpha^0 e^{-2\beta_\alpha}a_i^2 p_i^*,&
 p_i^*&=\int g P g\,d\mu,\\
 B^{-1}\mathcal B_\alpha(f_i v,f_i)
 &=\pi_i\int\widehat v_i\,\frac{g P g}{p_i^*}\,d\mu .
 \end{aligned}
\end{equation}
The Green expansion gives
$|H_{i,s}(S(z))-1|\le C\operatorname{min}(1,s_i|z|+T^2)$.
Hence $\|H_{i,s}-1\|_3=O(T)$ and
$\|H_{i,s}-1\|_5=O(T^{3/5})$ by interpolation with $L^\infty$.
Since $g-1=(H_{i,s}-1)e^{w_i}+e^{w_i}-1$,
\[
 \|g-1-w_i\|_2\le C(T+d^2),\qquad \|g-1\|_4\le C(T^{3/5}+d).
\]
From $P1=1$, $\int w_i\,d\mu=0$ and
$\|(g-1)P(g-1)\|_2\le\|g-1\|_4^2$ we obtain
\begin{equation}\label{eq:actual-marginal-linearization}
 p_i^*=1+O(T+d^2),\qquad
 \frac{gPg}{p_i^*}=1+(I+P)w_i+O_{L^2}(T+d^2).
\end{equation}

For the cross terms take $v=1,Z_{j,0},V_j$ or
$\omega/\|\omega\|_P$ if $\omega\ne0$.
For each fixed $1<p<\infty$,
\[
 \|v\|_{L^p(d\xi)}+\max_i\|\widehat v_i\|_{L^p(d\mu)}\le C_p .
\]
For $V_j$ use $\|V_j\|_P^2=(\Gamma^{-1})_{jj}$ and the pullback
estimate above. For the last test use the vanishing full averages
and conformal invariance. The change of variables on cap $i$ gives
\[
 \begin{aligned}
 \|f_i v\|_1
 &=|\mathbb S^4|e^{-\beta_\alpha}a_i s_i^{\alpha/2}
       \int g_i^{\rm sol}|\widehat v_i|
       \left(\frac{1+|z|^2}{1+s_i^2|z|^2}\right)^{\alpha/2}d\mu\\
 &\le C a_i s_i^{\alpha/2}.
 \end{aligned}
\]
Indeed $(1+|z|^2)^{\alpha/2}\in L^q(d\mu)$ for $1<q<4/\alpha$.
The other two factors are bounded in $L^{2q/(q-1)}(d\mu)$.
The exterior estimate $\|f_0 v\|_p\le C_p$ follows from Adams'
inequality. In particular $\|\mathcal R_\alpha(f_0 v)\|_\infty\le C$.

Put $|\boldsymbol a|^2=\sum_i a_i^2$. Positivity in \eqref{eq:actual-masses}
and a core of scale $T$ give
\[
 B\ge c |\boldsymbol a|^2,\qquad |\boldsymbol a|\ge c T^{-b}e^{-C\varepsilon_*\sqrt \ell}.
\]
Separation of the caps and the exterior estimate give
\[
 \begin{aligned}
 B^{-1}\sum_{i\ne j,\ i,j\ge1}|\mathcal B_\alpha(f_iv,f_j)|
 &\le C |\boldsymbol a|^{-2}\sum_{i\ne j}a_i a_j(s_i s_j)^{\alpha/2}
 \le C T^\alpha,\\
 B^{-1}\bigl(|\mathcal B_\alpha(f_0v,f)|
               +|\mathcal B_\alpha(fv,f_0)|\bigr)
 &\le C(T^{\alpha/2}/|\boldsymbol a|+|\boldsymbol a|^{-2}).
 \end{aligned}
\]
Since $b+\alpha/2=4$ and $\sqrt \ell=o(\ell)$, the second line is
$O(T^{4-\eta})$ for every fixed $0<\eta<1$.
Dividing by $B$ before introducing $\rho$ gives
\[
 \frac{\mathcal B_\alpha(fv,f)}B
 =\sum_i\pi_i\int\widehat v_i
 \frac{g_i^{\rm sol}P g_i^{\rm sol}}{p_i^*}\,d\mu+O(T^\alpha).
\]
Taking $v=1$ gives $0\le1-\sum_i\pi_i\le CT^\alpha$.

\emph{Three tests.}
For every mean-zero test above, the equation gives
\[
 M\sum_i\langle v\rangle_i+(\psi,v)_P
 =\rho\,\frac{\mathcal B_\alpha(fv,f)}{B}.
\]
First take $v=Z_{j,0}$. By \eqref{eq:tangent-harmonics} and
\eqref{eq:mean-derivatives},
\[
 Z_{j,0}\circ T_j^{-1}=-b(1+\eta_5)+O(s_j^2),\qquad
 \sup_{\operatorname{supp}\chi_i}|Z_{j,0}|\le Cs_j^2\quad(i\ne j).
\]
Off the $i$th cap the mode is bounded and the $\sigma_i$ mass is
$O(s_i^4)$. Moreover $(\psi,Z_{j,0})_P=0$ and
$(I+P)w_j\perp 1,\eta_5$. By \eqref{eq:actual-marginal-linearization},
\[
 -bM+O(T^2)=\rho[-b\pi_j+O(T^\beta+d^2)] .
\]
Summing gives $-bmM+O(T^2)=\rho[-b+O(T^\beta+d^2)]$.
Choose $\varepsilon_*$ and then $T$ small so that the bracket is
at most $-b/2$. This bounds $\rho$ before any estimate of the scale
ratios. Substitution in the individual equations gives, for
$m_i=\rho\pi_i$,
\[
 |\rho-mM|+\max_i|m_i-M|\le C(T^\beta+d^2).
\]
Next take $v=V_j$. The marginal in
\eqref{eq:actual-marginal-linearization} has integral one. Pair
its mean-zero part with $V_j\circ T_i^{-1}-\delta_{ij}$ to get
\[
 \left|\int (V_j\circ T_i^{-1}-\delta_{ij})
 \left(\frac{g_i^{\rm sol}P g_i^{\rm sol}}{p_i^*}-1\right)d\mu\right|
 \le \frac{C}{\ell}(d+T+d^2).
\]
Since $\sum_i\langle V_j\rangle_i=1$ we get
\[
 M+e_j=m_j+O(T^\beta+d/\ell+d^2),\qquad
 |e|\le C(T^\beta+d/\ell+d^2).
\]
Finally take $v=\omega$ by homogeneity. Replacing $w_i$ by $v_i$
in the linear term costs $C|e|\|\omega\|_P$. Hence
\[
 \|\omega\|_P^2=\sum_i m_i\int v_i(I+P)v_i\,d\mu
   +O\big((T^\beta+d^2+|e|)\|\omega\|_P\big).
\]
By \eqref{eq:pullback-gap}, which requires only separation and
$T\to0$, the sum is at most
$(1/5+o(1)+C(T^\beta+d^2))\|\omega\|_P^2$.
For small $\varepsilon_*$ and $T$, absorb this term and divide
by $\|\omega\|_P$ if nonzero. In either case
\[
 \|\omega\|_P\le C(T^\beta+d^2+|e|),\qquad
 d\le C(T^\beta+d^2+d/\ell).
\]
Since $d\le C\varepsilon_*$ and $\ell\to\infty$, another absorption
gives $d+|\rho-mM|\le C_\beta T^\beta$.

\emph{Comparison of the scales.}
Equations \eqref{eq:actual-masses} and
\eqref{eq:actual-marginal-linearization} now give
\[
 \frac{a_i^2}{a_j^2}=\frac{m_i p_j^*}{m_j p_i^*}=1+O(T^\beta),\qquad
 b(\ell_i-\ell_j)=\log(A_j/A_i)+n_j-n_i+O(T^\beta).
\]
From $n=\Gamma e$ we obtain $|n_i|\le C(1+\ell_i)T^\beta$,
even if $\ell_i/\ell$ is large. Take $\ell_j=\ell$ and use
$|\log A_i|\le C$ to deduce
\[
 (b-CT^\beta)(\ell_i-\ell)\le C+2C\ell T^\beta .
\]
Thus $\ell_i-\ell=O(1)$, $s_i\asymp T$ and $t\asymp T$.
Now $\|\psi\|_P\le C\sqrt \ell\,T^\beta$ by the energy identity above.
Moreover $c_i-n_i=O(s_i^4\|\psi\|_P)$ and
\[
 \log(a_i/a_j)=\tau_i+n_i-\tau_j-n_j .
\]
Since $\sum_i\tau_i=0$ and $\log(a_i/a_j)=O(T^\beta)$, we have
$|\boldsymbol\tau|+|\boldsymbol c|\le C\ell T^\beta$.
Now $\gamma\asymp1/\ell$ gives \eqref{eq:entry-estimate}.
\end{proof}

\begin{proof}[Proof of Theorem~\ref{thm:converse-classification}]
By Lemma~\ref{lem:fixed-neighborhood-bootstrap},
$s_{i,n}\asymp t_n$. The bound
$|\log(s_{i,n}/s_{i,n}^0)|\le C\varepsilon_*$ in
\eqref{eq:modulation-uniform-inverse} gives $s_{i,n}^0\asymp t_n$.
Write $\psi=V_t(\boldsymbol c)+\omega$ using
the cutoff averages of Appendix~\ref{app:b-spectrum}.
By \eqref{eq:entry-estimate} and \eqref{eq:appendix-decomposition-norm},
for $a=|\delta|+t^\alpha$ we have
\[
 |\boldsymbol\tau|/\gamma+a/\gamma^2
 \le Ct^\beta/\gamma^2=o(1),\qquad
 |\boldsymbol c|+\|\omega\|_P=o(1).
\]
Thus \eqref{eq:full-range} and \eqref{eq:correction-range} hold
with $d_1$ from Lemma~\ref{lem:fixed-neighborhood-bootstrap} in place of $d_0$.
The shifted coordinates
$(\boldsymbol c^{\rm rel}+\boldsymbol\tau,\overline c,\omega)$
lie in \eqref{eq:split-normal-ball}. As $\psi$ solves the projected
equation, uniqueness in Lemma~\ref{lem:preliminary-correction}
identifies it with the correction of Proposition~\ref{prop:correction}.
By Lemma~\ref{lem:critical-equivalence}, $D\widetilde{\mathcal J}_\rho=0$.
Proposition~\ref{prop:solve-relative-scales} fixes $\boldsymbol\tau$
uniquely and gives $|\boldsymbol\tau|\le Ca/\gamma$.
The scale equation in \eqref{eq:scale-center-together} becomes
\begin{equation}\label{eq:fixed-neighborhood-scale-balance}
 b_\alpha\delta
 =\begin{cases}
 \frac{\rho\alpha}{2}\mathcal C_{\alpha,m}(\boldsymbol\xi)t^\alpha,
     &0<\alpha<2,\\
 \widehat\Theta_m(\boldsymbol\xi)t^2,&\alpha=2
 \end{cases}
 \quad{}+o(t^\alpha)+O(a^2/\gamma).
\end{equation}
Here $a^2/\gamma=o(|\delta|+t^\alpha)$ by \eqref{eq:entry-estimate}.
Absorbing the $o(|\delta|)$ part gives $|\delta|\le Ct^\alpha$.
The center equation then yields
\[
 M_\alpha|\nabla\mathcal F_m|\le C(a+a^2/\gamma)\le Ct^\alpha .
\]
Compactness gives \eqref{eq:converse-center-relative}. Now
\eqref{eq:psi-refined-estimate} and the trace bound
$|\boldsymbol c|\le C\gamma^{-1/2}\|\psi\|_P$
prove \eqref{eq:converse-improved-regime}.

If the modulated centers converge, divide
\eqref{eq:fixed-neighborhood-scale-balance} by $t^\alpha$.
The remaining error is $o(1)$ since $a^2/(\gamma t^\alpha)=o(1)$.
For $\alpha<2$, $\mathcal C_{\alpha,m}>0$ gives
\eqref{eq:converse-subendpoint-law} and the sign of $\delta$.
At the endpoint $\widehat\Theta_m=\Theta_m$ on the critical set.
This proves \eqref{eq:converse-endpoint-law} when the coefficient is
nonzero and $\delta=o(t^2)$ when it vanishes.

If $D^2\mathcal F_m(\boldsymbol\xi_*)$ is invertible and the scale
coefficient is nonzero, the scale law gives
$t_n^\alpha/|\delta_n|\to q_*(\boldsymbol\xi_*)$.
By \eqref{eq:limiting-product-field} the given and constructed zeros
lie in the same injectivity ball for all large $n$. Uniqueness of
the relative scales and normal correction gives equality up to
permutation.

Suppose instead that $\operatorname{dist}(\boldsymbol\xi_n,\mathcal N)\to0$
for a Morse--Bott manifold as in Theorem~\ref{thm:morse-bott}.
In \eqref{eq:morse-bott-tubular-coordinate} write
$\boldsymbol\xi_n=\exp_{y_n}^{\perp}z_n$ and set
$\mathcal A_0=\mathcal A_{mM}|_{\mathcal N}$. Compactness, $z_n\to0$ and
\eqref{eq:fixed-neighborhood-scale-balance} give
\[
 b\delta_n/t_n^\alpha=\alpha\mathcal A_0(y_n)+o(1).
\]
Since $\operatorname*{inf}_{\mathcal N}|\mathcal A_0|>0$, $\delta_n$ is on the
admissible side and $q_0<t_n^\alpha/|\delta_n|<q_1$ for large $n$,
with $q_0,q_1$ chosen in the proof of Theorem~\ref{thm:morse-bott}.
By uniqueness in \eqref{eq:morse-bott-normal-solution} and in
the scale equation, $z_n=z(t_n,\delta_n,y_n)$ and
$t_n^\alpha=|\delta_n|q_{\delta_n}(y_n)$. Hence
$\phi_n=\Phi_{\delta_n}(y_n)$ on the stationary graph in
\eqref{eq:MB-global-stationary-energy}, with
\[
 0=-\delta_n^{-1}\nabla_{\mathcal N}H_{\delta_n}(y_n),\qquad
 -\delta_n^{-1}\nabla_{\mathcal N}H_{\delta_n}
   \longrightarrow\nabla_{\mathcal N}\mathcal P_{\alpha,m}
   \quad\text{in }C^1(\mathcal N).
\]
Every limit point of $y_n$ is therefore critical. If $y_n$ converges
to a nondegenerate critical point, local injectivity of the divided
gradient in the proof of Theorem~\ref{thm:morse-bott} gives the
same branch up to permutation for large $n$.
\end{proof}

\emph{Uniformity in the coefficient.}
For fixed $\alpha$ take $K$ in a compact family of positive $C^8$
functions if $\alpha=2$, or of positive $C^6$ functions if $\alpha<2$.
The radius $\varepsilon_*$, the bounds in
\eqref{eq:converse-improved-regime}, the gradient estimate in
\eqref{eq:converse-center-relative} and the $C^2$ errors in
\eqref{eq:reduced-after-tau}--\eqref{eq:endpoint-reduced-after-tau}
are uniform on this family. For $K_n\to K_*$ every limiting
configuration is critical for the potential of $K_*$.
Indeed, compactness gives a common Taylor modulus and a positive
lower bound for $K$. On separated sets $A_i,\lambda_i$ and their
reciprocals are uniformly bounded. The normalized denominators stay
away from zero. The Gram estimates in Lemma~\ref{lem:modulation},
\eqref{eq:pullback-gap} and \eqref{eq:individual-capacities} depend
only on the bubbles. Hence the three tests, the transported inverse
and the radii in Propositions~\ref{prop:correction}
and~\ref{prop:solve-relative-scales} are uniform.

\begin{corollary}\label{cor:nondegenerate-parameter-expansion}
Let $\boldsymbol\xi_*$ be a nondegenerate critical configuration in
Theorem~\ref{thm:existence} or Theorem~\ref{thm:endpoint-existence}.
Near $\boldsymbol\xi_*$ extend the secondary potential by
\[
 \mathcal P_{\alpha,m}=\frac1m\mathcal G_m+
 \begin{cases}
 (b_\alpha/\alpha)\log\mathcal C_{\alpha,m},&0<\alpha<2,\\
 (b_2/2)\log|\widehat\Theta_m|,&\alpha=2 .
 \end{cases}
\]
The parameters are locally unique on the admissible side. For the product
round metric,
\begin{equation}\label{eq:first-center-displacement}
 \exp_{\boldsymbol\xi_*}^{-1}\boldsymbol\xi_\rho
 =-\frac{\delta}{M_\alpha}\,[D^2\mathcal F_m(\boldsymbol\xi_*)]^{-1}
          \nabla\mathcal P_{\alpha,m}(\boldsymbol\xi_*)+o(|\delta|).
\end{equation}
At the endpoint the same coefficient is obtained by replacing
$\widehat\Theta_m$ in $\mathcal P_{\alpha,m}$ by the explicit function $T_m$ of
Remark~\ref{rem:endpoint-intrinsic}.
\end{corollary}

\begin{proof}
Local uniqueness in the parameter chart follows from
\eqref{eq:limiting-product-field}.
Put $v=\exp_{\boldsymbol\xi_*}^{-1}\boldsymbol\xi_\rho$.
The common-scale equations give
\[
 \frac{\rho t^\alpha}{2}
  =\frac{b_\alpha\delta}{\alpha\mathcal C_{\alpha,m}(\boldsymbol\xi_*)}
     +o(\delta)\quad(\alpha<2),\qquad
 \frac{t^2}{2}=\frac{b_2\delta}{2\Theta_m(\boldsymbol\xi_*)}
     +o(|\delta|)\quad(\alpha=2).
\]
In \eqref{eq:scale-center-together}, $a^2/\gamma=o(|\delta|)$.
The center equation in normal coordinates becomes
\[
 M_\alpha\bigl(D^2\mathcal F_m(\boldsymbol\xi_*)v+O(|v|^2)\bigr)
 =-\delta\nabla\mathcal P_{\alpha,m}(\boldsymbol\xi_*)+o(|\delta|).
\]
Since $v\to0$ and the Hessian is invertible, $|v|=O(|\delta|)$.
Substitution yields \eqref{eq:first-center-displacement}. By
Remark~\ref{rem:endpoint-intrinsic}, $\nabla\widehat\Theta_m=\nabla T_m$
at $\boldsymbol\xi_*$.
\end{proof}

\subsection{Local uniqueness and nondegeneracy}

\begin{proof}[Proof of \eqref{eq:scaled-modulation-neighborhood}]
Consider any branch in Theorem~\ref{thm:existence},
\ref{thm:endpoint-existence} or \ref{thm:morse-bott} under its
nondegeneracy hypotheses. Choose $d_0$ below the limiting separation
and take $\varepsilon=\varepsilon_*/2$ in
Theorem~\ref{thm:converse-classification}. If uniqueness fails,
there are $\delta_n\to0$ on the admissible side and distinct
solutions $\phi_n$ at the branch masses with
$\|\phi_n-\phi_{\rho_n}\|_{H^2}<\varepsilon$.
The branch correction tends to zero. Thus $\phi_n$ lies within
$\varepsilon_*$ of the same bubble sum. By
\eqref{eq:modulation-uniform-inverse} its modulated centers move
by $O(s_{i,n}^0)$ and have the same limits as the branch centers.
The last assertions of Theorem~\ref{thm:converse-classification}
give $\phi_n=\phi_{\rho_n}$ for large $n$, a contradiction.
\end{proof}

\begin{corollary}\label{cor:fixed-tube-count}
Assume the hypotheses of Theorem~\ref{thm:MB-topological-multiplicity}.
Let $U\Subset\mathcal C_m$ be a permutation-invariant neighborhood of
$\mathfrak S_m\mathcal N$ with
$\overline U\cap\operatorname{Crit}\mathcal F_m=\mathfrak S_m\mathcal N$.
There are $\varepsilon,s_0,\delta_0>0$ with the following property.
For $|\delta|<\delta_0$ consider the solutions of
\eqref{eq:intro-normalized} at $\rho=mM_\alpha+\delta$ satisfying
\[
 \left\|\phi-\sum_i p_{s_i^0,\xi_i^0}\right\|_{H^2}\le\varepsilon
 \quad\text{for some }\boldsymbol\xi^0\in U,\quad 0<s_i^0<s_0 .
\]
There are none at $\delta=0$ or on the inadmissible side.
On the admissible side the map $[y]\mapsto\Phi_\delta(y)$ is a
bijection from the critical points of the descended $H_\delta$ on
$\mathcal N/\mathfrak G$ onto these solutions.
If the descended $\mathcal P_{\alpha,m}$ is Morse, their number
is exactly its number of critical points.
\end{corollary}

\begin{proof}
Such neighborhoods exist by the Morse--Bott condition and compactness.
Choose $d_0$ below the minimum separation on $\overline U$ and
$\varepsilon=\varepsilon_*/2$ in Theorem~\ref{thm:converse-classification}.
Suppose that no choice of $s_0,\delta_0$ excludes solutions outside
the stated graph. Then there are such solutions with
$\max_i s_{i,n}^0\to0$ and $\delta_n\to0$.
By \eqref{eq:modulation-uniform-inverse}, a subsequence of the
modulated centers converges to a point of $\overline U$.
By \eqref{eq:converse-center-relative}, this point belongs to
$\mathcal N$ after a permutation. The preceding classification gives
the admissible sign and places the solutions on the stationary graph
for large $n$, a contradiction. Conversely, the scales and corrections
tend to zero uniformly on the graph, and the centers approach
$\mathcal N$. Fix $s_0$ and decrease $\delta_0$ to obtain the reverse
inclusion. Injectivity and the Morse count follow from the proof of
Theorem~\ref{thm:MB-topological-multiplicity}.
\end{proof}

\emph{Local Leray--Schauder degree.}
Suppose the descended potential in Corollary~\ref{cor:fixed-tube-count}
is Morse. Fix a small admissible $\delta$ and put $\rho=mM_\alpha+\delta$.
The solutions $\phi\in\mathcal Z_\delta$ are isolated by
\eqref{eq:scaled-modulation-neighborhood}. Choose open balls
$B_\phi\subset\mathcal H$ about them with pairwise disjoint closures,
each containing only its central solution. Set
\[
 \Omega_\delta=\bigcup_{\phi\in\mathcal Z_\delta} B_\phi,\qquad
 T_\rho v=P_4^{-1}\left(\frac{d\nu_{\rho,K,v}}{d\xi}
                          -\frac{\rho}{|\mathbb S^4|}\right),
\]
with the mean-zero inverse. For $v\in\mathcal H$ and $f=Ke^v$,
Jensen's inequality gives
$\mathcal B_\alpha(f,f)\ge 2^{-\alpha}(|\mathbb S^4|\operatorname{min} K)^2$.
On bounded sets $\|f\|_4+\|\mathcal R_\alpha f\|_\infty\le C$
by Section~\ref{sec:b-prelim}. Thus $T_\rho$ is $C^1$, maps bounded sets
into bounded sets in $H^4$, and is compact on $\mathcal H$.
By \eqref{eq:normalized-Hessian},
\[
 ((I-DT_\rho(\phi))v,w)_P=\mathcal Q_{\rho,K,\phi}(v,w).
\]
At $\phi\in\mathcal Z_\delta$, $DT_\rho(\phi)$ is compact and
self-adjoint in the energy inner product. Nondegeneracy excludes
the eigenvalue one. The eigenvalues above one have total multiplicity
$\operatorname{ind}(\phi)$. Linearization on $B_\phi$ and additivity
therefore give
\[
 \deg_{\mathrm{LS}}(I-T_\rho,\Omega_\delta,0)
 =\sum_{\phi\in\mathcal Z_\delta}(-1)^{\operatorname{ind}(\phi)}
 =(-1)^{\ell_\delta}\chi(\mathcal N/\mathfrak G),
\]
where the last equality follows from \eqref{eq:MB-Betti-Euler-counts}.
This degree counts only the branches associated with
$\mathcal N/\mathfrak G$.

\begin{lemma}\label{lem:exact-Hessian-splitting}
At a reduced critical point set
$\Phi=W+\psi$ and let $\mathcal T_\rho$ be the span of
$Y_a=\partial_{p_a}\Phi$ in the parameters
$p=(\log t,\boldsymbol\tau,\boldsymbol\xi)$ at fixed $\rho$.
Then
\begin{equation}\label{eq:exact-direct-sum}
 \mathcal H=\mathcal K^\perp\oplus\mathcal T_\rho,
\end{equation}
and
\begin{equation}\label{eq:exact-Hessian-orthogonality}
 \mathcal Q_{\rho,K,\Phi}(v,Y)=0,\qquad
 v\in\mathcal K^\perp,\quad Y\in\mathcal T_\rho .
\end{equation}
The matrix of $\mathcal Q_{\rho,K,\Phi}$ on $\mathcal T_\rho$ in
the basis $(Y_a)_a$ is
$D_p^2\widetilde{\mathcal J}_\rho$.
\end{lemma}

\begin{proof}
The directions in Lemma~\ref{lem:critical-equivalence} differ from
the $p$ coordinates by an invertible change of basis. Thus
\eqref{eq:reduced-gradient-matrix} makes
$(\int Y_a\Theta_{i,k}\,d\sigma_i)_{a,(i,k)}$ invertible.
Together with \eqref{eq:normal-space} this gives \eqref{eq:exact-direct-sum}.
At a critical parameter $p_*$ fix $v\in\mathcal K_{p_*}^\perp$.
The projection formula of
Lemma~\ref{lem:preliminary-correction} gives a $C^2$ section
$v(p)=\Pi_p v$ with $v(p_*)=v$. Differentiate
$\mathcal J_{\rho,K}'(\Phi(p))[v(p)]=0$ to get
\[
 \mathcal Q_{\rho,K,\Phi(p)}(Y_a,v(p))
 +\mathcal J_{\rho,K}'(\Phi(p))[\partial_{p_a}v(p)]=0 .
\]
By Lemma~\ref{lem:critical-equivalence},
$\mathcal J_{\rho,K}'(\Phi(p_*))=0$. This proves
\eqref{eq:exact-Hessian-orthogonality}. The same identity removes the
term with $\partial_{p_ap_b}^2\Phi$ in the second derivative of
$\mathcal J_{\rho,K}\circ\Phi$.
\end{proof}

\begin{proposition}\label{prop:normal-index}
Let $t\to0$ with separated centers,
$|\delta|+|\boldsymbol\tau|\le\varepsilon_D\gamma(t)$ as in
Proposition~\ref{prop:appendix-spectral-gluing}, and
$\psi=V_t(\boldsymbol c)+\omega\in\mathcal K^\perp$ with
$c_i(\omega)=0$ and $|\boldsymbol c|+\|\omega\|_{H^2}=o(1)$.
Then the restriction of $\mathcal Q_{\rho,K,W+\psi}$ to
$\mathcal K^\perp$ is nondegenerate of index $m-1$ for small $t$.
This holds uniformly for $K$ in compact positive $C^8$ families
at the endpoint and compact positive $C^6$ families below it.
\end{proposition}

\begin{proof}
Write $\mathcal Q_{t,\psi}=\mathcal Q_{\rho,K,W+\psi}$.
Use the norm of \eqref{eq:normal-split-inverse},
\[
 N_t(v)=|\boldsymbol c^{\rm rel}(v)|
      +\sqrt\gamma\,|\overline c(v)|+\|v^+\|_P,
\]
and its induced bilinear norm $\|\cdot\|_{\rm split}$.
Let $\pi_\psi=\pi_{f_W e^\psi}$ in the notation of
\eqref{eq:pair-covariance}. Put $d_\psi=|\boldsymbol c|+\|\omega\|_P$. We claim that
\begin{equation}\label{eq:appendix-exact-Hessian-perturbation}
 \|\mathcal Q_{t,\psi}-\mathcal Q_t\|_{\rm split}\le C_D d_\psi .
\end{equation}
The density estimate in the proof of
Lemma~\ref{lem:nonlinear-estimate} gives
\[
 \left\|\frac{d\pi_\psi}{d\pi_W}-1\right\|_{L^2(\pi_W)}
 =\left\|\frac{e^{X_\psi}}{\int e^{X_\psi}\,d\pi_W}-1
       \right\|_{L^2(\pi_W)}\le C d_\psi .
\]
In each covariance in \eqref{eq:pair-covariance} replace $X_v$ by
$X_v-2\overline c(v)$ and similarly for $w$.
For $N_t(v),N_t(w)\le1$ both centered tests have bounded
$L^4(\pi_W)$ norms by \eqref{eq:centered-pair-test}, even when
$|\overline c(v)|$ or $|\overline c(w)|$ is of order $\gamma^{-1/2}$.
Cauchy--Schwarz bounds the changes of the mixed moment and both first
moments by $Cd_\psi$.
This proves \eqref{eq:appendix-exact-Hessian-perturbation}
uniformly in $K$. By \eqref{eq:normal-split-inverse} the form at $W$
has a uniformly bounded inverse in the split norm.
Since $d_\psi=o(1)$, the Neumann series gives invertibility along
$(1-s)\mathcal Q_t+s\mathcal Q_{t,\psi}$, $0\le s\le1$.
The index is constant and equals $m-1$ at $s=0$ by
\eqref{eq:appendix-block-elimination}.

For a stationary solution with $|\delta|=O(t^\alpha)$ and
$|\boldsymbol\tau|=O(t^\alpha/\gamma)$, Proposition~\ref{prop:correction}
gives $\|\psi\|_P\le C(t+t^\alpha/\sqrt\gamma)$.
Hence $d_\psi\le C\gamma^{-1/2}\|\psi\|_P=o(1)$ by the trace bound.
\end{proof}

\subsection{The reduced Hessian}

\begin{proposition}\label{prop:reduced-Hessian-blocks}
Along the branches of Theorems~\ref{thm:existence} and
\ref{thm:endpoint-existence}, the reduced Hessian satisfies
\[
 \begin{aligned}
 \widetilde{\mathcal J}_{\boldsymbol\tau\boldsymbol\tau}
    &=\gamma I_{E_m}+o(\gamma),\\
 \widetilde{\mathcal J}_{rr}
    &=-\alpha b_\alpha\delta+o(|\delta|),\\
 \widetilde{\mathcal J}_{\boldsymbol\xi\boldsymbol\xi}
    &=-M_\alpha D^2\mathcal F_m(\boldsymbol\xi_*)+o(1).
 \end{aligned}
\]
Each mixed block is $O(|\delta|)$. After rescaling the relative
variables by $\gamma^{-1/2}$ and the common variable by
$|\delta|^{-1/2}$, the mixed blocks tend to zero.
\end{proposition}

\begin{proof}
Here $t^\alpha\asymp|\delta|$ and $a=O(|\delta|)$.
Lemma~\ref{lem:relative-mixed-estimate} and
\eqref{eq:reduced-error-tau-second} give the relative block and
both mixed relative entries. By \eqref{eq:relative-Schur-size}
substitution of the relative variables changes the remaining blocks
by $O(\delta^2/\gamma)=o(|\delta|)$. With $\mathcal A_\rho$ from
\eqref{eq:endpoint-full-reduced-expansion}, the scale equation is
$\alpha\mathcal A_\rho t^\alpha=b_\alpha\delta+o(|\delta|)$.
Differentiating the energy at fixed mass gives
\[
 \begin{aligned}
 \widehat{\mathcal J}_{rr}
 &=-\alpha^2\mathcal A_\rho t^\alpha+o(|\delta|),\\
 \widehat{\mathcal J}_{r\boldsymbol\xi}
 &=-\alpha t^\alpha D_{\boldsymbol\xi}\mathcal A_\rho+o(|\delta|).
 \end{aligned}
\]
The center block follows from \eqref{eq:reduced-after-tau} and
\eqref{eq:endpoint-reduced-after-tau}. After rescaling, the mixed
blocks for $(\boldsymbol\tau,r)$, $(\boldsymbol\tau,\boldsymbol\xi)$
and $(r,\boldsymbol\xi)$ are bounded by $C\sqrt{|\delta|/\gamma}$,
$C|\delta|/\sqrt\gamma$ and $C\sqrt{|\delta|}$, respectively.
Each bound tends to zero.
\end{proof}

\begin{proof}[Nondegeneracy and indices in Theorems~\ref{thm:existence}
and \ref{thm:endpoint-existence}]
Assume the limiting center Hessian is nonsingular. By
Lemma~\ref{lem:exact-Hessian-splitting} and
Propositions~\ref{prop:normal-index} and \ref{prop:reduced-Hessian-blocks},
the exact Hessian has no kernel. Adding the normal, relative-scale,
common-scale and center indices gives
\[
 (m-1)+0+\mathbf1_{\{\delta>0\}}
       +\operatorname{ind}(-D^2\mathcal F_m(\boldsymbol\xi_*)).
\]
For $\alpha<2$, $\delta>0$. This proves
\eqref{eq:main-index} and \eqref{eq:endpoint-index}.
\end{proof}

\section{Local masses and logarithmic corrections}\label{sec:b-profiles}
\subsection{The core averages}

Assume the hypotheses of Theorem~\ref{thm:converse-classification}.
Write $M=M_\alpha$, $b=b_\alpha$, $\ell=\log(1/t)$, $\gamma=8\pi^2/\ell$
and $p_i=p_{s_i,\xi_i}$. For the self and cross masses in
\eqref{eq:actual-masses} we use
\[
 \begin{gathered}
 f=Ke^{W+\psi},\quad f_i=\chi_i f,\quad f_0=f-\sum_i f_i,\quad
 B=\mathcal B_\alpha(f,f),\quad d\nu=\rho f\mathcal R_\alpha f\,d\xi/B,\\
 m_i=\frac{\rho}{B}\mathcal B_\alpha(f_i,f_i),\quad
 d_{ji}^\rho=\frac{\rho}{B}\mathcal B_\alpha(f_j,f_i)\quad(i\ne j),\\
 n_i=M^{-1}\int\psi\,d\sigma_i,\quad
 w_i=\psi\circ T_i^{-1}-n_i,\quad g_i=H_{i,s}e^{w_i},\quad
 p_i^*=\int g_iPg_i\,d\mu .
 \end{gathered}
\]
By \eqref{eq:converse-improved-regime} and
\eqref{eq:localized-pullback-bound}, $n_i=O(t^\alpha/\gamma)=o(1)$
and $s_i\asymp t$. The estimates in
Lemma~\ref{lem:fixed-neighborhood-bootstrap} give
\[
 B\asymp t^{-2b},\qquad \|f_i\|_1\le Ct^{\alpha-4},\qquad
 \|f_0\|_p\le C_p\quad(1\le p<\infty).
\]
Separation gives $d_{ji}^\rho=O(t^\alpha)$.
Since $\|\mathcal R_\alpha f_0\|_\infty\le C$ and
$\|f\|_1/B=O(t^4)$, all terms involving $f_0$ contribute $O(t^4)$
to the mass, also against bounded tests. Outside the inner caps
split the potential at half the cap radius. H\"older's inequality
bounds the near part by $C$ and the far part is at most $C\|f\|_1$.
Thus $d\nu/d\xi=O_{L^p}(t^4)$ there for every finite $p\ge1$. In particular,
\begin{equation}\label{eq:local-source-sum}
 \mathfrak d_j=m_j-M+\sum_{i\ne j}d_{ji}^\rho+O(t^4),
 \qquad \sum_j\mathfrak d_j=\delta+O(t^4).
\end{equation}
For any two fixed radii in $(0,d_0/8)$ the intervening annulus
stays away from every center. The two values of $\mathfrak d_j$
therefore differ by $O(t^4)$.

\begin{lemma}\label{lem:sharp-oscillation}
For every $1<p<\infty$,
\[
 \|w_i\|_{L^p(d\mu)}\le C_pt^\alpha,\qquad
 \|g_i-1\|_{3/2}+\|g_iPg_i/p_i^*-1\|_{3/2}
 +|p_i^*-1|+|m_i-M|\le Ct^\alpha .
\]
Moreover, \eqref{eq:trace-mass} and \eqref{eq:defect-profile} hold.
\end{lemma}

\begin{proof}
By Proposition~\ref{prop:correction} and
\eqref{eq:converse-improved-regime}--\eqref{eq:converse-center-relative},
\begin{equation}\label{eq:small-positive-component}
 \begin{aligned}
 \psi&=V_t(\boldsymbol c)+\omega^+,\quad
 \boldsymbol c=-\boldsymbol\tau+\boldsymbol q+c_*\mathbf1,\quad
 \omega^+=U+\mathcal T_p\omega,\\
 |\boldsymbol q|+\|\omega^+\|_P&\le C(t^\alpha+\gamma|\boldsymbol\tau|
                    +t|\nabla\mathcal F_m|)\le Ct^\alpha .
 \end{aligned}
\end{equation}
The cutoff averages of $\omega^+$ vanish. For
$e_{ij}=\eta_{j,t}\circ T_i^{-1}-\delta_{ij}$,
\eqref{eq:odd-lift-rates} and the uniform bound on the lifts give
\[
 \|e_{ij}\|_p\le C_p(\gamma+t^{4/p})\le C_p'\gamma,\qquad
 \left|\int e_{ij}\,d\mu\right|\le Ct^4 .
\]
For the second bound use $c_i(\eta_{j,t})=\delta_{ij}$ and the
$O(t^4)$ tail of $\sigma_i$.
By conformal invariance, Poincar\'e's inequality and Sobolev embedding,
\[
 \|w_i\|_p\le C_p(\gamma|\boldsymbol c|+\|\omega^+\|_P)
 \le C_p t^\alpha .
\]
Also $\|w_i\|_{H^2}\le C\|\psi\|_P=o(1)$. Thus
$\|e^{w_i}-1\|_p\le C_p t^\alpha$ by Adams' inequality.
The pointwise expansion in \eqref{eq:raw-multiplier} gives
\[
 \|H_{i,s}-1\|_{3/2}\le C(t|\nabla\mathcal F_m|+t^2),\qquad
 \|H_{i,s}-1\|_3\le Ct .
\]
Since $P1=1$ and $P$ is contractive,
\[
 \|g_iPg_i-1\|_{3/2}
 \le 2\|g_i-1\|_{3/2}+\|g_i-1\|_3^2
 \le C\big(t^\alpha+(t+t^\alpha)^2\big)\le Ct^\alpha .
\]
Integration gives the estimate for $p_i^*$.

Write $\langle v\rangle_i=M^{-1}\int v\,d\sigma_i$.
Testing the equation with $Z=Z_{j,0}$ and using $(\psi,Z)_P=0$ gives
\begin{equation}\label{eq:single-dilation-test}
 M\sum_i\langle Z\rangle_i=\int Z\,d\nu .
\end{equation}
Here $\|Z\|_\infty\le C$, $\langle Z\rangle_j=-b+O(t^2)$ and
$Z=O(t^2)$ on the other caps. By \eqref{eq:actual-masses} the
right side is $m_j\langle Z\rangle_j+O(t^\alpha)$. Thus
$m_j-M=O(t^\alpha)$ and \eqref{eq:local-source-sum} gives
$\mathfrak d_j=O(t^\alpha)$.

Next test with $\eta_{j,t}$. On the $i$th self pair,
\[
 \left|\int e_{ij}\frac{g_iPg_i}{p_i^*}\,d\mu\right|
 \le Ct^4+\|e_{ij}\|_3\|g_iPg_i/p_i^*-1\|_{3/2}
 \le C\gamma t^\alpha .
\]
On a cross pair, replacing $\eta_{j,t}$ on cap $i$ by $\delta_{ij}$
costs $O(\gamma t^\alpha)$. Indeed, in the formula for $\|f_i v\|_1$
in Lemma~\ref{lem:fixed-neighborhood-bootstrap} use
\[
 \int(1+|z|^2)^{\alpha/2}|g_i e_{ij}|\,d\mu
 \le\|(1+|z|^2)^{\alpha/2}\|_{3/2}\|g_i\|_6\|e_{ij}\|_6
 \le C\gamma .
\]
Using \eqref{eq:local-source-sum} in the equation gives
\[
 M+O(t^4)+(C(t)^{-1}\boldsymbol c)_j
 =\int\eta_{j,t}\,d\nu=M+\mathfrak d_j+O(\gamma t^\alpha).
\]
Since $C(t)^{-1}=\gamma I+O(\gamma^2)$ and
$\gamma|\boldsymbol c|\le Ct^\alpha$, we obtain
$\gamma c_j=\mathfrak d_j+O(\gamma t^\alpha)$.
Subtract the mean over $j$ and use
$c_j-\overline c=-\tau_j+O(t^\alpha)$ from
\eqref{eq:small-positive-component} to get \eqref{eq:trace-mass}.
Orthogonality gives
\[
 \|\psi\|_P^2=\boldsymbol c^TC(t)^{-1}\boldsymbol c+\|\omega^+\|_P^2
 =\gamma^{-1}\sum_j\mathfrak d_j^2+O(t^{2\alpha}),\qquad
 \|\psi-\gamma^{-1}V_t(\mathfrak d)\|_P\le Ct^\alpha .
\]
The representation in Proposition~\ref{prop:appendix-spectral-gluing} gives
$\|g_{j,t}-p_j/M\|_P\le C$ and $\|g_{j,t}\|_P\le C/\sqrt\gamma$. Hence
\[
 \|\gamma^{-1}\eta_{j,t}-p_j/M\|_P
 \le C+C\gamma\sum_i\|g_{i,t}\|_P\le C .
\]
Since $\mathfrak d_j=O(t^\alpha)$, this proves \eqref{eq:defect-profile}.
\end{proof}

\subsection{The dilation test at one center}

Put $X_j(v)=R_{\xi_j}S(v)$ and define, near $v=0$,
\[
 A_j^0(v)=\frac{K(X_j(v))}{A_j}
      \exp\left(M\sum_{i\ne j}G_P(X_j(v),\xi_i)\right).
\]
Its spherical average in $\mathbb R^4$ has the expansion
\begin{equation}\label{eq:radial-background}
 \frac1{|\mathbb S^3|}\int_{\mathbb S^3} A_j^0(r\theta)\,d\theta
 =1+a_{2j}r^2+a_{4j}r^4+O(r^5),\quad
 2a_{2j}=\Delta_j\mathcal F_m+|\nabla_j\mathcal F_m|^2 .
\end{equation}
Here $\nabla_j,\Delta_j$ act on $\xi_j$. The Euclidean radial average
gives $8a_{2j}=\Delta_v A_j^0(0)$. At zero the metric is four times
the Euclidean metric and its first derivatives vanish.
Set
\[
 D_{ij}(s)=\kappa_\alpha I_\alpha^2
 \frac{(s_i s_j)^{\alpha/2}}{|\xi_i-\xi_j|^\alpha}
 =t^\alpha D_{ij}\exp\left(-\frac{\alpha}{2b}(\tau_i+\tau_j)\right).
\]

\begin{lemma}\label{lem:individual-precise}
For $0<\alpha<2$,
\begin{equation}\label{eq:local-subcritical}
 b\mathfrak d_j=\frac\alpha2\sum_{i\ne j}D_{ij}(s)
          +2M s_j^2\Delta_j\mathcal F_m+O(t^{2\alpha}).
\end{equation}
For $\alpha=2$,
\begin{align}
 3\mathfrak d_j
 &=\sum_{i\ne j}D_{ij}(s)+2M s_j^2\Delta_j\mathcal F_m
       +48M a_{4j}s_j^4\ell\notag\\
 &\quad+4\ell\sum_{i\ne j}D_{ij}(s)
       (3a_{2j}s_j^2+a_{2i}s_i^2)+O(t^4).
 \label{eq:local-endpoint}
\end{align}
The coefficients are evaluated at the modulated centers.
\end{lemma}

\begin{proof}
Take $Z=Z_{j,0}$ and set
\[
 z_j^0=\langle Z\rangle_j=-b+O(t^2),\qquad
 Y(z)=(Z-z_j^0)(X_j(s_jz))=b\frac{|z|^2-1}{1+|z|^2}.
\]
For $i\ne j$, $Z=O(t^2)$ on cap $i$ and the $\sigma_i$-mass
of its complement is $O(t^4)$. Lemma~\ref{lem:sharp-oscillation}
gives the self contribution $M\langle Z\rangle_i+O(t^{2+\alpha}+t^4)$.
Cross terms tested on cap $i$ are $O(t^{2+\alpha})$.
Subtract these self contributions in \eqref{eq:single-dilation-test}.
On cap $j$ the constant part contributes
$z_j^0\mathfrak d_j=-b\mathfrak d_j+O(t^{2+\alpha})$ after cancellation
of $Mz_j^0$, by \eqref{eq:local-source-sum}. Thus
\begin{equation}\label{eq:split-Y-test}
 b\mathfrak d_j
 =\frac{m_j}{p_j^*}\int Yg_jPg_j\,d\mu
 +\frac{\rho}{B}\sum_{i\ne j}\mathcal B_\alpha(f_j(Z-z_j^0),f_i)
 +O(t^{2\alpha}) .
\end{equation}

\emph{Self interaction.}
Put $H=H_{j,s}$, $w=w_j$, $g=g_j$.
By \eqref{eq:tangent-harmonics} and \eqref{eq:normal-space},
$\int Y\,d\mu=\int Yw\,d\mu=0$. Since $PY=(\mu_1/\mu_0)Y$,
\[
 \int YgPg\,d\mu=(1+\mu_1/\mu_0)\int Y(H-1)\,d\mu+O(t^{2\alpha}).
\]
Indeed $\|g-H-w\|_1\le C(\|w\|_4^2+\|H-1\|_{3/2}\|w\|_3)
\le Ct^{2\alpha}$. HLS bounds the quadratic pairing by
$C\|g-1\|_{8/(8-\alpha)}^2\le Ct^{2\alpha}$.
The $L^2$ bound would introduce a logarithm at $\alpha=2$.

On a fixed inner cap, $H(S(z))=A_j^0(s_jz)+E_j(s_jz)$ with
$\|E_j\|_{C^2}\le Ct^2$ by \eqref{eq:raw-multiplier} and
\eqref{eq:Green-limit-second-order}. The constant part of $E_j$
pairs to zero on the full sphere. Its linear part is odd and the
quadratic error integrates to $O(t^4)$. The omitted tail costs $O(t^4)$.
For fixed small $r_1>0$, direct integration with
$d\mu=6\pi^{-2}(1+|z|^2)^{-4}dz$ gives
\[
 \int Y |z|^2\,d\mu=b,\qquad
 \int_{|z|<r_1/s_j}Y |z|^4\,d\mu=12b\ell+O(1),\qquad
 s_j^5\int_{|z|<r_1/s_j}|z|^5d\mu=O(t^4).
\]
The tail of the second moment is $O(t^2)$. Hence
\[
 \int Y(H-1)\,d\mu=b a_{2j}s_j^2+12b a_{4j}s_j^4\ell+O(t^4).
\]
Use $1+\mu_1/\mu_0=4/b$, $m_j/p_j^*=M+O(t^\alpha)$,
and $|\nabla\mathcal F_m|\le Ct^\alpha$. This gives both self terms
in \eqref{eq:local-endpoint}. If $\alpha<2$, $t^4\ell=O(t^{2\alpha})$.

\emph{Cross interaction.}
Let $d\zeta_\alpha(z)=16 I_\alpha^{-1}(1+|z|^2)^{-b}\,dz$ and put
\[
 K_{ji}(v,u)=
 \frac{|\xi_j-\xi_i|^\alpha}
 {(1+|v|^2)^{\alpha/2}(1+|u|^2)^{\alpha/2}
   |X_j(v)-X_i(u)|^\alpha}.
\]
On the two caps this function is smooth and $K_{ji}(0,0)=1$.
The change of variables in \eqref{eq:actual-masses} and
$B_\alpha^0=M/\kappa_\alpha$ give the exact identity
\[
 \begin{aligned}
 &\frac\rho B\mathcal B_\alpha(f_j(Z-z_j^0),f_i)
 =D_{ij}(s)\frac{\sqrt{m_i m_j}}{M\sqrt{p_i^*p_j^*}}\\
 &\qquad{}\times\iint Y(z)K_{ji}(s_jz,s_iw)\,
 g_j(S(z))g_i(S(w))\,d\zeta_\alpha(z)d\zeta_\alpha(w).
 \end{aligned}
\]
The factor multiplying $D_{ij}(s)$ before the integral is
$1+O(t^\alpha)$. Restrict to $|s_jz|,|s_iw|<r_1$ and replace
$g_j,g_i$ there by $A_j^0(s_jz),A_i^0(s_iw)$. The error in the
integral is $O(t^\alpha)$ since $H_{i,s}$ is bounded, $d\zeta_\alpha/d\mu=(|\mathbb S^4|/I_\alpha)(1+|z|^2)^{\alpha/2}\in L^{3/2}(d\mu)$,
$\|e^{w_i}-1\|_3=O(t^\alpha)$ and $\zeta_\alpha(\{|z|\ge r_1/s_i\})=O(t^{4-\alpha})$.
Moreover,
\[
 \int Y\,d\zeta_\alpha
 =b\left(1-2\frac{b-2}b\right)=\alpha/2 .
\]
For $\alpha<2$ the second moment of $\zeta_\alpha$ is finite.
The linear terms integrate to zero and the Taylor remainder is
$O(t^2)$. This proves \eqref{eq:local-subcritical}.

Let $\alpha=2$. In either variable with the other set to zero,
$K_{ji}$ is harmonic near zero. For instance, if
$X_j(v_0)=\xi_i$, then $K_{ji}(v,0)=|v_0|^2/|v-v_0|^2$.
For antipodal centers this factor is one.
Since $\nabla A_j^0(0)=O(t^2)$, the radial quadratic coefficient
of $K_{ji}(v,0)A_j^0(v)$ is $a_{2j}+O(t^2)$.
The same calculation applies to the other variable.
Mixed quadratic terms integrate to zero. Here
$d\zeta_2=2\pi^{-2}(1+|z|^2)^{-3}dz$ and
\[
 \int_{|z|<r_1/s_j}|z|^2\,d\zeta_2=4\ell+O(1),\qquad
 \int_{|z|<r_1/s_j}Y|z|^2\,d\zeta_2=12\ell+O(1).
\]
The integrated cubic error costs $O(t^2)$ since the truncated
third moment is $O(1/t)$. The double integral is therefore
$1+4\ell(3a_{2j}s_j^2+a_{2i}s_i^2)+O(t^2)$.
Insert this in \eqref{eq:split-Y-test}.
\end{proof}

\begin{proof}[Proof of Theorem~\ref{thm:mass-sharp}]
By Lemma~\ref{lem:individual-precise} and $|\boldsymbol\tau|\le Ct^\alpha/\gamma$,
\[
 t^{-\alpha}\mathfrak d_j
 =L_j(\boldsymbol\xi)+O(t^\alpha/\gamma+\mathbf1_{\{\alpha<2\}}t^{2-\alpha})
 =L_j(\boldsymbol\xi)+o(\gamma).
\]
For $1<\alpha<2$, \eqref{eq:local-subcritical} further yields
\[
 b\mathfrak d_j=bt^\alpha L_j(\boldsymbol\xi)
       +2Mt^2\lambda_j^2\Delta_j\mathcal F_m+O(t^{2\alpha}/\gamma),
 \qquad t^{2\alpha}/\gamma=o(t^2).
\]
Separation gives $|\boldsymbol L|\le C$. Substituting in
\eqref{eq:trace-mass}--\eqref{eq:defect-profile} yields
\[
 \frac{\|\psi\|_P^2}{t^{2\alpha}}=\frac{|\boldsymbol L|^2}{\gamma}+O(1),
 \qquad \frac{\boldsymbol\tau}{t^\alpha}
             =-\frac{\boldsymbol L^\perp}{\gamma}+O(1).
\]
This proves the two equivalences. If the centers converge, use
\eqref{eq:scales-parametrization} to pass to the limit.
If $D^2\mathcal F_m(\boldsymbol\xi_*)$ is invertible, then
\eqref{eq:converse-center-relative} gives
$\operatorname{dist}(\boldsymbol\xi,\boldsymbol\xi_*)=O(t^\alpha)$.
Thus $L_j(\boldsymbol\xi)=L_j^*+O(t^\alpha)$, as required.
\end{proof}

\emph{Sharpness for $0<\alpha<2$ and $m\ge3$.}
Fix distinct centers $\xi_i^*$ and set
$(\lambda_1,\ldots,\lambda_m)=(e^a,e^{-a},1,\ldots,1)$.
Let $G_i(x)=M\sum_{j\ne i}G_P(x,\xi_j^*)$. In normal coordinates at
$\xi_i^*$ prescribe
\[
 k(\xi_i^*)=b\log\lambda_i-G_i(\xi_i^*),\qquad
 \nabla k(\xi_i^*)=-\nabla G_i(\xi_i^*),\qquad D^2 k(\xi_i^*)=-R I .
\]
Multiply the corresponding quadratic polynomials by disjoint smooth
cutoffs equal to one near the centers and sum them to obtain $k$.
For $K=e^k$ one has $A_i=\lambda_i^b$ and
$\nabla\mathcal F_m(\boldsymbol\xi_*)=0$.
For large $R$ the Hessian is negative definite.
As $a\to\infty$, $D_{13}\to\infty$ while $\sum_{i\ne2}D_{i2}$ stays
bounded. Fix $a$ large enough that $L_1^*\ne L_2^*$.
The branch in Theorem~\ref{thm:existence} then satisfies
\[
 \|\psi\|_P\asymp t^\alpha\sqrt{\ell},\qquad
 |\boldsymbol\tau|\asymp t^\alpha\ell
\]
by Theorem~\ref{thm:mass-sharp}.

\subsection{The next logarithmic term}

Put $V=|\boldsymbol L^\perp|^2$. At $\alpha=2$ define
\begin{align}
 \mathcal Q_4(\boldsymbol\xi)
 &=48M_2\sum_j\lambda_j^4 a_{4j}
  +16\sum_{i<j}D_{ij}(\lambda_i^2a_{2i}+\lambda_j^2a_{2j})
  +\frac{V}{4\pi^2}.
 \label{eq:quartic-coeff}
\end{align}
The spherical averages in \eqref{eq:radial-background} are independent
of the tangent frames.

\begin{theorem}\label{thm:fine-balance}
Under the hypotheses of Theorem~\ref{thm:mass-sharp}, for $0<\alpha<2$,
\begin{equation}\label{eq:fine-sub}
 b\delta=\frac{\alpha mM}{2}\mathcal C_{\alpha,m}t^\alpha
  +2Mt^2\sum_j\lambda_j^2\Delta_j\mathcal F_m
  +\frac{\alpha}{\gamma}V t^{2\alpha}+O(t^{2\alpha}).
\end{equation}
For $\alpha=2$,
\begin{equation}\label{eq:fine-end}
 3\delta=T_m(\boldsymbol\xi)t^2+
   \mathcal Q_4(\boldsymbol\xi)t^4\log(1/t)+O(t^4),
\end{equation}
where $T_m$ is defined in Remark~\ref{rem:endpoint-intrinsic}.
At a nondegenerate limiting configuration one may evaluate all
coefficients in \eqref{eq:fine-sub} and \eqref{eq:fine-end} at the limit,
with the same errors. The trace term in \eqref{eq:fine-sub} is
$O(t^{2\alpha})$ for $0<\alpha\le1$. In this range, at a nondegenerate
limit with $V_*=V(\boldsymbol\xi_*)>0$, the next term after the leading
interaction is $(\alpha V_*/8\pi^2)t^{2\alpha}\ell$.
For $1<\alpha<2$ one has $t^{2\alpha}\ell=o(t^2)$.

Suppose $\alpha=2$, $\boldsymbol\xi_*$ is a nondegenerate critical
point of $\mathcal F_m$ and $\Theta_m(\boldsymbol\xi_*)=0$.
If $\mathcal Q_4(\boldsymbol\xi_*)\ne0$, then for each sufficiently
small $\delta$ with $\delta\mathcal Q_4(\boldsymbol\xi_*)>0$ there is a
solution concentrating at $\boldsymbol\xi_*$, with
\[
 t^4\log(1/t)\sim 3\delta/\mathcal Q_4(\boldsymbol\xi_*).
\]
No sequence in Theorem~\ref{thm:converse-classification} with this limit
has $\delta\mathcal Q_4(\boldsymbol\xi_*)\le0$.
\end{theorem}

\begin{proof}
In Lemma~\ref{lem:individual-precise} use
\[
 \begin{aligned}
 \tau_j&=-t^\alpha(L_j-\overline L)/\gamma+O(t^\alpha),\\
 D_{ij}(s)&=t^\alpha D_{ij}
 \big(1-\tfrac{\alpha}{2b}(\tau_i+\tau_j)+O(|\boldsymbol\tau|^2)\big),\\
 s_j^2&=t^2\lambda_j^2\big(1-2\tau_j/b+O(|\boldsymbol\tau|^2)\big).
 \end{aligned}
\]
The first line follows from \eqref{eq:local-mass-coefficient}
and \eqref{eq:trace-mass}. In the sum over $j$, the linear part of
the interaction is
$-\alpha^2t^\alpha\sum_j\tau_j\sum_{i\ne j}D_{ij}/(2b)$.
The trace contributes $-4Mt^2\sum_j\lambda_j^2\tau_j\Delta_j\mathcal F_m/b$,
which is $O(t^{2\alpha})$ for $\alpha<2$. By \eqref{eq:defect-coeff}
the two contributions sum to
\[
 -\alpha t^\alpha\sum_jL_j\tau_j+O(t^{2\alpha})
 =\frac{\alpha}{\gamma}t^{2\alpha}V+O(t^{2\alpha}).
\]
The quadratic error is $O(t^\alpha|\boldsymbol\tau|^2)=o(t^{2\alpha})$.
For $\alpha=2$, $2/\gamma=\ell/(4\pi^2)$.
Setting $\boldsymbol\tau=0$ in the explicit $t^4\ell$ terms of
\eqref{eq:local-endpoint} costs $O(t^4\ell|\boldsymbol\tau|)=o(t^4)$.
Adding the two orders of each pair gives
$16D_{ij}(\lambda_i^2a_{2i}+\lambda_j^2a_{2j})t^4\ell$.
The identities $2\sum_{i<j}D_{ij}=mM\mathcal C_{\alpha,m}$
and \eqref{eq:local-source-sum} now give
\eqref{eq:fine-sub} and \eqref{eq:fine-end}.
At a nondegenerate limit the centers move by $O(t^\alpha)$.
Freezing the smooth coefficients there costs $O(t^{2\alpha})$.

For the last assertion fix $|\delta|\le t^2$. By
\eqref{eq:scale-center-together} the center equation has a unique
nearby zero $\boldsymbol\xi(t,\delta)$ at distance $O(t^2)$ from
$\boldsymbol\xi_*$. Indeed, write $F$ for the center field in
a chart with origin $\boldsymbol\xi_*$ and put
$A=-M_2D^2\mathcal F_m(\boldsymbol\xi_*)$. On a small fixed ball,
$\|I-A^{-1}DF\|\le1/2$ and $F(0)=O(t^2)$. Thus $v\mapsto v-A^{-1}F(v)$
contracts this ball into itself. The zero depends continuously on
$(t,\delta)$ for $t>0$. Evaluate the partial scale derivative at this zero,
\[
 G(t,\delta)=(\partial_{\log t}\widehat{\mathcal J}_{2,\rho})
                   (t,\boldsymbol\xi(t,\delta)).
\]
Since $\widehat\Theta_m(\boldsymbol\xi_*)=0$,
$G(t,\pm t^2)=\pm3t^2+o(t^2)$.
Every zero lifts to a solution by Lemma~\ref{lem:critical-equivalence}.
The correction tends to zero uniformly here by
\eqref{eq:psi-refined-estimate} and \eqref{eq:endpoint-tau-estimate}.
Thus every sequence of zeros tending to $t=0$ satisfies
\eqref{eq:fine-end}.
Writing $Q=\mathcal Q_4(\boldsymbol\xi_*)/3$ gives
$\delta=Qt^4\ell+O(t^4)$ at all such zeros.

Fix $0<\eta<|Q|/2$. For small $t$ all zeros lie strictly between
$(Q-\eta)t^4\ell$ and $(Q+\eta)t^4\ell$ in the mass variable.
Since $G(t,\pm t^2)$ has sign $\pm1$, continuity gives opposite
signs at the two endpoints, negative at the lower one.
Given small $\delta$ with $\delta Q>0$, solve
$\delta=(Q\pm\eta)t_\pm^4\log(1/t_\pm)$.
Both $t_\pm$ are small, and $|\delta|\le t^2$ between them.
The intermediate value theorem at fixed mass gives the required solution.
The exclusion follows directly from \eqref{eq:fine-end}.
\end{proof}

\begin{corollary}\label{ex:sharp-asymmetric}
Let $\alpha=m=2$, $M=48\pi^2$ and $\Lambda=15/16$.
For fixed $\varepsilon,\mu\in\mathbb R$ put
\[
 \log K(\xi)=\Lambda\xi_5^2+\varepsilon\xi_5(1-\xi_5^2)
                     +\mu(1-\xi_5^2)^2,\qquad
 B_{\varepsilon,\mu}=531+\tfrac{4352}{3}\varepsilon^2+1536\mu .
\]
For each sufficiently small $t>0$ there is a solution of mass
$2M+\delta_t$ whose scales have geometric mean $(s_+s_-)^{1/2}=t$.
Its centers tend to $(e_5,-e_5)$. Every sequence in
Theorem~\ref{thm:converse-classification} with this limit satisfies
\[
 3\delta=MB_{\varepsilon,\mu}t^4\ell+O(t^4),\qquad
 \frac{(\mathfrak d_\pm,-\gamma\tau_\pm)}{t^2}
 \longrightarrow\pm\frac{16M}3\varepsilon(1,1),\qquad
 \frac{\sqrt\gamma\|\psi\|_P}{t^2}
 \longrightarrow\frac{16\sqrt2 M}3|\varepsilon|.
\]
In particular,
\[
 \frac{\gamma}{t^2}\log\frac{s_+}{s_-}
 \longrightarrow\frac{32M}{9}\varepsilon .
\]
If $B_{\varepsilon,\mu}\ne0$, such solutions exist for every small
$\delta$ with $\delta B_{\varepsilon,\mu}>0$. The mass law excludes
the opposite sign. For $B_{\varepsilon,\mu}=0$ it gives only
$\delta_t=O(t^4)$.
For fixed small $\varepsilon\ne0$, the solutions for $\mu=0$ and
$\mu=-1$ have the same leading local defects and concentrate on
opposite sides of resonance.
\end{corollary}

\begin{proof}
At the poles both background values agree, $\lambda_\pm=1$ and
$D_{+-}=3M$. The pair is critical. In horizontal coordinates,
\eqref{eq:antipodal-full-Hessian} gives four identical Hessian blocks
\[
 A=\begin{pmatrix}-3/8+2\varepsilon&3/2\\3/2&-3/8-2\varepsilon\end{pmatrix},
 \qquad \operatorname{det} A=-135/64-4\varepsilon^2<0.
\]
Indeed $\xi_5(1-\xi_5^2)=\pm |x|^2+O(|x|^4)$ for horizontal displacement
$x$ and $(1-\xi_5^2)^2=|x|^4$.
For $\sigma=\pm1$, $u=|v|^2$ in the stereographic chart at $\sigma e_5$,
\[
 A_\sigma^0(v)=(1+u)^3
 \exp\left(-\frac{4\Lambda u}{(1+u)^2}
 +\frac{4\sigma\varepsilon u(1-u)}{(1+u)^3}
 +\frac{16\mu u^2}{(1+u)^4}\right).
\]
Thus
\[
 \begin{aligned}
 a_{2,\sigma}&=3-4\Lambda+4\sigma\varepsilon,\\
 a_{4,\sigma}&=3-4\Lambda+8\Lambda^2+8\varepsilon^2
              -(4+16\Lambda)\sigma\varepsilon+16\mu .
 \end{aligned}
\]
By \eqref{eq:defect-coeff}, $L_\sigma^*=16M\sigma\varepsilon/3$ and
$\Theta_2=0$. In \eqref{eq:quartic-coeff} the first two terms sum to
$M(531+768\varepsilon^2+1536\mu)$. The last equals
$2(16M\varepsilon/3)^2/(4\pi^2)=2048M\varepsilon^2/3$.
Proposition~\ref{prop:prescribed-scale-endpoint} gives existence at fixed
scale. Theorem~\ref{thm:fine-balance} gives the mass law and existence
at fixed mass on the stated side. Since $L_+^*+L_-^*=0$, the two
limits involving $\mathfrak d_\pm$, $\tau_\pm$ and $\psi$ follow from
Theorem~\ref{thm:mass-sharp}.
By nondegeneracy and \eqref{eq:converse-center-relative},
$\lambda_\pm=1+O(t^2)$ at the modulated centers. Hence
\[
 \frac{\gamma}{t^2}\log\frac{s_+}{s_-}
 =\frac{\gamma}{3t^2}(\tau_--\tau_+)+O(\gamma)
 \longrightarrow\frac{32M}{9}\varepsilon.
\]
For $\varepsilon^2<3015/4352$ we have
$B_{\varepsilon,-1}<0<B_{\varepsilon,0}$.
\end{proof}

\subsection{Profiles and peak heights}

\begin{corollary}\label{thm:quantization}
Let $\boldsymbol\xi\to\boldsymbol\xi_*$ in Theorem~\ref{thm:mass-sharp}.
For $0<\beta<1$,
\[
 \nu\rightharpoonup M\sum_i\delta_{\xi_i^*},\qquad
 \phi\longrightarrow M\sum_iG_P(\cdot,\xi_i^*)
 \quad\text{in }C^{3,\beta}_{\rm loc}
       (\mathbb S^4\setminus\{\xi_i^*:1\le i\le m\}).
\]
With $X_i(v)=R_{\xi_i}S(v)$ and $R>0$ fixed,
\[
 \begin{aligned}
 \phi(X_i(s_i z))-\phi(\xi_i)&\longrightarrow
 -b\log(1+|z|^2) \quad\text{in }C^{3,\beta}(B_R),\\
 \max_{B_{Rs_i}(\xi_i)}\phi
 &=-2b\log s_i-\beta_\alpha+
 M\sum_{j\ne i}G_P(\xi_i,\xi_j)+\mathfrak d_i/\gamma+O_R(t^\alpha).
 \end{aligned}
\]
\end{corollary}

\begin{proof}
Weak convergence follows from \eqref{eq:local-source-sum} and
the exterior density bound, applied with arbitrarily small fixed radii.
On each compact set off the limiting centers the equation for
$\phi-M\sum_i G_P(\cdot,\xi_i^*)$ has right hand side
$d\nu/d\xi-\delta/|\mathbb S^4|=o_{L^p}(1)$. The difference tends to
zero in $L^p$ by \eqref{eq:Green-limit-second-order} and
\eqref{eq:converse-improved-regime}. Interior $W^{4,p}$ estimates
with $p>4/(1-\beta)$ give the exterior limit.

On any fixed $z$-ball, $\|g_i-1\|_p=O_R(t^\alpha)$ for finite $p$
by \eqref{eq:raw-multiplier}, \eqref{eq:converse-center-relative}
and Lemma~\ref{lem:sharp-oscillation}.
Also $P(g_i-1)=O_R(t^\alpha)$ in $L^\infty$ there. Use H\"older on
a larger ball with kernel exponent $3/2$, then the global $L^1$ bound
on its complement. By \eqref{eq:actual-masses} the self density pulled
back by $z\mapsto X_i(s_i z)$ is $M\,d\mu+O_{L^p(B_R)}(t^\alpha)\,dz$.
All other terms are $O_R(t^\alpha)$ in $L^p$, since
$\|\mathcal R_\alpha f_0\|_\infty\le C$,
$\mathcal R_\alpha f_j=O_R(t^{\alpha-4})$ for $j\ne i$ there and
$s_i^{2b}f(X_i(s_i z))$ is bounded in every finite local $L^p$.
Thus
\[
 (2s_i)^4\frac{d\nu}{d\xi}(X_i(s_i z))
 =\frac{48(8-\alpha)}{(1+|z|^2)^4}+O_{L^p(B_R)}(t^\alpha).
\]
The leading term is $\Delta^2 U_{1,0}$. Put $v_i(z)=\psi(X_i(s_i z))-n_i$.
The exact conformal volume factor is
$(2s_i)^4(1+s_i^2|z|^2)^{-4}$. Its relative error from $(2s_i)^4$
is $O_R(t^2)$. Subtracting \eqref{eq:P-W} and using conformal covariance gives
$\|\Delta_z^2 v_i\|_{L^p(B_{2R})}\le C_Rt^\alpha$.
Lemma~\ref{lem:sharp-oscillation} gives the same bound for $v_i$.
Interior estimates yield
\[
 \psi(X_i(s_i z))=n_i+O_{C^{3,\beta}(B_R)}(t^\alpha)
 =\mathfrak d_i/\gamma+O_{C^{3,\beta}(B_R)}(t^\alpha).
\]
Here $n_i-c_i=O(t^4\|\psi\|_P)$. The self bubble differs from its
central value by $-b\log(1+|z|^2)+b\log(1+s_i^2|z|^2)$.
The other bubbles vary by $O_R(t|z|)$ in value, with derivatives
of order one through four bounded by $C_Rt$. Since
$-b\log(1+|z|^2)+C_Rt|z|\le C_R't^2$ on bounded sets,
the maximum exceeds the central value by at most $C_R t^\alpha$.
Use \eqref{eq:mean-asymptotic} and \eqref{eq:Green-limit-second-order}
at $\xi_i$.
\end{proof}

\section{Antipodal solutions and geometric multiplicity}\label{sec:b-examples}

\subsection{Antipodal branches}

For the pair $\boldsymbol p=(e_5,-e_5)$ consider
\begin{equation}\label{eq:antipodal-K}
 K_\Lambda(\xi)=e^{\Lambda\xi_5^2}.
\end{equation}

\begin{corollary}\label{cor:antipodal}
Let $0<\alpha<2$ and $\Lambda>b_\alpha/2$. For all small $\delta>0$,
\eqref{eq:intro-normalized} with $K=K_\Lambda$ and $\rho=2M_\alpha+\delta$
has a two-bubble solution with centers $(e_5,-e_5)$ and equal scales.
The branch is locally unique and nondegenerate, with Morse index two.

At $\alpha=2$, let $\Lambda>0$ with
$\Lambda\neq15/16,3/2$. Then
\[
 \mathcal C_{2,2}(e_5,-e_5)=3,
 \qquad
 \Theta_2(e_5,-e_5)=48\pi^2(30-32\Lambda).
\]
For every sufficiently small nonzero $\delta$ with
$\delta(30-32\Lambda)>0$, there is a locally unique, nondegenerate
two-bubble branch with modulation centers $(e_5,-e_5)$, equal scales, and
\[
 \rho=2M_2+\delta,
 \qquad
 t_\rho^2=\frac{3\delta}{48\pi^2(30-32\Lambda)}
 +o(|\delta|).
\]
Its Morse index is
\[
 \operatorname{ind}(\phi_\rho)=
 \begin{cases}
 6,&0<\Lambda<15/16,\\
 5,&15/16<\Lambda<3/2,\\
 1,&\Lambda>3/2.
 \end{cases}
\]
The solutions are invariant under rotations of the first four
coordinates and under $\xi_5\mapsto-\xi_5$.
\end{corollary}

\begin{proof}
By Lemma~\ref{lem:Green-limit}, for some constant $g_0$,
\begin{equation*}
 G_P(x,y)=g_0-\frac1{8\pi^2}\log|x-y|.
\end{equation*}
Let $p\in\mathbb S^4$ and identify both $T_p\mathbb S^4$ and
$T_{-p}\mathbb S^4$ with $p^\perp$ in $\mathbb R^5$. For small
$u,v\in p^\perp$,
\begin{equation}\label{eq:antipodal-Green-quadratic}
 \begin{aligned}
 |\exp_pu-\exp_{-p}v|^2
 &=4-|u+v|^2+O((|u|+|v|)^4),\\
 M_\alpha G_P(\exp_pu,\exp_{-p}v)
 &=M_\alpha G_P(p,-p)+\frac{b_\alpha}{4}|u+v|^2
 +O((|u|+|v|)^4).
 \end{aligned}
\end{equation}
At $p=e_5$ both Green gradients vanish and
$\log K_\Lambda(\exp_{\pm p}u)=\Lambda-\Lambda|u|^2+O(|u|^4)$.
Thus $\boldsymbol p$ is critical and
\begin{equation}\label{eq:antipodal-full-Hessian}
 D^2\mathcal F_2[(u,v),(u,v)]
 =-2\Lambda(|u|^2+|v|^2)+\frac{b_\alpha}{2}|u+v|^2.
\end{equation}
The eigenvalues are $-2\Lambda$ and $b_\alpha-2\Lambda$, each
of multiplicity four. Equal backgrounds give $\lambda_1=\lambda_2=1$.
For $0<\alpha<2$ and $\Lambda>b_\alpha/2$ the center Hessian
is negative definite. Apply Theorem~\ref{thm:existence}.

For $\alpha=2$, $\kappa_2=9/\pi^2$ and $I_2=8\pi^2$. Hence
$\mathcal C_{2,2}=3$. The partial trace of
\eqref{eq:antipodal-full-Hessian} is $6-8\Lambda$. This gives
$\Theta_2/M_2=6+4(6-8\Lambda)=30-32\Lambda$.
Now apply Theorem~\ref{thm:endpoint-existence}.
The center contribution to \eqref{eq:endpoint-index} is four
for $0<\Lambda<3/2$ and zero for $\Lambda>3/2$.

Use identical radial cutoffs. Local uniqueness forces the reduced
critical point to be fixed by $O(4)$ on the first four coordinates,
so the centers are the poles. Reflection of $\xi_5$ followed by
interchange gives equal scales. The normal correction inherits
both symmetries by uniqueness.
\end{proof}

\begin{corollary}\label{cor:antipodal-thresholds}
Let $\alpha=m=2$, $K=K_\Lambda$ and $\delta=\rho-96\pi^2$.
The following symmetric solutions have centers $(e_5,-e_5)$ and
equal scales $t$.
\begin{enumerate}[label=\textup{(\roman*)}]
\item If $\Lambda=15/16$, a solution exists for each small $t>0$ with
\begin{equation}\label{eq:threshold-mass-log}
 \delta=177M_2\,t^4\log(1/t)+O(t^4).
\end{equation}
Such a solution also exists for every small $\delta>0$.
Its Morse index is six.
\item If $\Lambda=3/2$, a solution exists for every small $\delta<0$,
with $t^2\sim|\delta|/(6M_2)$. Its Morse index is five.
\end{enumerate}
In both cases the solutions are nondegenerate on $\mathcal H$.
Up to permutation, they exhaust the
sequences of Theorem~\ref{thm:converse-classification} whose two
centers tend to the poles. In particular the solution is locally
unique at fixed mass on the indicated side.
\end{corollary}

\begin{proof}
At $\boldsymbol p$, symmetry gives $\boldsymbol\tau=0$ and
$D_{\boldsymbol\xi}\widehat{\mathcal J}_{2,\rho}=0$ for every
admissible $(t,\delta)$. By $O(4)$ invariance the mixed derivatives
in $t$ and the centers vanish. Reflection followed by interchange
fixes $t$ and reverses the relative scale. Thus the mixed scale entry
vanishes before eliminating $\boldsymbol\tau$. This cancellation is
needed at $\Lambda=15/16$, where the general Schur bound
$O(t^4/\gamma)$ has the order of the leading scale term.

Write $D=t\partial_t$, $L=\log(1/t)$, and take scale derivatives at
fixed $\delta$. At $\Lambda=15/16$, Lemma~\ref{lem:pole-fourth-order}
gives, for $|\delta|\le C_0t^2$,
\begin{align*}
 D\widehat{\mathcal J}_{2,\rho}
 &=3\delta-531M_2 t^4L+O(t^4+|\delta|t^2+\delta^2L),\\
 D^2\widehat{\mathcal J}_{2,\rho}
 &=-2124M_2t^4L+O(t^4+|\delta|t^2+\delta^2L).
\end{align*}
Indeed $24(6-8\Lambda+8\Lambda^2)=531/4$ at this value.
Fix $0<\eta<177M_2$. At $\delta=(177M_2\pm\eta)t^4L$ the first
derivative has opposite signs. For fixed $t$, continuity gives a zero
between these two masses. For fixed small $\delta>0$, the same
argument applies between the scales solving $t^4L=\delta/(177M_2\pm\eta)$.
At any zero with $|\delta|\le C_0 t^2$,
$|\delta|t^2+\delta^2L\le(1+C_0L)t^2|\delta|$.
Absorbing these terms gives $|\delta|=O(t^4L)$. Substitution proves \eqref{eq:threshold-mass-log}
and $D^2\widehat{\mathcal J}_{2,\rho}=-12\delta+o(\delta)<0$.
The center Hessian tends to $-M_2D^2\mathcal F_2$ and has four negative
and four positive directions by \eqref{eq:antipodal-full-Hessian}.

At $\Lambda=3/2$, $\Theta_2=-18M_2$. Write $t^2=|\delta|q$ for
$\delta<0$. The scale equation divided by $|\delta|$ tends to
$-3+18M_2q$. Choosing $q$ on either side of $1/(6M_2)$ gives a zero
with $t^2\sim|\delta|/(6M_2)$. Its scale Hessian is
$-6\delta+o(|\delta|)>0$ by \eqref{eq:endpoint-reduced-after-tau}.
Lemma~\ref{lem:critical-equivalence} lifts the zeros in both cases
to solutions.

For the center Hessian in \textup{(ii)}, take a unit vector $e\in\mathbb R^4$
and put $p_\pm(x)=(xe,\pm\sqrt{1-x^2})$. Along this curve
$\lambda_1=\lambda_2=1$ and $|p_+-p_-|^2=4(1-x^2)$. The Green formula
$M_2G_P=C-6\log|p_+-p_-|$ yields
\begin{align*}
 \mathcal F_2&=C+3(1-x^2)-3\log(1-x^2)
       =\mathcal F_2(\boldsymbol p)+\tfrac32x^4+O(x^6),\\
 \mathcal G_2&=C'+3(1-x^2)-6\log(1-x^2)
       =\mathcal G_2(\boldsymbol p)+3x^2+O(x^4).
\end{align*}
Here $\mathcal C_{2,2}=3/(1-x^2)$. The identities
$\Delta\xi_5^2=2-10\xi_5^2$ and
$\Delta_z\log|z-y|^2=4/|z-y|^2-3$ give
$\Delta_i\mathcal F_2=-12+15x^2+9-3/(1-x^2)$.
With $T_2$ from Remark~\ref{rem:endpoint-intrinsic},
\[
 T_2/M_2=-12+60x^2-6/(1-x^2)=-18+54x^2+O(x^4).
\]
Reflection followed by interchange fixes $(e,e)$ and negates $(e,-e)$.
The Hessian therefore splits into two blocks. The block on $(e,-e)$
is positive by \eqref{eq:antipodal-full-Hessian}.
Symmetry and the quartic expansion give $\nabla\mathcal F_2=O(x^3)$
along the curve.
By Remark~\ref{rem:endpoint-intrinsic},
$\widehat\Theta_2-T_2=O(x^6)$, with derivative $O(x^5)$.
Thus at the selected scale,
\[
 \frac12\frac{d^2}{dx^2}\widehat{\mathcal J}_{2,\rho}
       (t,p_+(x),p_-(x))\Big|_{x=0}
 =-\frac32\delta-27M_2t^2+o(|\delta|)
 =-3|\delta|+o(|\delta|).
\]
This holds for every unit $e$.

In both cases the relative-scale block is positive by
Lemma~\ref{lem:relative-mixed-estimate}. The normal amplitudes and
the positive remainder tend to zero by Proposition~\ref{prop:correction}.
The normal index is therefore one by Proposition~\ref{prop:normal-index}.
Lemma~\ref{lem:exact-Hessian-splitting} yields indices
$1+1+4=6$ and $1+0+4=5$, respectively, with zero nullity.

Every sequence in Theorem~\ref{thm:converse-classification} approaching
the poles satisfies the reduced equations and $|\delta|\le C_0t^2$.
In \textup{(i)}, write $A=-M_2D^2\mathcal F_2(\boldsymbol p)$ and
let $F$ be the reduced center gradient. On a small convex chart,
$\|I-A^{-1}DF\|\le1/2$ by uniform $C^2$ convergence. Thus $F$
is injective, and symmetry forces $\boldsymbol\xi=\boldsymbol p$.
At fixed mass every scale zero in this range is a simple downward
crossing in $\log t$. Hence there is at most one.

In \textup{(ii)}, write the horizontal coordinates as $v+w,v-w$
on the two hemispheres, $v,w\in\mathbb R^4$. Reflection and interchange
send $w$ to $-w$. Uniform positivity of the $w$ Hessian gives $w=0$.
By \eqref{eq:converse-endpoint-law}, $\delta<0$ and
$q=t^2/|\delta|\to1/(6M_2)$. For $v=xe$ the scale field divided
by $|\delta|$ converges in $C^1(q,x)$ to
$-3-\widehat\Theta_2(p_+(x),p_-(x))q$. Its $q$ derivative is positive
near $x=0$. The unique root in a fixed interval satisfies
$q_\delta(x)=1/(6M_2)+O(x^2)+o(1)$ uniformly.
Denote the energy after substitution by $E_\delta(x)$.
By stationarity we differentiate at fixed $t$.
The even $C^2$ remainder in \eqref{eq:endpoint-reduced-after-tau}
has $x$ derivative $o(|\delta|)x$. Hence
\[
 E_\delta'(x)=-6M_2x^3-6|\delta|x+
                  O(x^5+|\delta|x^3)+o(|\delta|)x .
\]
This is negative for $0<x<r_0$ with fixed small $r_0$.
Thus $v=0$. Uniqueness of the remaining variables proves exhaustion.
The fixed-radius assertion follows as in the proof of
\eqref{eq:scaled-modulation-neighborhood}.
\end{proof}

\subsection{Two antipodal solutions at the same mass}

For $\Lambda=15/16+h$, the terms $ht^2$ and $t^4\log(1/t)$
balance at $t^2\asymp h/\log(1/h)$.

\begin{theorem}\label{thm:two-pole-scales}
Let $\alpha=m=2$, $M=48\pi^2$ and $h\downarrow0$. Set
\[
 \begin{aligned}
 K_h&=\exp\big[(15/16+h)\xi_5^2\big],&
 \rho_h&=2M-c_hMh^2/H,& H&=\log(1/h),\\
 c_{\rm th}&=512/1593,& x_*&=16/531,& u_h&=(\log H)/H .
 \end{aligned}
\]
Consider sequences of solutions for $(K_h,\rho_h)$ within
$\varepsilon_*$ in $H^2$ of two-bubble sums whose centers tend to
$\boldsymbol p=(e_5,-e_5)$ and whose larger scale tends to zero.
Take $\varepsilon_*$ uniform as in
Theorem~\ref{thm:converse-classification}.

\begin{enumerate}[label=\textup{(\roman*)}]
\item Let $c_h=c>0$ be fixed. For $0<c<c_{\rm th}$ there are two solutions
$\phi_{h,-},\phi_{h,+}$ for all small $h$. Their common scales satisfy
\begin{equation}\label{eq:double-scale-law}
 \frac{t_\pm^2\log(1/t_\pm)}h=x_\pm+o(1),\qquad
 \frac{64}3 x_\pm-354x_\pm^2=c,\qquad 0<x_-<x_+ .
\end{equation}
No such sequence exists for $c\ge c_{\rm th}$.
\item Let $c_h=c_{\rm th}-\kappa u_h$ with $\kappa$ fixed.
For $\kappa>c_{\rm th}$ there are again two solutions for all small $h$.
With $a_\kappa=\sqrt{(\kappa-c_{\rm th})/354}$ one has
\begin{equation}\label{eq:window-separation}
 \frac{t_\pm^2\log(1/t_\pm)}h=x_*\pm a_\kappa\sqrt{u_h}
                  +o(\sqrt{u_h}),\qquad
 \frac{\|\phi_{h,+}-\phi_{h,-}\|_P}{\sqrt{u_h}}
 \longrightarrow \sqrt{\frac{24M}5}\,\frac{a_\kappa}{x_*}.
\end{equation}
For $\kappa<c_{\rm th}$ no such sequence exists. We make no assertion
for the moving threshold $\kappa=c_{\rm th}$.
\end{enumerate}
In each range with two solutions, their centers are the poles.
Both solutions are nondegenerate on $\mathcal H$. Their indices are
five and six in order of increasing scale. Every sequence in the stated
class consists, for small $h$, of these solutions up to permutation.
\end{theorem}

\begin{proof}
Put $\delta=\rho_h-2M$, $L=\log(1/t)$, $D=t\partial_t$. All estimates
below are uniform for $c_h$ in a fixed compact subinterval of
$(0,\infty)$. For any sequence in the theorem,
\eqref{eq:converse-improved-regime} gives $|\delta|\le C_0t^2$ and
the normal and relative equations have their unique small solutions.
The limiting center Hessian $-M D^2\mathcal F_{2,K_0}(\boldsymbol p)$
for $K_0=e^{15\xi_5^2/16}$ is invertible. By
\eqref{eq:endpoint-reduced-after-tau}, the injectivity argument in
Corollary~\ref{cor:antipodal-thresholds} applies uniformly for small $h$.
Symmetry gives $\boldsymbol\xi=\boldsymbol p$ and $\boldsymbol\tau=0$.

At fixed $h,\delta$ let $J_h(t)=\widehat{\mathcal J}_{2,\rho_h}
(t,\boldsymbol p)$. Lemma~\ref{lem:pole-fourth-order} gives
\begin{equation}\label{eq:double-derivative}
 \begin{aligned}
 D J_h&=3\delta+32Mh\,t^2-531M t^4 L+R_h,\\
 |R_h|+|DR_h|&\le C(ht^4L+t^4+|\delta|t^2+\delta^2L).
 \end{aligned}
\end{equation}
Indeed $96(6-8\Lambda+8\Lambda^2)=531+O(h)$ and $D(t^4L)=t^4(4L-1)$.
Since $|\delta|L\le C_0t^2L=o(1)$, the error is
$o(|\delta|+ht^2+t^4L)$. At any zero,
\[
 ht^2\asymp|\delta|+t^4L,\qquad C^{-1}h/H\le t^2\le Ch/L .
\]
Thus $2L/H\to1$, and $x=t^2L/h$ stays in a compact subinterval of
$(0,\infty)$.

On any such interval let $t=t(x)$ be the small root of $t^2L=hx$.
Then
\[
 Dx=x(2-1/L),\qquad 2L=H+\log L-\log x=H+\log H+O(1).
\]
In particular $|\delta|/t^2=O(h)$. In \eqref{eq:double-derivative},
multiplication of the error bound by $H/h^2$ gives
$O(h+H^{-1}+h/H+h^2)=O(H^{-1})$.
Use $\partial_x=(Dx)^{-1}D$ to obtain
\begin{equation}\label{eq:double-parabola}
 \begin{aligned}
 F_h(x):=\frac{H}{3Mh^2}DJ_h(t(x))
     &=-c_h+(1-u_h)P_0(x)+O_{C^1_x}(H^{-1}),\\
 P_0(x)&=\frac{64}3 x-354x^2=c_{\rm th}-354(x-x_*)^2.
 \end{aligned}
\end{equation}
Here $H/(2L)=1-u_h+O_{C^1_x}(H^{-1})$.

For $0<c<c_{\rm th}$ the limiting field has two simple zeros.
On small disjoint intervals about them, $C^1$ convergence gives
strict monotonicity and opposite endpoint signs for $F_h$.
On the remaining compact set the limit is bounded away from zero.
This proves \eqref{eq:double-scale-law}. For $c\ge c_{\rm th}$,
$F_h\le-c_{\rm th}u_h+O(H^{-1})<0$.

In case \textup{(ii)}, \eqref{eq:double-parabola} gives at a zero
\[
 354(1-u_h)(x-x_*)^2=(\kappa-c_{\rm th})u_h+O(H^{-1}).
\]
For $\kappa<c_{\rm th}$ this is impossible. At $\kappa=c_{\rm th}$
it gives only $|x-x_*|=O(H^{-1/2})$. For $\kappa>c_{\rm th}$ put
$z=(x-x_*)/\sqrt{u_h}$. All zeros have bounded $z$. On compact intervals,
\[
 \frac{F_h(x_*+\sqrt{u_h}\,z)}{u_h}
 \longrightarrow \kappa-c_{\rm th}-354z^2 \quad\text{in }C^1.
\]
Indeed $H^{-1}/u_h=1/\log H\to0$, and differentiation of the error
in $z$ gains $\sqrt{u_h}$. The two simple zeros $\pm a_\kappa$ give
exactly two roots as in \textup{(i)}.

Lemma~\ref{lem:critical-equivalence} lifts each root to a solution.
The sign of $D^2J_h$ is that of $F'_h$, positive at the smaller root
and negative at the larger one. By rotation invariance the mixed
center--scale derivatives vanish. The center Hessian has four negative
and four positive eigenvalues.
Lemma~\ref{lem:relative-mixed-estimate} gives a positive relative entry.
The normal index is one by Proposition~\ref{prop:normal-index}.
Lemma~\ref{lem:exact-Hessian-splitting} gives the indices $1+4=5$
and $1+4+1=6$, with zero nullity.

Finally, let $\kappa>c_{\rm th}$. Since $Dx\to2x_*$ between the two roots,
\[
 d_h:=\log(t_+/t_-)=\frac{a_\kappa}{x_*}\sqrt{u_h}+o(\sqrt{u_h}).
\]
By \eqref{eq:psi-refined-estimate} each correction is
$O(t_\pm^2\sqrt H)=o(d_h)$ in $H^2$. The derivative bounds in
Lemma~\ref{lem:modulation} give
\[
 \phi_{h,+}-\phi_{h,-}
 =d_h(Z_{1,0}+Z_{2,0})\big|_{t=t_-}+o_{H^2}(d_h).
\]
By \eqref{eq:kernel-Gram} the squared energy norm of the sum tends
to $2q_2Mb_2^2/5=24M/5$. This proves \eqref{eq:window-separation}.
\end{proof}

\subsection{Changes of resonance side under perturbations}

\begin{corollary}\label{thm:coefficient-transition}
Let $\alpha=2$, $m=2$, and $K_0(\xi)=\exp(15\xi_5^2/16)$.
There is an open neighborhood $\mathcal V$ of $K_0$ in the positive
cone of $C^8(\mathbb S^4)$ and a unique $C^1$ map
$K\mapsto\boldsymbol\xi(K)$ into a fixed neighborhood of $(e_5,-e_5)$
such that
\[
 \nabla\mathcal F_{2,K}(\boldsymbol\xi(K))=0,
 \qquad \boldsymbol\xi(K_0)=(e_5,-e_5).
\]
Set
\[
 \mathcal Q(K)=\Theta_{2,K}(\boldsymbol\xi(K)).
\]
Then $\mathcal Q$ is $C^1$ and
\begin{equation}\label{eq:coefficient-transversality}
 D\mathcal Q(K_0)[K_0\xi_5^2]=-1536\pi^2.
\end{equation}
After shrinking $\mathcal V$, the set $\{K\in\mathcal V:\mathcal Q(K)=0\}$
is a $C^1$ hypersurface. Both sets $\mathcal Q>0$ and $\mathcal Q<0$
are nonempty. For each fixed $K\in\mathcal V$ with $\mathcal Q(K)\neq0$
and every sufficiently small nonzero $\delta$ with
$\delta\mathcal Q(K)>0$, there is a locally unique nondegenerate
two-bubble branch concentrating at $\boldsymbol\xi(K)$, with
\begin{equation}\label{eq:coefficient-transition-branch}
 t_\rho^2=\frac{3\delta}{\mathcal Q(K)}+o(|\delta|),
 \qquad \operatorname{ind}(\phi_\rho)=5+\mathbf1_{\{\delta>0\}}.
\end{equation}
For $K$ on the hypersurface, solutions exist for every sufficiently
small $\delta>0$ and satisfy
\[
 3\delta=\mathcal Q_{4,K}(\boldsymbol\xi(K))\,t^4\log(1/t)+O_K(t^4),
 \qquad \mathcal Q_{4,K}(\boldsymbol\xi(K))>0.
\]
There is no sequence in Theorem~\ref{thm:converse-classification}
with this limit and $\delta\le0$. The mass interval may depend on $K$.
\end{corollary}

\begin{proof}
In product coordinates the map
$(K,\boldsymbol\xi)\mapsto\nabla\mathcal F_{2,K}(\boldsymbol\xi)$
is $C^1$. Its center derivative at $(K_0,\boldsymbol p)$ has
eigenvalues $-15/8,9/8$, both of multiplicity four, by
\eqref{eq:antipodal-full-Hessian}. The implicit function theorem
gives $\boldsymbol\xi(K)$ with center index contribution four.
By \eqref{eq:intro-endpoint-selector}, $\mathcal Q$ is $C^1$.
Along \eqref{eq:antipodal-K} the centers stay fixed and
\[
 \mathcal Q(K_\Lambda)=48\pi^2(30-32\Lambda),\qquad
 \left.\partial_\Lambda K_\Lambda\right|_{\Lambda=15/16}=K_0\xi_5^2.
\]
Thus \eqref{eq:coefficient-transversality} holds and $\mathcal Q$
changes sign across its regular zero set. Off this hypersurface,
Theorem~\ref{thm:endpoint-existence} yields
\eqref{eq:coefficient-transition-branch}. By \eqref{eq:radial-background}
and \eqref{eq:quartic-coeff}, $\mathcal Q_{4,K}(\boldsymbol\xi(K))$
depends continuously on $K$. Its value at $K_0$ is $531M_2$ by
Corollary~\ref{ex:sharp-asymmetric} with $\varepsilon=\mu=0$.
Shrink $\mathcal V$ to keep this coefficient positive and apply
Theorem~\ref{thm:fine-balance}.
\end{proof}

\begin{corollary}\label{cor:nonsymmetric-transition}
Let $\alpha=2$, $m=2$, and
\[
 K_{\Lambda,\varepsilon}(\xi)
 =\exp(\Lambda\xi_5^2+\varepsilon\xi_1).
\]
For $(\Lambda,\varepsilon)$ near $(15/16,0)$, let $x$ be the unique
small solution of
\begin{equation}\label{eq:nonsymmetric-center}
 \varepsilon+x\left(\frac3{1-x^2}-2\Lambda\right)=0,
 \qquad
 p_+=(x,0,0,0,\sqrt{1-x^2}),
 \quad p_-=(x,0,0,0,-\sqrt{1-x^2}).
\end{equation}
Then $(p_+,p_-)$ is the unique critical configuration near $(e_5,-e_5)$.
Its center Hessian is nonsingular, with
$\operatorname{ind}(-D^2\mathcal F_2)=4$. At this configuration,
\begin{align}
 \mathcal C_{2,2}&=\frac3{1-x^2},\qquad
 \Theta_2=48\pi^2 S(\Lambda,\varepsilon),\notag\\
 S(\Lambda,\varepsilon)
 &=30-32\Lambda+8\Lambda x^2+\frac{42x^2}{1-x^2}.
 \label{eq:nonsymmetric-selector}
\end{align}
There is a unique analytic even threshold curve
\begin{equation}\label{eq:nonsymmetric-threshold}
 \Lambda_*(\varepsilon)=\frac{15}{16}
 +\frac{11}{9}\varepsilon^2+O(\varepsilon^4)
\end{equation}
on which $S=0$. Off this curve \eqref{eq:coefficient-transition-branch} holds with
$\mathcal Q=48\pi^2 S$. The branch lies above resonance for
$\Lambda<\Lambda_*(\varepsilon)$ and below it for
$\Lambda>\Lambda_*(\varepsilon)$. On the curve the fourth-order law
of Corollary~\ref{thm:coefficient-transition} applies on the positive side.
For $\varepsilon\neq0$, the limiting centers are not antipodal.
\end{corollary}

\begin{proof}
By uniqueness in Corollary~\ref{thm:coefficient-transition}, rotations
of $(\xi_2,\xi_3,\xi_4)$ fix both centers and reflection of $\xi_5$
interchanges them. Restrict $\mathcal F_2$ to this fixed set. Its value is
\[
 C+2\Lambda(1-x^2)+2\varepsilon x-6\log(2\sqrt{1-x^2}).
\]
Half its derivative gives \eqref{eq:nonsymmetric-center}. The derivative
of the left side in $x$ is $9/8$ at $(\Lambda,\varepsilon,x)=(15/16,0,0)$.
Hence $x$ is analytic and odd in $\varepsilon$, with
$x=-\varepsilon/(3-2\Lambda)+O(\varepsilon^3)$.

Equal backgrounds give $\lambda_1=\lambda_2=1$, hence
$\mathcal C_{2,2}=12/|p_+-p_-|^2=3/(1-x^2)$.
Using $\Delta_z\log|z-y|^2=4/|z-y|^2-3$ off the diagonal gives
\[
 \begin{aligned}
 \Delta_{\xi_i}\mathcal F_2
 &=-8\Lambda+10\Lambda x^2-4\varepsilon x+9-\frac3{1-x^2},\\
 \Theta_2/(48\pi^2)
 &=36-32\Lambda+40\Lambda x^2-16\varepsilon x-\frac6{1-x^2}.
 \end{aligned}
\]
Eliminate $\varepsilon x$ by \eqref{eq:nonsymmetric-center} to obtain
\eqref{eq:nonsymmetric-selector}. In particular,
\[
 S=-32(\Lambda-15/16)+\frac{352}{9}\varepsilon^2
   +O\big(|\Lambda-15/16|\varepsilon^2+\varepsilon^4\big).
\]
Since $\partial_\Lambda S<0$ nearby and $S$ is even in $\varepsilon$,
the implicit function theorem yields \eqref{eq:nonsymmetric-threshold}.
The sign of $S$ is that of $\Lambda_*(\varepsilon)-\Lambda$.
For $\varepsilon\ne0$,
$p_++p_-=2xe_1\ne0$.
\end{proof}

\subsection{Selection on a circle and geometric multiplicity}

Let $\alpha=m=2$ and let $a$ be a smooth positive even function
on $\mathbb S^4$. Set
\begin{equation}\label{eq:even-circle}
 K_a(\xi)=\exp[-\Lambda(\xi_3^2+\xi_4^2+\xi_5^2)a(\xi)],
 \qquad \Lambda\operatorname{min} a>3/2.
\end{equation}
Put $p(\theta)=(\cos\theta,\sin\theta,0,0,0)$,
$A(\theta)=a(p(\theta))$ and
$\mathcal N=\{(p(\theta),-p(\theta)):\theta\in\mathbb R/2\pi\mathbb Z\}$.
Here $K_a=1$, $\nabla K_a=0$ at both centers and the Green gradients
vanish. Write $p=p(\theta)$ and decompose $u,v\in p^\perp$ into
components along $T=p'(\theta)$ and perpendicular to the circle.
By \eqref{eq:antipodal-Green-quadratic},
\[
 \begin{aligned}
 D^2\mathcal F_2[(u,v),(u,v)]
  &=-2\Lambda A(|u_\perp|^2+|v_\perp|^2)\\
  &\quad+\tfrac32\big((u_T+v_T)^2+|u_\perp+v_\perp|^2\big).
 \end{aligned}
\]
The kernel is spanned by $(T,-T)$. The normal eigenvalues are $3$,
$-2\Lambda A$ and $3-2\Lambda A$, with multiplicities $1,3,3$.
Thus $\mathcal N$ is Morse--Bott and
$\operatorname{ind}(-D^2_\nu\mathcal F_2)=1$.
The single-center trace is $6-6\Lambda A$. Since
$\lambda_1=\lambda_2=1$, $\mathcal C_{2,2}=3$ and $\mathcal G_2$ is
constant on $\mathcal N$, we get
\begin{equation}\label{eq:circle-profile-general}
 \Theta_2=M_2(30-24\Lambda A)<0,\qquad
 \mathcal P_{2,2}=C+\tfrac32\log(24\Lambda A-30).
\end{equation}
On the quotient $\theta\in\mathbb R/\pi\mathbb Z$, each simple critical
point $\theta_j$ of $A$ gives a locally unique nondegenerate branch
$\phi_{\delta,j}$ for small $\delta<0$ by Theorem~\ref{thm:morse-bott}.
Its Morse index is two at a minimum and three at a maximum.
The additive constant in \eqref{eq:MB-global-stationary-energy} is
the same on the whole circle. Hence
\begin{equation}\label{eq:gap-between-branches}
 \lim_{\delta\uparrow0}
 \frac{\mathcal J_{2M_2+\delta,K_a}(\phi_{\delta,i})
       -\mathcal J_{2M_2+\delta,K_a}(\phi_{\delta,j})}{|\delta|}
 =\frac32\log\frac{24\Lambda A(\theta_i)-30}
                     {24\Lambda A(\theta_j)-30}.
\end{equation}
Since $K_a$-preserving isometries leave the energy unchanged,
distinct critical values give inequivalent solutions at the same mass.

\begin{corollary}\label{cor:circle-MB-selection}
Let $k\ge1$ be an integer, $0<\varepsilon<1$ and
$\Lambda(1-\varepsilon)>3/2$. In \eqref{eq:even-circle} take
\[
 a_k(\xi)=1+\varepsilon\operatorname{Re}(\xi_1+\mathrm i\xi_2)^{2k},
 \qquad K_{\Lambda,\varepsilon,k}=K_{a_k}.
\]
For all small $\delta<0$ there are exactly $2k$ two-bubble solutions
modulo permutations in the fixed neighborhood of
Corollary~\ref{cor:fixed-tube-count}. Their limiting pairs are
$\{p(\theta_j),-p(\theta_j)\}$, $\theta_j=j\pi/(2k)$, $0\le j<2k$,
and their scales satisfy
\[
 t_{j,\rho}^2=\frac{3|\delta|}
 {48\pi^2(24\Lambda[1+(-1)^j\varepsilon]-30)}+o(|\delta|).
\]
There are two isometry classes, of index three for even $j$ and
index two for odd $j$.
\end{corollary}

\begin{proof}
$A=1+\varepsilon\cos(2k\theta)$ has $4k$ critical points on the
ordered circle, with $A''(\theta_j)=-4k^2\varepsilon(-1)^j$.
On the quotient there are $2k$ simple critical points.
Apply \eqref{eq:circle-profile-general} and
Corollary~\ref{cor:fixed-tube-count}.
Rotation through $\pi/k$ preserves $K_{a_k}$. By local uniqueness it
maps branch $j$ to $j+2$ modulo $2k$. The two orbits have different
indices. The shifted Morse polynomial is $k(1+z)$, with $R(z)=k-1$
in \eqref{eq:MB-Morse-polynomial}.
\end{proof}

\begin{corollary}\label{cor:finite-geometric}
Fix an integer $k\ge1$, $0<\varepsilon<1$ and $\Lambda(1-\varepsilon)>3/2$.
For some positive analytic coefficients arbitrarily close to
$K_{\Lambda,\varepsilon,k}$ in $C^8$, the neighborhood of
Corollary~\ref{cor:fixed-tube-count} contains exactly $2k$ solutions
modulo permutations for all small $\delta<0$. Their energies are distinct.
Exactly $k$ have index two and $k$ have index three.
\end{corollary}

\begin{proof}
Write $z=\xi_1+\mathrm i\xi_2$, $\beta=\pi/(4k)$ and choose
\[
 a_h=1+\varepsilon\operatorname{Re}z^{2k}
            +h\operatorname{Re}(e^{-\mathrm i\beta}z^2).
\]
Fix $0<|h|$ small so that $\Lambda(1-\varepsilon-|h|)>3/2$.
On the quotient circle the restriction is
$A_h(\theta)=1+\varepsilon\cos(2k\theta)+h\cos(2\theta-\beta)$.
At $h=0$ the $2k$ critical points $\theta_j=j\pi/(2k)$ are simple,
$0\le j<2k$. Each continues uniquely as $\theta_j(h)$.
Outside small disjoint neighborhoods of these points, $|A_0'|$
is bounded below by a positive constant. Thus $A_h$ has no other
critical points for small $h$. At the continued points,
\[
 \left.\frac{d}{dh}A_h(\theta_j(h))\right|_{h=0}
 =\cos(j\pi/k-\beta).
\]
Equality of two cosines gives either $j-\ell\in2k\mathbb Z$
or $j+\ell=2kn+1/2$ for an integer $n$. Only $j=\ell$ is possible.
Thus the critical values within each parity class separate. The two
classes have distinct values at $h=0$. Apply
\eqref{eq:gap-between-branches} and Corollary~\ref{cor:fixed-tube-count}
to $K_{a_h}$.
\end{proof}

\subsection{Growth of the number of geometric classes}

Let $m=\alpha=2$, $M=48\pi^2$, $\rho=2M-d$ and $L=\log(1/d)$.
Fix $0<\varepsilon<1$ and $\Lambda(1-\varepsilon)>3/2$.
In \eqref{eq:even-circle} put
\begin{equation}\label{eq:phase-weight}
 a(\xi)=1+\varepsilon g(\xi_2^2),\qquad
 g(s)=\begin{cases}
 e^{-1/s}\sin\Phi(1/s),&s>0,\\
 0,&s\le0 .
 \end{cases}
\end{equation}
Let $\Phi$ be smooth on $(0,\infty)$, with $\Phi(x)\to\infty$ and
$\Phi'(x)>0$ for large $x$. Assume, as $x\to\infty$,
\begin{equation}\label{eq:phase-class}
 \log(1+|\Phi^{(j)}(x)|)=o(x)\quad(j\ge1),\qquad
 \frac1{\Phi'(x)}\to\sigma\in[0,\infty),\qquad
 \frac{\Phi''(x)}{\Phi'(x)^3}\to0 .
\end{equation}

\begin{theorem}\label{thm:fixed-geometric}
Let $K_a$ be given by \eqref{eq:even-circle} and \eqref{eq:phase-weight},
with $\Phi$ satisfying \eqref{eq:phase-class}. There are $C_0,C,d_*>0$
such that, for $0<d<d_*$, equation \eqref{eq:intro-normalized} admits
a family of nondegenerate two-bubble solutions with distinct energies.
For $k=2,3$ the number of solutions of index $k$ in this family is at least
\[
 \frac{\Phi(L+\log L-C_0)}{2\pi}-C .
\]
Three choices of phase give the bounds
\[
 \begin{array}{ll}
 (L+\log L)/(2\pi)-C, &\Phi(x)=x,\\
 \exp(L^\beta)/(2\pi)-C, &\Phi(x)=\exp(x^\beta),\quad 0<\beta<1,\\
 \exp(L/\log(e+L))/(2\pi)-C, &\Phi(x)=\exp(x/\log(e+x)).
 \end{array}
\]
For the last weight the lower bound eventually exceeds
$\exp(L^\beta)$ for every fixed $0<\beta<1$.
\end{theorem}

\begin{proof}
Write $x=1/s$. Each derivative of $g$ on $s>0$ is a sum of products of
$e^{-x}$, powers of $x$, bounded trigonometric factors and finitely
many derivatives of $\Phi$. By \eqref{eq:phase-class} it is
$O(e^{-x/2})$ near $s=0$. Thus $g$ is smooth and flat at zero.
In particular $a$ is smooth, even and bounded below by $1-\varepsilon$.

\emph{The energy on the circle.}
Write $\boldsymbol p(\theta)=(p(\theta),-p(\theta))$ and
$D(\theta)=24\Lambda A(\theta)-30>0$. Put $t^2=dq$ and fix a
compact interval in $(0,\infty)$ containing all
$q_0(\theta)=3/(M D(\theta))$ in its interior.
Central inversion followed by interchange fixes $\boldsymbol p(\theta)$ and
reverses the relative scale. Its differential on center pairs is
$(u,v)\mapsto(-v,-u)$. The last three coordinates admit the full
$O(3)$ action. The joint fixed subspace of the center variables is
$\operatorname{span}\{(T,-T)\}$. Equivariance and uniqueness in
Proposition~\ref{prop:solve-relative-scales} and
\eqref{eq:morse-bott-normal-solution} give $\boldsymbol\tau=0$ and
zero normal displacement.

Set $J_d(q,\theta)=\widehat{\mathcal J}_{2,2M-d}(t,\boldsymbol p(\theta))$.
On the circle $\nabla\mathcal F_2=0$, so $U=0$ in
\eqref{eq:affine-profile-chart}. Since $\boldsymbol\tau=0$ and
$\gamma=16\pi^2/(L-\log q)$, the bounds of Section~3.5 apply with
\[
 E=B=d+t^2\asymp d,\qquad
 \frac{d+t^2}{\gamma^2}=O(dL^2)=o(1),\qquad B_0=d+\gamma E=O(d).
\]
At fixed $d$, $\partial_q=(2q)^{-1}\partial_{\log t}$. Hence the
two rows of \eqref{eq:two-increments}, restricted to $(q,\theta)$, give
\[
 \|R_Y\|_{C^2}\le CE^2\le Cd^2,\qquad
 \|R_c\|_{C^2}\le C B_0^2/\gamma\le Cd^2L .
\]
Consequently
\[
 J_d=\mathcal J_{2M-d,K_a}(W_{t,0,\boldsymbol p(\theta)})
       +O_{C^2}(d^2 L).
\]
In \eqref{eq:all-alpha-denominator}, $\mathcal D_2$ is constant on
the circle. Hence
$\log\mathcal B_2(K_a e^W,K_a e^W)=C-6\log t+O_{C^2}(t^2)$.
Adding $d/2$ times this expression to
\eqref{eq:sharp-uncorrected-endpoint} and using
\eqref{eq:circle-profile-general} gives
\[
 \frac{J_d(q,\theta)-C_d}{d}
 =-\tfrac32\log q+\tfrac M2 D(\theta)q+O_{C^2}(dL).
\]
The leading term has its minimum at $q_0$ and second derivative
$3/(2q^2)$ in $q$. Strict convexity and opposite endpoint signs of
$J_{d,q}$ give a unique stationary scale $q_d$. Implicit differentiation
gives $q_d=q_0+O_{C^1}(dL)$.
Put $H_{-d}(\theta)=J_d(q_d(\theta),\theta)$. At $q=q_d$,
\[
 H_{-d}'=J_{d,\theta},\qquad
 H_{-d}''=J_{d,\theta\theta}-J_{d,\theta q}^2/J_{d,qq}.
\]
Here $J_{d,qq}/d\ge c>0$. Substitution of $q_d=q_0+O(dL)$ in
these identities and a change of the constant $C_d$ give
\begin{equation}\label{eq:circle-uniform-rate}
 E_d=\frac{H_{-d}-C_d}{d}-\tfrac32\log D,\qquad
 \|E_d\|_{C^2}\le CdL .
\end{equation}

\emph{The angular error.}
Reflection in $\xi_2=0$ and uniqueness of the stationary graph
give $E_d'(0)=0$. By \eqref{eq:circle-uniform-rate},
$|E_d'(\theta)|\le CdL|\theta|$.
For $x\ge2$ set
\[
 \theta(x)=\operatorname{arcsin}(x^{-1/2}),\quad
 R_d(x)=E_d(\theta(x)),\quad
 F(v)=\tfrac32\log\big(24\Lambda(1+\varepsilon v)-30\big).
\]
Then $F'$ has a positive lower bound on $[-1,1]$ and
\begin{equation}\label{eq:angular-x}
 \frac{H_{-d}(\theta(x))-C_d}{d}=F(e^{-x}\sin\Phi(x))+R_d(x),
 \qquad |R_d'|+x|R_d''|\le CdLx^{-2}.
\end{equation}
Indeed $|\theta^{(j)}(x)|\le C x^{-1/2-j}$ for $0\le j\le2$.
Take $X=L+\log L-C_0$. Since $e^x/x^2$ is increasing for $x\ge2$,
\[
 \sup_{2\le x\le X}e^x(|R_d'|+|R_d''|)
 \le CdL e^X/X^2\le C e^{-C_0}.
\]

\emph{Critical points.}
On $[x_0,X]$, $x_0$ large, set $y=\Phi(x)$ and denote the inverse
by $x=x(y)$. Put $r=e^{-x(y)}$ and $U_d(y)=F(r\sin y)+R_d(x(y))$.
By \eqref{eq:phase-class}, $x'\to\sigma$ and $x''\to0$.
With $P_\sigma(y)=\cos y-\sigma\sin y$ and $F'$ evaluated at $r\sin y$,
\[
 \begin{aligned}
 r^{-1}U_d'&=F'P_\sigma(y)+O(\eta),\\
 r^{-1}U_d''&=F'(P_\sigma'(y)-\sigma P_\sigma(y))+O(\eta),\\
 \eta&=e^{-C_0}+e^{-x_0}+
       \sup_{y\ge\Phi(x_0)}(|x'(y)-\sigma|+|x''(y)|).
 \end{aligned}
\]
In fact $(r\sin y)'=r(\cos y-x'\sin y)$ and the term with
$F''$ costs $O(r^2)$ before division. Let $y_0\in(0,\pi/2]$
satisfy $P_\sigma(y_0)=0$. On
\[
 I_j=[y_0+j\pi-r_*,y_0+j\pi+r_*]
\]
choose $r_*>0$ small, independent of $j$, so that
$(-1)^j\sin y\ge c>0$ and
$(-1)^{j+1}(P_\sigma'-\sigma P_\sigma)\ge c$. The endpoint values of $P_\sigma$
have opposite signs and absolute values bounded below.
Choose $x_0,C_0$ large and then $d$ small.
Each $I_j\subset[\Phi(x_0),\Phi(X)]$ contains exactly one critical
point, a strict nondegenerate maximum for even $j$ and a strict
nondegenerate minimum for odd $j$.

\emph{Separation of the critical values.}
For fixed $w$ with $c\le |w|\le1$,
\[
 \partial_x\big(F(e^{-x}w)+R_d(x)\big)
     =-e^{-x}w F'(e^{-x}w)+R_d'(x).
\]
Its sign is that of $-w$ and its absolute value is at least $c_1 e^{-x}$.
For $i<j$ of the same parity compare $y\in I_i$ with
$y+(j-i)\pi\in I_j$. The sine is unchanged and $x(y)$ increases.
The maxima strictly decrease and the minima strictly increase.
For opposite parities let $x_i,x_j$ denote the corresponding points
in the $x$ coordinate. The two $F$ values differ by at least
$c_2(e^{-x_i}+e^{-x_j})$, whereas
\[
 |R_d(x_i)-R_d(x_j)|\le C e^{-C_0}|e^{-x_i}-e^{-x_j}|.
\]
Increasing $C_0$ if needed separates all critical values.

Each critical point lifts to a solution by
Lemma~\ref{lem:critical-equivalence}. The relative and common scale
blocks are positive. The normal center block has one negative
eigenvalue. Proposition~\ref{prop:normal-index} contributes another.
By Lemma~\ref{lem:exact-Hessian-splitting} the last sign is that of
the exact angular Schur complement
$H_{-d}''=d\,U_d''(dy/d\theta)^2$ at the critical point.
Thus the indices are two at minima and three at maxima.
Distinct energies separate these solutions modulo isometries
preserving $K_a$. Intervals of each parity have centers spaced by
$2\pi$, so $[\Phi(x_0),\Phi(X)]$ contains at least
$\Phi(X)/(2\pi)-C$ complete intervals of each parity.

For $\Phi(x)=x$ one has $\sigma=1$. For the other two phases write
$\Phi=e^p$. All positive derivatives of $p$ are bounded for large
$x$, $p=o(x)$ and $p'\ge c/x$ there. In both cases $p/\log x\to\infty$.
Thus $|\Phi^{(j)}|\le C_j e^p$,
$1/\Phi'\le Cxe^{-p}$ and $|\Phi''|/(\Phi')^3\le Cx^3e^{-2p}$.
Use $X\ge L$ for large $L$ and $L^\beta=o(L/\log(e+L))$.
\end{proof}

\begin{theorem}\label{thm:prescribed-growth}
Let $N:(0,1)\to\{1,2,\ldots\}$ satisfy
$\log N(d)=o(\log(1/d))$ as $d\downarrow0$.
Fix $\Lambda>3/2$. One can choose a smooth positive weight $K=K_a$
of the form \eqref{eq:even-circle} with \eqref{eq:phase-weight},
depending on $N$ but independent of $d$, and a constant $d_*>0$
such that for every $0<d<d_*$ the equation at $\rho=96\pi^2-d$
admits a family of $2N(d)$ geometrically inequivalent nondegenerate
two-bubble solutions. In this family $N(d)$ have index two and $N(d)$
have index three. Each has equal scales and centers
$\pm p(\theta)\to\pm e_1$. Uniformly in this family,
\[
 \theta=L^{-1/2}+O(L^{-3/2}),\qquad
 \frac{t^2}{d}=\frac{3}{M(24\Lambda-30)}+O(dL).
\]
For any distinct members $\phi_i,\phi_j$,
\begin{equation}\label{eq:cluster-separation}
 \frac{cd^2}{N(d)}
 \le|\mathcal J_{\rho,K}(\phi_i)-\mathcal J_{\rho,K}(\phi_j)|
 \le Cd^2,\qquad
 \|\phi_i-\phi_j\|_P^2=(12M+o(1))L .
\end{equation}
The constants $c,C,d_*$ depend only on $N$ and the chosen weight.
One may choose $K$ arbitrarily close in $C^\infty$ to
$\exp[-\Lambda(\xi_3^2+\xi_4^2+\xi_5^2)]$.
\end{theorem}

\begin{proof}
Put $h(x)=\log N(e^{-x})$. For $t$ large let
$b(t)=\sup_{u\ge t} h(u)/u$. This is finite, nonincreasing and
tends to zero. Extend it to the left by a constant. Take
$\chi\ge0$ smooth, supported in a compact subset of $(0,1)$, with
integral one. Set
\[
 b_1(t)=\int_0^1\chi(v)b(t-v)\,dv,\qquad
 p(x)=\sqrt x+2\int_1^x b_1(t)\,dt,\qquad \Phi(x)=e^{p(x)} .
\]
Then $b_1\ge b$, $b_1(t)\to0$, and all derivatives of $b_1$ are bounded
by differentiation of the kernel. In particular $p=o(x)$,
$p'\ge1/(2\sqrt x)$ and for large $x$
\[
 p(x)\ge\sqrt x+2(x-1)b(x)\ge\sqrt x+h(x).
\]
The derivative bounds at the end of the preceding proof give
\eqref{eq:phase-class} with $\sigma=0$. Choose $\varepsilon>0$
small in \eqref{eq:phase-weight}. As $\varepsilon\downarrow0$ the
resulting weights converge in $C^\infty$ to the stated coefficient.
Fix one such $\varepsilon$ before varying $d$.

Let $n=N(d)$. In Theorem~\ref{thm:fixed-geometric} restrict $x$
to $[L,L+1]\subset[x_0,X]$. Divide $[L,L+1]$ into $2n$ equal parts.
Denote the middle half of the $k$th part by $J_k$. Since
$|J_k|=1/(4n)$ and $\Phi'=\Phi p'$, the length of $\Phi(J_k)$ is at least
\[
 \frac{\Phi(L)}{8n\sqrt{L+1}}\ge\frac{e^{\sqrt L}}{8\sqrt{L+1}}.
\]
For small $d$ each $\Phi(J_k)$ contains a complete $I_j$ of each
parity. Select a minimum for odd $k$ and a maximum for even $k$.
Write $\mathcal E_k$ for the energy of the resulting solution.
The angular estimate follows from $\theta(x)=\operatorname{arcsin}(x^{-1/2})$.
Since $D(\theta)=24\Lambda-30+O(d)$, the estimate for $q_d$ gives
the scale formula.

On $[L,L+1]$ we have $d/e\le e^{-x}\le d$ and $|R_d'|\le Cd/L$.
At a selected maximum $\sin y\ge c$, and at a selected minimum
$\sin y\le-c$. By \eqref{eq:angular-x} and $F'\ge c_1>0$,
\[
 cd^2\le \mathcal E_{2i}-\mathcal E_{2j-1}\le Cd^2
 \qquad(1\le i,j\le n).
\]
For $k<l$ of the same parity, translate the selected phase interval
in $\Phi(J_k)$ onto that in $\Phi(J_l)$ by a multiple of $2\pi$.
The sine $w$ is unchanged. The corresponding $x$ coordinates satisfy
\[
 \frac{2(l-k)-1}{4n}\le x_l-x_k\le\frac{2(l-k)+1}{4n}.
\]
At fixed $w$ with $c\le|w|\le1$, the derivative of $F(e^{-x}w)$
has sign $-w/|w|$ and absolute value comparable to $d$. Hence
\[
 \begin{aligned}
 d|F(e^{-x_l}w)-F(e^{-x_k}w)|&\asymp d^2(l-k)/n,\\
 d|R_d(x_l)-R_d(x_k)|&\le Cd^2(l-k)/(nL).
 \end{aligned}
\]
These bounds hold pointwise under the translation. In particular,
for $l=k+2$ the error is $O(d^2/(nL))$, uniformly in $n$.
The full difference has constant sign and absolute value comparable
to $d^2(l-k)/n$ throughout the phase interval. Taking the maxima
or the minima preserves these pointwise bounds. Thus
\begin{equation}\label{eq:ordered-phase-gaps}
 cd^2\frac{l-k}{n}\le|\mathcal E_l-\mathcal E_k|
                    \le Cd^2\frac{l-k}{n}.
\end{equation}
The odd energies increase and the even energies decrease.
Together with the gap between the two groups, this gives the
energy bounds in \eqref{eq:cluster-separation}.

The intervals $J_k$ are separated by at least $1/(4n)$.
Since $|\theta'(x)|\asymp L^{-3/2}$, centers of distinct solutions
are separated by at least $r_d=c/(nL^{3/2})$. Thus
$\log(1/r_d)=o(L)$ and $\sqrt d/r_d\to0$.
For two such centers $\xi,\eta$ and
$s,s'\asymp\sqrt d$ we have
\[
 |(p_{s,\xi},p_{s',\eta})_P|
 \le C(1+\log(1/r_d))+CL(s'/r_d)^4=o(L).
\]
Indeed, off $B_{r_d/2}(\xi)$ the first bubble is bounded by
$C(1+\log(1/r_d))$ by its explicit logarithm. On this ball it is
$O(L)$ and the source at $\eta$ has mass $O((s'/r_d)^4)$.
Use \eqref{eq:bubble-P-equation} and the zero mean.
The same estimate holds for the two different centers of one member.
By \eqref{eq:mean-asymptotic},
$\|p_{s,\xi}\|_P^2=-2M\overline m_{s,\xi}=3ML+O(1)$.
The corrections are uniformly $O(d\sqrt L)$ in $H^2$ by
\eqref{eq:psi-refined-estimate}. Expanding the squared distance
gives \eqref{eq:cluster-separation}.
\end{proof}

\begin{corollary}\label{cor:energy-gaps}
Let $n=N(d)$ and order the energies of the family selected in
Theorem~\ref{thm:prescribed-growth} as $E_1<\cdots<E_{2n}$. Then
\[
 E_{2n}-E_1\asymp d^2,\qquad
 \operatorname*{min}_{1\le j<2n}(E_{j+1}-E_j)\asymp\frac{d^2}{n}.
\]
More precisely, the first $n$ solutions have index two, the last
$n$ have index three, and
\[
 E_{n+1}-E_n\asymp d^2,\qquad
 E_{j+1}-E_j\asymp d^2/n\quad(1\le j<2n,\ j\ne n).
\]
\end{corollary}

\begin{proof}
The ordering proved above is
\[
 E_j=\mathcal E_{2j-1},\qquad E_{n+j}=\mathcal E_{2(n+1-j)}
 \qquad(1\le j\le n).
\]
Every even energy exceeds every odd energy by an amount comparable
to $d^2$. This gives the span and the middle gap. The other gaps
follow from \eqref{eq:ordered-phase-gaps} with $l-k=2$.
For $n=1$ the middle gap is the span.
\end{proof}

\begin{remark}
For each fixed phase in \eqref{eq:phase-class}, integration of the
bound on $\Phi'$ gives $\log\Phi(x)=o(x)$. This limits the count
from the phase intervals alone. The gaps in Corollary~\ref{cor:energy-gaps}
refer to the selected solutions. Other critical values may lie
between their energies.
\end{remark}

\appendix

\section{The fourth-order term at the poles}\label{app:b-estimates}

\begin{lemma}\label{lem:pole-fourth-order}
Let $\alpha=m=2$, $M=M_2$, $K=e^{\Lambda\xi_5^2}$, and
$\boldsymbol p=(e_5,-e_5)$. Put $D=t\partial_t$, $L=\log(1/t)$.
Fix $C_0>0$ and a compact interval $I\subset\mathbb R$.
After solving the normal and relative scale equations, we have,
uniformly for $\Lambda\in I$ and $|\delta|\le C_0t^2$,
\begin{align}
 \widehat{\mathcal J}_{2,2M+\delta}(t,\boldsymbol p)
 &=C_{\Lambda,\delta}+3\delta\log t-M(15-16\Lambda)t^2\notag\\
 &\quad-24M(6-8\Lambda+8\Lambda^2)t^4L+R_\Lambda(t,\delta),
 \label{eq:pole-fourth-energy}\\
 \sum_{j=0}^2|D^j R_\Lambda(t,\delta)|
 &\le C\big(t^4+|\delta|t^2+\delta^2L\big).\notag
\end{align}
We hold $\delta$ and $\Lambda$ fixed when differentiating.
\end{lemma}

\begin{proof}
Put $u=t^2$ and $m_\pm=m_{t,\pm e_5}$, with common mean
$\overline m$. In stereographic coordinates the normalized measure is
$d\mu(z)=6\pi^{-2}(1+|z|^2)^{-4}\,dz$. On the northern hemisphere,
$r=|x|\le1$ and \eqref{eq:m-stereo} gives
\[
 m_+=3\log\frac{t(1+r^2)}{u+r^2},\qquad
 m_-=3\log\frac{t(1+r^2)}{1+ur^2}.
\]
Let $f=Ke^{m_++m_-}$ and $J_+=e^{q_2m_+}$. From
$\int m_+P_4m_+=-2M\overline m$ and \eqref{eq:bubble-P-equation},
\[
 \mathcal J_{2M,K}(W)
 =M\left(\overline m+\frac1{|\mathbb S^4|}
                \int_{\mathbb S^4}m_-J_+\,d\xi
                   -\log\mathcal B_2(f,f)\right).
\]
Let $A(y)=\int\log(1+y|z|^2)\,d\mu(z)$. Inversion $r\mapsto1/r$ preserves
$\mu$. The substitution $r=t|z|$ in the $J_+$ average gives
\[
 \overline m=3\log t+C-3A(u),\qquad
 \frac1{|\mathbb S^4|}\int m_-J_+\,d\xi
       =3\log t+3A(u)-3A(u^2).
\]
The terms in $A(u)$ cancel. Since $\int |z|^2\,d\mu=2$,
$D^j A(u^2)=O(t^4)$ for $0\le j\le2$. All subsequent remainders
satisfy the stated bounds also after one or two $D$ derivatives.

Set $K_{\rm p}=e^\Lambda$ and define, for $r\le1$,
\[
 h_u(r)=\frac{(1+r^2)^3}{(1+ur^2)^3}
         \exp\!\left(-\frac{4\Lambda r^2}{(1+r^2)^2}\right),\qquad
 a_1=3-4\Lambda,\quad a_2=3-4\Lambda+8\Lambda^2.
\]
On the northern hemisphere $Ke^{m_-}=K_{\rm p}t^3h_u(r)$.
Taylor expansion in $u$ and $r^2$ gives
\[
 h_u(r)=1+a_1r^2+a_2r^4+O(ur^2+r^6).
\]
The remainder has the form $ur^2 B_1(u,r^2,\Lambda)+r^6 B_2(r^2,\Lambda)$
with uniformly bounded $C^2$ coefficients. Thus the bound persists
under $(2u\partial_u+r\partial_r)^j$, $j\le2$.

Write $B_{ij}$ for the contribution to $\mathcal B_2(f,f)$ from
hemispheres $i,j\in\{+,-\}$, with $+$ denoting north. By reflection,
\[
 \mathcal B_2(f,f)=2(B_{++}+B_{+-}),\qquad B_{--}=B_{++}.
\]
Put $R_0=1/t$. Both marginals of the self-pair law $\nu$ in
Proposition~\ref{prop:endpoint-ansatz-energy} equal $\mu$. Hence
\[
 \frac{B_{++}}{K_{\rm p}^2 t^6 B_2^0}
 =\int_{|z|,|w|\le R_0} h_u(t|z|)h_u(t|w|)\,d\nu
 =1+4a_1u+24a_2u^2L+O(u^2).
\]
Indeed $\mu(|z|>R_0)=O(R_0^{-4})$. The second moment of $\mu$ is $2$ with
tail $O(R_0^{-2})$. The truncated fourth and sixth moments are
$12\log R_0+O(1)$ and $O(R_0^2)$, respectively. The mean-value
property gives the angular average $\max(|z|,|w|)^{-2}$ of
$|z-w|^{-2}$. In particular $\int |z|^2|w|^2\,d\nu<\infty$ since
the region $1<|w|<|z|$ contributes at most
$C\int_1^\infty r^{-3}(1+\log r)\,dr$.
For $k=0,2,4$, the part with $|z|<R_0<|w|$ in the $k$th moment
of $z$ is bounded by
\[
 C R_0^{-4}\int_0^{R_0}r^{3+k}(1+r^2)^{-3}\,dr .
\]
After multiplication by $t^k$ this error is $O(u^2)$.
Since $D R_0=-R_0$, the density $12r^3(1+r^2)^{-4}\,dr$ gives
$O(R_0^{k-4})$ for the first two derivatives of each truncated
marginal moment, $k=0,2,4,6$. On $0<s<r<R_0$ the joint radial density
is proportional to
\[
 r(1+r^2)^{-3}s^3(1+s^2)^{-3}\,dr\,ds .
\]
After subtracting $1+a_1u(r^2+s^2)+a_2u^2(r^4+s^4)$, the integrand
and its first two $D$ derivatives are bounded by
$C[u^2(r^2+r^2s^2)+u^3r^6]$. The same bounds hold with one
$r\partial_r$ in place of $D$. The boundary terms at $r=R_0$ are
therefore $O(u^2)$, since $uR_0^2=1$ and
$\int_0^\infty s^3(1+s^2)^{-3}ds<\infty$. The corner $s=r=R_0$
contributes $O(R_0^{-6})$.

For a north--south pair at radii $r,s\le1$ in the two charts,
the spherical mean of $|\omega-rs\omega'|^{-2}$ equals one.
Hence the angular mean of the chordal kernel is $(1+r^2)(1+s^2)/4$.
With $d\zeta(z)=2\pi^{-2}(1+|z|^2)^{-3}\,dz$ we get
\[
 B_{+-}=\tfrac14
 \left[K_{\rm p} I_2 t^4\int_{|z|\le R_0}h_u(t|z|)\,d\zeta(z)\right]^2 .
\]
Here $\zeta$ has unit mass, tail $O(R_0^{-2})$, and truncated second
moment $4\log R_0+O(1)$. Its truncated fourth moment is $O(R_0^2)$.
Thus the integral is $1+4a_1 uL+O(u)$. The boundary terms from
$DR_0=-R_0$ are $O(u)$ by the radial density
$4r^3(1+r^2)^{-3}$. Since $I_2^2/(4B_2^0)=3$, we get
\[
 \frac{\mathcal B_2(f,f)}{2K_{\rm p}^2t^6 B_2^0}
 =1+(4a_1+3)u+24(a_1+a_2)u^2 L+O(u^2).
\]
Here $4a_1+3=15-16\Lambda$ and $a_1+a_2=6-8\Lambda+8\Lambda^2$.
Taking the logarithm yields \eqref{eq:pole-fourth-energy} for $W$
at $\delta=0$. For general $\delta$ the extra term is
\[
 -\tfrac{\delta}{2}\log\mathcal B_2(Ke^W,Ke^W)
 =C'_{\Lambda,\delta}+3\delta\log t+O(|\delta|u).
\]
At the poles reflection and uniqueness give $\boldsymbol\tau=0$.
Since $\nabla\mathcal F_2=0$, the first spatial correction $U$ vanishes.
Hence $I(p,0,0)=\mathcal J_{2M+\delta,K}(W)$.
In Lemma~\ref{lem:partial-common-source} we have $E=u+|\delta|$,
$B_0=|\delta|+\gamma E$. At fixed $\delta$, \eqref{eq:two-increments} gives
\[
 \sum_{j=0}^2\big(|D^j R_Y|+|D^j R_c|\big)
 \le C(E^2+B_0^2/\gamma)
 \le C(u^2+\delta^2 L).
\]
Adding these increments proves \eqref{eq:pole-fourth-energy} uniformly on $I$.
\end{proof}

\section{Spectral gluing and the normal inertia}\label{app:b-spectrum}

Fix a compact set $D\subset\mathcal C_m(d_0)$.
On $\mathcal K^\perp$ let $g_{i,t}$ represent the cutoff average,
\[
 (g_{i,t},v)_P=c_i(v)=M_\alpha^{-1}\int\chi_i v\,d\sigma_i .
\]
Set
\[
 C_{ji}=c_j(g_{i,t})=(g_{j,t},g_{i,t})_P,\qquad
 \eta_{i,t}=\sum_j g_{j,t}(C^{-1})_{ji}.
\]
The matrix $C(t)$ is invertible for small $t$, as shown below. For
$\mathcal Z_t=\{\omega\in\mathcal K^\perp:c_j(\omega)=0,\ 1\le j\le m\}$,
\[
 c_j(\eta_{i,t})=\delta_{ij},\qquad
 (\eta_{i,t},\omega)_P=0\quad(\omega\in\mathcal Z_t).
\]
Thus $V_t(\boldsymbol c)=\sum_i c_i\eta_{i,t}$ uniquely minimizes
the Paneitz energy in $\mathcal K^\perp$ at fixed averages $\boldsymbol c$.

\begin{proposition}\label{prop:appendix-spectral-gluing}
Fix $T<\infty$. For $\boldsymbol\xi\in D$,
$|\boldsymbol\tau|\le T$ and $0<t<t_D(T)$, we have
\begin{align}
 D^a\left[
 \int_{\mathbb S^4}\eta_{i,t}P_4^{\mathbb S^4}\eta_{j,t}
 -\gamma(t)\delta_{ij}\right]
 &=O_D(|\log t|^{-2}),\qquad 0\leq|a|\leq2,
 \label{eq:appendix-capacity-matrix}\\
 \gamma(t)&=\frac{8\pi^2}{|\log t|}.
 \notag
\end{align}
Here $D^a$ denotes parameter differentiation in the moving core
coordinates. Every $v\in\mathcal K^\perp$ has the exact decomposition
\begin{equation}\label{eq:appendix-exact-decomposition}
 v=V_t(\boldsymbol c^{\rm rel})+v^{\rm com}+v^+,
 \qquad
 \boldsymbol c^{\rm rel}\in E_m,
 \qquad
 v^{\rm com}=V_t(\overline c(1,\ldots,1)),
\end{equation}
where all core averages of $v^+$ vanish. Moreover,
\begin{equation}\label{eq:appendix-decomposition-norm}
 C_D^{-1}\|v\|_{H^2}^2
 \leq\gamma(t)|\boldsymbol c^{\rm rel}|^2
 +\|v^{\rm com}\|_{H^2}^2+\|v^+\|_{H^2}^2
 \leq C_D\|v\|_{H^2}^2.
\end{equation}

Assume in addition $|\delta|+|\boldsymbol\tau|\le\varepsilon_D\gamma(t)$
with $\varepsilon_D>0$ small. The normal Hessian at $W$ satisfies
\begin{align}
 \mathcal Q_t(V_t(\boldsymbol c^{\rm rel}),V_t(\boldsymbol c^{\rm rel}))
 &=\left(-2M_\alpha+\gamma(t)
 +O_D\left(\gamma(t)^2+t^\alpha+|\delta|+|\boldsymbol\tau|\right)\right)
 |\boldsymbol c^{\rm rel}|^2,
 \label{eq:appendix-amplitude-form}\\
 \mathcal Q_t(v^{\rm com},v^{\rm com})
 &\geq c_D\|v^{\rm com}\|_{H^2}^2,
 \label{eq:appendix-common-neck-coercivity}\\
 \mathcal Q_t(v^+,v^+)&\geq c_D\|v^+\|_{H^2}^2.
 \label{eq:appendix-positive-core-coercivity}
\end{align}
For $V_e=V_t(e)$, $e\in E_m$, $H_t=V_t(\mathbf1)$ and $\omega\in\mathcal Z_t$,
\begin{equation}\label{eq:normal-mixed-blocks}
 \begin{aligned}
 |\mathcal Q_t(V_e,\omega)|&\le C_D\gamma|e|\|\omega\|_P,\\
 |\mathcal Q_t(H_t,\omega)|&\le C_D\gamma\|\omega\|_P,\qquad
 |\mathcal Q_t(V_e,H_t)|\le C_D\gamma|e| .
 \end{aligned}
\end{equation}
Put $N_t(v)=|\boldsymbol c^{\rm rel}|+\sqrt\gamma\,|\overline c|+\|v^+\|_P$.
The normal form is invertible with
\begin{equation}\label{eq:appendix-uniform-glued-inverse}
 \|v\|_{H^2}
 \leq c_D^{-1}\sup_{0\neq w\in\mathcal K^\perp}
 \frac{|\mathcal Q_t(v,w)|}{\|w\|_{H^2}}.
\end{equation}
For the dual norm $N_t'$ on $(\mathcal K^\perp)^*$ we also have
\begin{equation}\label{eq:normal-split-inverse}
 N_t(v)\le C_D N_t'\big(\mathcal Q_t(v,\cdot)\big).
\end{equation}
The normal Hessian at $W$ has index $m-1$.
\end{proposition}

\begin{proof}
\emph{Capacity.}
Put $p_i=p_{s_i,\xi_i}$. The Green representation gives
\[
 g_{i,t}=M_\alpha^{-1}p_i+R_i-\sum_{j,k}a^i_{j,k}Z_{j,k},\qquad
 R_i(x)=-M_\alpha^{-1}\int G_P(x,y)(1-\chi_i(y))\,d\sigma_i(y).
\]
The omitted density and its first two parameter derivatives are
$O(t^4)$ in each fixed spatial $C^k$ norm. The same holds for $R_i$
by elliptic regularity. The Gram system for $a^i$ has matrix
$q_\alpha G$ from \eqref{eq:kernel-Gram} and right side $c_i(Z_{j,k})$.
On the source cap use \eqref{eq:tangent-harmonics} for the diagonal
terms and the exterior formulas in rotated coordinates for the other modes.
Off this cap the source density is $O(t^4)$ and each foreign mode
has bounded $L^1$ norm through two derivatives. Thus the right side
and the Gram inverse have two bounded derivatives, and
$D^a a^i=O_D(1)$ for $|a|\le2$. Since
\[
 C_{ji}=\frac{(p_j,p_i)_P}{M_\alpha^2}
        -\sum_{\ell,k} a^i_{\ell,k}c_j(Z_{\ell,k})+O_{C^2}(t^4),
\]
the mean formula and \eqref{eq:pair-paneitz} give
\begin{equation*}
 C(t)=\gamma(t)^{-1}I_m+O_D(1),
 \qquad
 D^a\bigl(C(t)-\gamma(t)^{-1}I_m\bigr)=O_D(1)
 \quad(1\leq|a|\leq2).
\end{equation*}
The diagonal coefficient of $|\log t|$ is $2b_\alpha/M_\alpha=1/(8\pi^2)$.
The off-diagonal Green interactions are bounded on $D$. Hence
$(\eta_{i,t},\eta_{j,t})_P=(C(t)^{-1})_{ij}
=\gamma(t)\delta_{ij}+O_D(\gamma(t)^2)$ through two derivatives,
as claimed in \eqref{eq:appendix-capacity-matrix}.

For $x=R_{\xi_i}S(s_i z)\in B_{2r_c}(\xi_i)$, the explicit logarithm gives
\[
 \left|D^a\left(\frac{p_i(x)}{M_\alpha}
                   -\gamma^{-1}\right)\right|
 \le C_D(1+\log(1+|z|^2)),\qquad |a|\le2 .
\]
At fixed $z$, the other profiles and all modes are bounded
through two derivatives. For $|a|\le2$ this gives
\[
 \|\eta_{j,t}\|_\infty\le C_D,\qquad
 \left\|D^a\big(\eta_{j,t}\circ T_i^{-1}-\delta_{ij}\big)
 \right\|_{L^p(T_i(B_{2r_c}(\xi_i)),d\mu)}\le C_{D,p}\gamma
 \quad(1\le p<\infty).
\]
Indeed $\log(1+|z|^2)\le 2|\log t|+C_D$ on the cap.
The same uniform bound holds for the first two moving derivatives.
Away from the centers the Green formula gives $O_D(\gamma)$
for the lifts and these derivatives.

By the Riesz identity and Cauchy--Schwarz,
\begin{equation*}
 |c_i(v)|\leq C_D\gamma(t)^{-1/2}\|v\|_{H^2}.
\end{equation*}
Set $\overline c=m^{-1}\sum_i c_i(v)$,
$c_i^{\rm rel}=c_i(v)-\overline c$, and define $v^+$ by
\eqref{eq:appendix-exact-decomposition}. Its core averages vanish.
The energy orthogonality of the minimizing lifts yields
\begin{equation*}
 \int_{\mathbb S^4}vP_4v
 =\boldsymbol c^T C(t)^{-1}\boldsymbol c
 +\int_{\mathbb S^4}v^+P_4v^+.
\end{equation*}
This identity proves \eqref{eq:appendix-decomposition-norm}, as well as
\begin{equation}\label{eq:appendix-common-lift-size}
 c_D\gamma(t)|\overline c|^2
 \leq\|v^{\rm com}\|_{H^2}^2
 \leq C_D\gamma(t)|\overline c|^2.
\end{equation}
The differentiated Gram matrices and the Riesz representation bound
the decomposition maps in the moving energy norms.

\emph{Diagonal terms.}
Assume $|\delta|+|\boldsymbol\tau|\le\varepsilon_D\gamma$.
Take $\omega\in\mathcal Z_t$ with $\|\omega\|_P=1$ and define $v_i$
as in Lemma~\ref{lem:core-compactness}.
Then $\int\omega\circ T_i^{-1}\,d\mu=O(t^4)$.
Each self mass at $W$ equals $M_\alpha+o(1)$ by
Proposition~\ref{prop:B-multibubble}. After division by their central
values the bounded multipliers converge to one in every finite
$L^p(d\mu)$. The $L^4(d\mu)$ bounds on $v_i$ and the contraction
of $P$ give
\[
 \mathcal Q_t(\omega,\omega)
 =1-M_\alpha\sum_i\int v_i(I+P)v_i\,d\mu+o(1).
\]
Indeed the normalization term is $o(1)$ by the mean condition.
The separated cross terms cost $O(t^\alpha)$ by H\"older's
inequality with $(1+|z|^2)^{\alpha/2}\in L^q(d\mu)$,
$1<q<4/\alpha$. The exterior costs $O(t^4)$.
By \eqref{eq:pullback-gap} the right side is at least $4/5+o(1)$.
This proves \eqref{eq:appendix-positive-core-coercivity}.

For $v=V_t(\boldsymbol c)$, let $X_v$ and $\pi_W$ be as in
\eqref{eq:pair-covariance} and \eqref{eq:centered-pair-test}.
Each self pair has probability $1/m+O(|\boldsymbol\tau|+t^\alpha)$.
On that pair write $X_v=2c_i+e_i$. Then
\[
 \left|\int e_i\,d\pi_{ii}\right|
 \le C(t^4+t\gamma)|\boldsymbol c|,\qquad
 \int e_i^2\,d\pi_{ii}\le C\gamma^2|\boldsymbol c|^2 ,
\]
where $\pi_{ii}$ is the self-pair law normalized to mass one.
Indeed the marginal of $\pi_{ii}$ in the rescaled chart is
$1+O_{L^2}(t)$ relative to $\mu$ by \eqref{eq:raw-multiplier}
and the boundedness of $H_{i,s}$. The cutoff constraint gives
$\int(\widehat v-c_i)\,d\mu=O(t^4)|\boldsymbol c|$.
Combine the $L^2$ estimate on the cap with the uniform bound on
the lifts and the $O(t^4)$ mass outside the cap to get
$\|\widehat v-c_i\|_2\le C\gamma|\boldsymbol c|$ on the whole
rescaled sphere. Hence
\[
 \begin{aligned}
 -\tfrac{\rho}{2}\operatorname{Cov}_{\pi_W}(X_v,X_v)
 &=-2M_\alpha\sum_i c_i^2
  +\frac{2M_\alpha}{m}\left(\sum_i c_i\right)^2\\
 &\quad+O_D(\gamma^2+t^\alpha+|\delta|+|\boldsymbol\tau|)
                      |\boldsymbol c|^2.
 \end{aligned}
\]
Here the nonself terms have probability $O(t^\alpha)$ and
$t\gamma=O(\gamma^2)$. Adding the capacity matrix gives
\eqref{eq:appendix-amplitude-form}.

\emph{Mixed terms.}
For $H_t$ we have $c_i=1$ on every core. The preceding second
moment estimate and the $O(t^\alpha)$ probability of the other
pairs give $\|X_{H_t}-2\|_{L^2(\pi_W)}\le C\gamma$, in agreement
with \eqref{eq:centered-pair-test}. Thus
\[
 \mathcal Q_t(H_t,H_t)=m\gamma+O(\gamma^2).
\]
This and \eqref{eq:appendix-common-lift-size} give
\eqref{eq:appendix-common-neck-coercivity}. Since
$(H_t,\omega)_P=0$ and $(H_t,V_e)_P=O(\gamma^2)|e|$,
Cauchy--Schwarz in \eqref{eq:pair-covariance} gives the second line
of \eqref{eq:normal-mixed-blocks}.

For $\omega\in\mathcal Z_t$ of unit energy norm,
\[
 \|X_\omega\|_{L^2(\pi_{ii})}\le C,\qquad
 \left|\int X_\omega\,d\pi_{ii}\right|\le Ct,\qquad
 \|X_{V_e}-2e_i\|_{L^2(\pi_{ii})}\le C\gamma|e|.
\]
Here we used $\int\widehat\omega\,d\mu=O(t^4)$ and the marginal
estimate above. Hence
$|\int X_{V_e}X_\omega\,d\pi_{ii}|\le C(t+\gamma)|e|$.
For the nonself terms the same weighted H\"older estimate as for
$\mathcal Q_t(\omega,\omega)$ bounds the integrals of $|X_\omega|$
and $|X_{V_e}X_\omega|$ by $Ct^\alpha$ and $Ct^\alpha|e|$.
Consequently
\[
 |\mathcal Q_t(V_e,\omega)|
 =\tfrac{\rho}{2}|\operatorname{Cov}_{\pi_W}(X_{V_e},X_\omega)|
 \le C(\gamma+t+t^\alpha)|e|\le C_D\gamma|e|.
\]

\emph{Inversion.}
For $v^{\rm com}=\overline c H_t$, the mixed term with $v^+$
is bounded by $C\sqrt\gamma(\sqrt\gamma|\overline c|)\|v^+\|_P$.
Thus
\[
 \mathcal Q_t(v^{\rm com}+v^+,v^{\rm com}+v^+)
 \ge c_D(\gamma|\overline c|^2+\|v^+\|_P^2).
\]
Use coordinates $(\boldsymbol c^{\rm rel},\sqrt\gamma\,\overline c,v^+)$.
The form has matrix
\begin{equation*}
 \begin{pmatrix}A_-&B\\B^*&A_+\end{pmatrix},
 \qquad A_-=-2M_\alpha I_{E_m}+o(1),\qquad A_+\geq c_DI.
\end{equation*}
The congruence
\begin{equation}\label{eq:appendix-block-elimination}
 \begin{pmatrix}I&0\\-B^*A_-^{-1}&I\end{pmatrix}
 \begin{pmatrix}A_-&B\\B^*&A_+\end{pmatrix}
 \begin{pmatrix}I&-A_-^{-1}B\\0&I\end{pmatrix}
 =\begin{pmatrix}A_-&0\\0&A_+-B^*A_-^{-1}B\end{pmatrix}
\end{equation}
has uniformly bounded factors and inverses in the $N_t$ norm by
\eqref{eq:normal-mixed-blocks}. The Schur complement is at least
$A_+\ge c_DI$ since $A_-<0$. This proves \eqref{eq:normal-split-inverse}
and gives index $m-1$. By \eqref{eq:appendix-decomposition-norm},
$\|w\|_{H^2}\le C_D N_t(w)$, whence
\[
 \|v\|_{H^2}\le C_D N_t(v)
 \le C_D\sup_{w\in\mathcal K^\perp\setminus\{0\}}
 \frac{|\mathcal Q_t(v,w)|}{\|w\|_{H^2}} .
\]
\end{proof}

\begin{lemma}\label{lem:transported-positive-inverse}
Write $\boldsymbol\vartheta=(\log t,\boldsymbol\tau,\boldsymbol\xi)$
and $\mathcal Z_{\boldsymbol\vartheta}=\mathcal Z_t$.
Assume $|\delta|+|\boldsymbol\tau|\le\varepsilon_D\gamma(t)$ as in
Proposition~\ref{prop:appendix-spectral-gluing}. We can identify
$\mathcal Z_{\boldsymbol\vartheta}$ locally with a fixed $\mathcal Z_*$
by isomorphisms bounded uniformly in both directions. In the coordinates
\[
 X=E_m\times\mathbb R\times\mathcal Z_*,
 \qquad \|(\boldsymbol c,c_0,v)\|_X
 =|\boldsymbol c|+|c_0|+\|v\|_{H^2},
\]
let $A$ be the normal linearized system, with the common pairing
divided by $m\gamma(t)$. Its transported forms satisfy
\begin{equation}\label{eq:transported-operator-bounds}
 \|D_{\boldsymbol\vartheta}^j A\|_{X\to X^*}
 +\|D_{\boldsymbol\vartheta}^j(A^{-1})\|_{X^*\to X}
 \leq C_D,\qquad j=0,1,2.
\end{equation}
The same bounds hold on a sufficiently small fixed split ball for the
linearization of the nonlinear projected equation. Only the transported
forms need to be differentiable in operator norm.
\end{lemma}

\begin{proof}
\emph{Transport.}
Cover $D$ by finitely many smooth center charts. Work near a reference
parameter $\boldsymbol\vartheta_*$ in a ball of radius independent of $t_*$.
Hold $\delta$ fixed and differentiate at fixed $z$ in
$x=R_{\xi_i}S(s_i z)$. Center derivatives act on $R_{\xi_i}$,
$\lambda_i$ and the pulled-back coefficients. The scale derivative
is $t\partial_t$.
Use the rotating normalization
\[
 T_i^{-1}(S(z))=R_{\xi_i}S(s_i z).
\]
Then the exact map from the $i$th reference core to the moving core is
\[
 F_i(R_{\xi_{i,*}}S(y))
 =T_i^{-1}T_{i,*}(R_{\xi_{i,*}}S(y))
 =R_{\xi_i}S\left(\frac{s_i}{s_{i,*}}y\right).
\]
Since $s_i/s_{i,*}$ is close to one and the rotations are smooth,
$F_i$ is uniformly $C^1$ close to the identity on a smaller chart.
Choose smooth functions $\zeta_{i,*}$ equal to one on
$B_{3r_c}(\xi_{i,*})$ and zero outside $B_{7r_c/2}(\xi_{i,*})$.
These larger balls are disjoint. Define
\[
 F_{\boldsymbol\vartheta}(x)
 =\exp_x\left(\sum_i\zeta_{i,*}(x)\exp_x^{-1}F_i(x)\right).
\]
This map is $C^1$ close to the identity, hence a diffeomorphism.
Shrink the chart so that $F_i(B_{3r_c}(\xi_{i,*}))$ contains
$B_{2r_c}(\xi_i)$. Then $F_{\boldsymbol\vartheta}=F_i$ on the
entire preimage of $\operatorname{supp}\chi_i$. The map and its
inverse have uniform spatial $C^4$ bounds through two parameter
derivatives.

Write $\mathcal U_{\boldsymbol\vartheta}v
=v\circ F_{\boldsymbol\vartheta}^{-1}
-\overline{v\circ F_{\boldsymbol\vartheta}^{-1}}$.
Its inverse is composition by $F_{\boldsymbol\vartheta}$ followed by
subtraction of the mean. To project onto $\mathcal Z_{\boldsymbol\vartheta}$, subtract the
tangent component given by \eqref{eq:kernel-Gram}, then the lift
$V_t(\boldsymbol c)$ of the remaining core averages. Write
$\mathcal P_{\boldsymbol\vartheta}$ for this energy projection.

For $v\in\mathcal Z_*$ write
$a=\overline{v\circ F_{\boldsymbol\vartheta}^{-1}}$.
On each core $F_i$ transports $\sigma_{i,*}$ to $\sigma_i$.
By \eqref{eq:tangent-harmonics} the first harmonics differ
only by factors bounded above and away from zero. Outside the exact core, the
corresponding source densities are $O(t_*^4)$. Subtracting $a$
does not change the harmonic constraints. Thus
\[
 \left|\int \mathcal U_{\boldsymbol\vartheta}v\,\Theta_{i,k}\,d\sigma_i\right|
 +|c_i(\mathcal U_{\boldsymbol\vartheta}v)+a|
 \le C t_*^4\|v\|_{H^2}.
\]
For the averages, the difference of the two cutoffs is supported
away from the center. The tangent correction costs $O(t_*^4)$
for a unit test. Since $|a|\le C\|v\|_{H^2}$, the lift correction
costs $O(\sqrt\gamma)$ by \eqref{eq:amplitude-lift-norm}. Hence
\[
 \|(I-\mathcal P_{\boldsymbol\vartheta})
 \mathcal U_{\boldsymbol\vartheta}v\|_{H^2}
 \leq\varepsilon(t_*)\|v\|_{H^2},
 \qquad \varepsilon(t_*)\longrightarrow0.
\]
The reverse change of variables gives the same estimate with the starred
and current spaces interchanged. Set
\[
 \mathcal T_{\boldsymbol\vartheta}
 =\mathcal P_{\boldsymbol\vartheta}
 \mathcal U_{\boldsymbol\vartheta}|_{\mathcal Z_*},
 \qquad
 \mathcal S_{\boldsymbol\vartheta}
 =\mathcal P_*\mathcal U_{\boldsymbol\vartheta}^{-1}
 |_{\mathcal Z_{\boldsymbol\vartheta}}.
\]
Since $\mathcal U_{\boldsymbol\vartheta}$ and its inverse are bounded,
\[
 \|\mathcal S_{\boldsymbol\vartheta}
 \mathcal T_{\boldsymbol\vartheta}-I\|_{\mathcal Z_*\to\mathcal Z_*}
 +\|\mathcal T_{\boldsymbol\vartheta}
 \mathcal S_{\boldsymbol\vartheta}-I\|
 _{\mathcal Z_{\boldsymbol\vartheta}\to\mathcal Z_{\boldsymbol\vartheta}}
 \leq C\varepsilon(t_*).
\]
For small $t_*$ the Neumann series inverts both compositions. Thus
$\mathcal T_{\boldsymbol\vartheta}$ is bijective with uniformly bounded inverse
$\mathcal T_{\boldsymbol\vartheta}^{-1}
=(\mathcal S_{\boldsymbol\vartheta}\mathcal T_{\boldsymbol\vartheta})^{-1}
\mathcal S_{\boldsymbol\vartheta}$. Transport the amplitudes by the lifts
$\eta_{i,t}$.

\emph{Differentiation of the forms.}
Write $F=F_{\boldsymbol\vartheta}$ and let $J_{\boldsymbol\vartheta}$
be its Jacobian. Uniformly in the chart,
\[
 c|x-y|\leq|F(x)-F(y)|\leq C|x-y|,
\]
and, for parameter directions $a,b$,
\[
 |D_a(F(x)-F(y))|+|D_aD_b(F(x)-F(y))|
 \leq C|x-y|.
\]
These inequalities follow from the spatial $C^1$ bounds on $F$,
its inverse and the parameter derivatives of $F$. The transformed
Riesz kernel
\[
 k_{\boldsymbol\vartheta}(x,y)
 =\frac{J_{\boldsymbol\vartheta}(x)J_{\boldsymbol\vartheta}(y)}
 {|F(x)-F(y)|^\alpha}
\]
satisfies
\[
 |D_{\boldsymbol\vartheta}^j k_{\boldsymbol\vartheta}(x,y)|
 \le C|x-y|^{-\alpha},\qquad j=0,1,2 .
\]
Put $\|k\|_*=\sup_{x\ne y}|x-y|^\alpha |k(x,y)|$.
Both $J_{\boldsymbol\vartheta}$ and $(F(x)-F(y))/|x-y|$ depend
$C^2$ on the parameters in the uniform norm. The latter is bounded
away from zero. Taylor's formula yields
\[
 \|k_{\boldsymbol\vartheta+h}-k_{\boldsymbol\vartheta}
   -Dk_{\boldsymbol\vartheta}[h]
   -\tfrac12D^2k_{\boldsymbol\vartheta}[h,h]\|_*=o(|h|^2)
\]
and the first-order formula for $Dk$. HLS bounds the bilinear
remainder uniformly over unit test pairs. On a conformal core, the exact
Jacobian factors reduce the self integral to the fixed spherical
Riesz form.

The projection takes the form
\[
 \mathcal P_{\boldsymbol\vartheta}
 \mathcal U_{\boldsymbol\vartheta}v
 =\mathcal U_{\boldsymbol\vartheta}v
 -\sum_{i=1}^m\sum_{k=0}^4a_{i,k}(\boldsymbol\vartheta,v)Z_{i,k}
 -V_t(\boldsymbol c(\boldsymbol\vartheta,v)).
\]
Invert the tangent Gram matrix to find $a_{i,k}$, then take the core
averages to find $c_i$. For $v\in\mathcal Z_*$, exact transport cancels
the leading core integrals. Changing variables in the annular terms and
in $\overline{v\circ F_{\boldsymbol\vartheta}^{-1}}$ before differentiation gives
\[
 \sum_{j=0}^2\bigl(|D^j\boldsymbol a|
 +|D^j\boldsymbol c|\bigr)\leq C\|v\|_{H^2}.
\]
Here \eqref{eq:kernel-Gram} bounds the Gram inverse through two
derivatives. The Green representation of the lifts and
\eqref{eq:appendix-capacity-matrix} give the same bounds for their
energy pairings.

For the Paneitz form pull back the integrals of
$\Delta v\,\Delta w$ and $2\nabla v\cdot\nabla w$ by $F$.
Only spatial derivatives of the fixed tests of order at most two
occur. The coefficients and their first two parameter derivatives
are bounded by the spatial $C^4$ estimates above.
For the nonlinear terms put $f_i=\chi_i f_W$, $f_0=f_W-\sum_i f_i$.
Let $A_1,A_2$ be products of finitely many transported unit tests and
an exponential factor $e^v$ from the split ball. By
\eqref{eq:split-exponential-bound} and the projection estimates, these
products and their first two derivatives in moving coordinates have
bounded finite $L^q$ norms on each rescaled core and on the exterior.
For $p>4/(4-\alpha)$,
\[
 \|\mathcal R_\alpha(f_0 A_2)\|_\infty\le C_p\|f_0 A_2\|_p\le C,\qquad
 \|f_i A_1\|_1\le Ct^{\alpha-4}.
\]
For the second bound divide the rescaled density of $f_i$ by
$t^{\alpha-4}$. It and its first two moving derivatives are bounded
relative to $d\mu$ by $C(1+|z|^2)^{\alpha/2}$, in $L^q(d\mu)$ for
$1<q<4/\alpha$. H\"older's inequality and separation now give
\[
 \begin{aligned}
 B_W^{-1}|\mathcal B_\alpha(f_i A_1,f_0 A_2)|
   &\le Ct^{8-\alpha}t^{\alpha-4}=Ct^4,\\
 B_W^{-1}|\mathcal B_\alpha(f_i A_1,f_j A_2)|
   &\le Ct^{8-\alpha}t^{2\alpha-8}=Ct^\alpha\quad(i,j\ge1,\ i\ne j).
 \end{aligned}
\]
Two exterior factors cost $O(t^{8-\alpha})$. The derivative bounds
for $k_{\boldsymbol\vartheta}$ and \eqref{eq:all-alpha-denominator}
preserve these orders through two derivatives. The denominator
relative to $B_W$ stays bounded below by \eqref{eq:split-exponential-bound}
on a small ball. The estimates apply with up to four further
derivatives in the split variables.

In the common row the nonlinear form annihilates constants. Replace
$H_t$ by $H_t-1$ there. On the normalized cores,
\[
 \sum_{j=0}^2\|D^j(H_t-1)\|_{L^p}\leq C_p\gamma(t).
\]
Cross pairs contribute $O(t^\alpha)$ and exterior pairs $O(t^4)$,
both $o(\gamma(t))$.
For the Paneitz part, exact lift orthogonality gives
$\int H_tP_4v^+=0$, while the capacity matrix gives
\[
 \sum_{j=0}^2\left|D^j\int H_tP_4H_t\right|\leq C\gamma(t),
 \qquad
 \sum_{j=0}^2\left|D^j\int H_tP_4V_t(\boldsymbol e)\right|
 \leq C\gamma(t)^2|\boldsymbol e|\quad(\boldsymbol e\in E_m).
\]
Since $|D^j\gamma|\le C\gamma^2$ for $j=1,2$, division of the common
row by $m\gamma$ gives the bounds on $D^j A$ for $0\le j\le2$.

\emph{Inverse bounds.}
In the splitting $(E_m\times\mathcal Z_*)\times\mathbb R$, let
$B,h,h^*,d$ be the blocks of the unscaled form at $W$, in row order.
Apply \eqref{eq:appendix-block-elimination} on the subspace of zero
common amplitude. By \eqref{eq:appendix-positive-core-coercivity}
and \eqref{eq:normal-mixed-blocks},
\[
 \|B^{-1}\|\le C_D,\qquad
 \|h\|\le C_D\gamma,\qquad d=m\gamma+O(\gamma^2).
\]
After division of the common row,
\[
 A=\begin{pmatrix}
 B&h\\
 h^*/(m\gamma)&d/(m\gamma)
 \end{pmatrix},\qquad
 \frac{d-h^*B^{-1}h}{m\gamma}=1+o(1).
\]
The block inverse formula gives $\|A^{-1}\|\le C_D$ on $X$.

For $A_y=A+DN(y)$, Lemma~\ref{lem:nonlinear-estimate} gives
$\|A^{-1}DN(y)\|\le C_D C\|y\|_X<1/2$ on a smaller fixed ball.
Thus $\|A_y^{-1}\|\le2C_D$. The same form estimates hold at fixed
$y$. For either linearization, denoted by $A$, we have
\begin{align*}
 D_a(A^{-1})&=-A^{-1}(D_aA)A^{-1},\\
 D_aD_b(A^{-1})
 &=A^{-1}(D_aA)A^{-1}(D_bA)A^{-1}
 +A^{-1}(D_bA)A^{-1}(D_aA)A^{-1}
 -A^{-1}(D_aD_bA)A^{-1}.
\end{align*}
These identities give \eqref{eq:transported-operator-bounds} with the
$H^2$ test vectors fixed in the chosen coordinates.
\end{proof}

\section*{Statements and declarations}

\noindent\textbf{Funding.}
This work was supported by the National Natural Science Foundation of China
(grant nos. 12371121 and 12671143) and the Fundamental Research Funds for
the Central Universities (grant no. SWU-KF26002).

\medskip
\noindent\textbf{Competing interests.}
The authors declare that they have no competing interests.

\medskip
\noindent\textbf{Data availability.}
Data sharing is not applicable to this article as no new data were
created or analyzed in this study.

\medskip
\noindent\textbf{Use of generative AI.}
The authors used ChatGPT (OpenAI) to revise the exposition, check
intermediate calculations and develop parts of the proofs on geometric
multiplicity and energy spacing. The authors take full responsibility
for the content of the manuscript.

\end{document}